\documentclass[12pt,reqno]{amsart}

\usepackage[colorlinks]{hyperref}
\usepackage{amssymb}
\usepackage{mathrsfs}
\usepackage{bbm}
\usepackage[all,cmtip]{xy}
\usepackage{cite}

\newcommand{\C}{\mathbb C}
\newcommand{\R}{\mathbb R}

\newtheorem{theorem}{Theorem}[section]
\newtheorem{lemma}[theorem]{Lemma}
\newtheorem{proposition}[theorem]{Proposition}
\newtheorem{corollary}[theorem]{Corollary}
\theoremstyle{definition}
\newtheorem{definition}[theorem]{Definition}
\newtheorem{example}[theorem]{Example}

\newtheorem{conjecture}[theorem]{Conjecture}

\newtheorem{question}[theorem]{Question}
\theoremstyle{remark}
\newtheorem{remark}[theorem]{Remark}
\numberwithin{equation}{section}

\allowdisplaybreaks

\title[Toeplitz operators]{Toeplitz operators on Fock space via higher order two-variable Berezin transforms}

\author{Fugang Yan}
\address[Fugang Yan]{College of Mathematics and Statistics, Chongqing University, Chongqing 401331, China; and Key Laboratory of Nonlinear Analysis and its Applications (Chongqing University), Ministry of Education, Chongqing 401331, China}
\email{fugangyan@cqu.edu.cn}

\author{Dechao Zheng}
\address[Dechao Zheng]{Department of Mathematics, Vanderbilt University, Nashville, TN 37240, USA.}
\email{dechao.zheng@vanderbilt.edu}

\thanks{This work was partially supported by National Natural Science Foundation of China (12401150) and Natural Science Foundation of Chongqing (CSTB2026NSCQ-GPX1315).}

\makeatletter
\@namedef{subjclassname@2020}{\textup{2020} Mathematics Subject Classification}
\makeatother

\begin{document}
\begin{abstract}
In this paper,  we introduce the higher order two-variable Berezin transforms   to obtain criteria for Toeplitz operators to be bounded or compact on the Fock space. The criteria are useful to construct concrete counterexamples to both directions of the Berger-Coburn conjecture, to shed light on why  the reproducing kernel thesis and its higher-order analogues fail on the Fock space and to get a general version of the Nazarov theorem on the Fock space.  Also we use the criterion for a Toeplitz operator to be bounded to show that the Berger-Coburn conjecture holds for some  special classes of symbols.

\end{abstract}
\maketitle

\section{Introduction}

Let $d\lambda(z)$ be the Gaussian measure on $\mathbb{C}^n$ given by
$$d\lambda(z)=\frac{1}{\pi^n} e^{-|z|^2}dv(z), $$
where $dv(z)$ denotes the Lebesgue measure on $\mathbb{C}^n$. The Fock space $F^2(\C^n)$ consists of all entire functions on $\C^n$ that belong to $L^2(\mathbb{C}^n,d\lambda)$. It is a reproducing kernel Hilbert space with reproducing kernel $K_w$ given by
$$K_w(z)=e^{\langle z,w\rangle},\quad z,w\in \C^n,$$
where $\langle z,w\rangle=\sum_{j=1}^nz_j\bar w_j$.  The normalized reproducing kernel $k_{w}$ is given by
$$k_w(z)=e^{\langle z,w\rangle-\frac{|w|^2}{2}}.$$
We refer to \cite{Zhu1} for more information on Fock spaces.

Let $\mathcal D$ denote the vector space of all finite linear combinations of reproducing kernels in $F^2(\C^n)$. It is clear that $\mathcal D$ is dense in $F^2(\C^n)$. For a measurable function $g$ on $\mathbb{C}^n$ satisfying
\begin{equation}\label{eq:g-admissibility}
gk_w\in L^2(\C^n,d\lambda)\quad\text{for every }w\in\C^n,
\end{equation}
the Toeplitz operator $T_g$ with symbol $g$ is densely defined on $F^2(\C^n)$ by
$$T_gf=P(gf),\quad f\in \mathcal D,$$
where $P$ is the orthogonal projection from $L^2(\mathbb{C}^n,d\lambda)$ onto the Fock space $F^2(\C^n)$. The projection $P$ admits the integral representation
$$Pf(z)=\int_{\mathbb{C}^n}f(w)e^{\langle z,w\rangle}d\lambda(w),\quad f\in L^2(\C^n,d\lambda).$$

Toeplitz operators on the Fock space are closely connected with quantization and time-frequency analysis. They arise naturally as anti-Wick quantization operators and, under the Bargmann transform, correspond to pseudodifferential operators on $L^2(\mathbb{R}^n)$ and time-frequency localization operators \cite{Da, Folland, NT1, NT2}. Their operator-theoretic properties have been extensively studied; see \cite{BC2, BCI, BI, CIL, BergerCoburn1, BergerCoburn2, BergerCoburn3, En, Lo} and the references therein.

A long-standing problem in the theory of Toeplitz operators on Fock space is to find a necessary and sufficient condition on $g$ for $T_g$ to be bounded on $F^2(\C^n)$. In particular, Berger and Coburn \cite{BergerCoburn3} obtained some necessary conditions and sufficient conditions for $T_g$ to be bounded in terms of the heat transform.
For $t>0$, the heat transform $\mathcal{H}_{t}g(z)$ of $g$ on $\C^n$ is defined by
\begin{equation*}
\mathcal{H}_{t}g(z)=\frac{1}{(t\pi)^n} \int_{\mathbb{C}^n} g(w) e^{-\frac{|z-w|^{2}}{t}} dv(w), \quad z \in \mathbb{C}^n.
\end{equation*}
Berger and Coburn \cite{BergerCoburn3} proved that if $\mathcal{H}_{t}g$ is bounded on $\C^n$ for some $0<t<\frac{1}{2}$, then $T_g$ is bounded on $F^2(\C^n)$. They also showed that if $T_g$ is bounded on $F^2(\C^n)$, then $\mathcal{H}_{t}g$ is bounded on $\C^n$ for every $t>\frac{1}{2}$. Motivated by these results, they formulated the Berger-Coburn conjecture:
\medskip
\begin{conjecture}[{\bf Berger-Coburn Conjecture}]
	Suppose that $g$  is a measurable function  on $\mathbb{C}^n$ satisfying
	\begin{equation*}
		gk_w\in L^2(\C^n,d\lambda)\quad\text{for every }w\in\C^n.
	\end{equation*}  $T_g$ is bounded on $F^2(\C^n)$ if and only if $\mathcal{H}_{\frac{1}{2}}g$ is bounded on $\C^n$.
\end{conjecture}

The Berger-Coburn conjecture itself has also been verified in several special cases. In particular, it holds for Toeplitz operators with non-negative symbols; see \cite{BergerCoburn3, IZ}.  For symbols given by exponentials of certain complex-valued quadratic polynomials, the conjecture was verified by Coburn, Hitrik and Sj\"{o}strand \cite{CHS} and by Coburn, Hitrik, Sj\"{o}strand, and White \cite{CHSW}. Moreover, Bauer, Coburn and Isralowitz \cite{BCI} also established the Berger-Coburn conjecture for symbols in $\mathrm{BMO}^{1}(\C^n)$. For further results on the boundedness of Toeplitz operators on Fock space, we refer to \cite{BC1, BC2, BCI, CIL, BergerCoburn1, BergerCoburn2, BergerCoburn3, CHS, CHSW, IZ, JT, Vi, WYZ} and the references therein.

Looi \cite{Lo} and Virtanen \cite{Vi} recently disproved both directions of the Berger-Coburn conjecture using different approaches. Looi's construction relies on Weyl quantization and the Bargmann transform, whereas Virtanen's argument is based on the Baire category theorem and the closed graph theorem.

In this paper, we first introduce the higher order two-variable Berezin transforms and obtain   a necessary and sufficient condition for the Toeplitz operator $T_g$ to be bounded in terms of the higher order two-variable Berezin transforms. For a measurable function $g$ on $\C^n$ satisfying \eqref{eq:g-admissibility}, the two-variable Berezin transform $\widetilde{g}^{[0]}(z,w)$ of $g$ is defined by
\begin{equation}\label{eq:dfnt-2Berez}
	\widetilde{g}^{[0]}(z,w)=\big\langle T_gk_w,\,k_z\big\rangle,\qquad z,w\in\mathbb C^n.
\end{equation}
An integral representation of $\widetilde{g}^{[0]}$ is given by
\begin{equation}\label{eq:2Berez-integral}
\widetilde{g}^{[0]}(z,w)=\frac{1}{\pi^n}e^{-\frac{|z|^2+|w|^2}{2}}\int_{\C^n}g(\zeta)e^{\langle \zeta,w\rangle+\langle z,\zeta\rangle-|\zeta|^2}dv(\zeta).
\end{equation}
The Berezin transform (see \cite[Chapter 3]{Zhu1}) is the restriction of $\widetilde{g}^{[0]}$ to the diagonal. The higher order two-variable Berezin transforms of $g$ are defined below.

\begin{definition}\label{Higer-order-dfnt}
Let $g$ be a measurable function on $\C^n$ satisfying
\eqref{eq:g-admissibility}. Let $\widetilde{g}^{[0]}(\cdot,\cdot)$ be the two-variable Berezin transform of $g$ defined by \eqref{eq:dfnt-2Berez}. We define the higher order two-variable Berezin transforms recursively. At each step $m\geq 1$, if
\begin{equation}\label{eq:Integrable}
\int_{\C^n}\left|\widetilde{g}^{[m-1]}(u,z)\right|^2dv(u)<\infty \qquad\text{for all }z\in\C^n,
\end{equation}
we define
\begin{equation}\label{eq:gm-dfnt}
\widetilde{g}^{[m]}(z,w)=\frac{1}{\pi^n}\int_{\C^n}\widetilde{g}^{[m-1]}(u,w)\overline{\widetilde{g}^{[m-1]}(u,z)}dv(u),\qquad z,w\in\C^n.
\end{equation}
If, at some step $k\geq1$, there is a $z\in\C^n$ such that
$$\int_{\C^n}\left|\widetilde{g}^{[k]}(u,z)\right|^2\,dv(u)=\infty,$$
we terminate the recursion and adopt the convention
$$\widetilde{g}^{[j]}(z,w)=+\infty,\qquad j\geq k+1,\quad z,w\in\C^n.$$
We call $\widetilde{g}^{[m]}(\cdot,\cdot)$ the $m$-th two-variable Berezin transform of $g$.
\end{definition}

By Definition \ref{Higer-order-dfnt}, the first two-variable Berezin transform of $g$ is given by
\begin{equation}\label{eq:g1-formula0}
\widetilde{g}^{[1]}(z,w)=\frac{1}{\pi^n}\int_{\C^n}\big\langle T_gk_w,\,k_u\big\rangle\overline{\big\langle T_gk_z,\,k_u\big\rangle}\,dv(u)=\langle T_gk_w,\,T_gk_z\rangle.
\end{equation}
The basic properties of the higher order two-variable Berezin transforms are studied in Section \ref{sec:higher-order-Berezin}.  In particular, we establish a reproducing property for $\widetilde{g}^{[m]}$, and it turns out that
$$\Big(\sup_{z\in \C^n}\big|\widetilde{g}^{[m]}(z,z)\big|\Big)^{\frac{1}{2^m}}$$
is non-decreasing in $m$; see Theorem \ref{Reproducing-Property}. Moreover, we also compute the higher order two-variable Berezin transforms of some special functions.

We next characterize the boundedness of the Toeplitz operators on $F^2(\C^n)$ in terms of higher order two-variable Berezin transforms.

\begin{theorem}\label{thm:bddness}
For a measurable function $g$ on $\C^n$ satisfying \eqref{eq:g-admissibility}, the Toeplitz operator $T_g$ is bounded on $F^2(\C^n)$ if and only if
 $$\sup_{m\geq 0}\Big(\sup_{z\in \C^n}\big|\widetilde{g}^{[m]}(z,z)\big|\Big)^{\frac{1}{2^m}}<\infty.$$
Moreover, if this condition holds, then
\begin{equation}\label{eq:exact-norm}
 \|T_g\|=\sup_{m\geq 0}\Big(\sup_{z\in \C^n}\big|\widetilde{g}^{[m]}(z,z)\big|\Big)^{\frac{1}{2^m}}=\lim_{m\to\infty}\Big(\sup_{z\in \C^n}\big|\widetilde{g}^{[m]}(z,z)\big|\Big)^{\frac{1}{2^m}}.
\end{equation}
\end{theorem}

As an application of Theorem \ref{thm:bddness}, using the Fourier transform we provide a unified approach to construct explicit counterexamples to both directions of the Berger-Coburn conjecture, which are different from those of Looi \cite{Lo} and Virtanen \cite{Vi}.

\begin{theorem}\label{thm:BC-conterexample}
There exist measurable functions $f$ and $g$ on $\C^n$ satisfying \eqref{eq:g-admissibility} such that the following statements hold:
\begin{enumerate}
\item [(1)] $\mathcal H_{\frac{1}{2}}f\in L^{\infty}(\C^n,dv)$, but $$\sup_{z\in\C^n}|\widetilde{f}^{[1]}(z,z)|=\infty,$$
hence $T_f$ is unbounded on $F^2(\C^n)$.
\item [(2)]  $\mathcal H_{\frac{1}{2}}g\notin L^{\infty}(\C^n,dv)$, but $$\sup_{m\geq 0}\Big(\sup_{z\in \C^n}\big|\widetilde{g}^{[m]}(z,z)\big|\Big)^{\frac{1}{2^m}}<\infty,$$ and hence $T_g$ is bounded on $F^2(\C^n)$.

\end{enumerate}
\end{theorem}

Let us describe the explicit construction of the functions $f$ and $g$ in Theorem \ref{thm:BC-conterexample} for $n=1$. The higher-dimensional case follows from the one-dimensional case. The key step is to seek a family of Toeplitz operators $\{T_{p_{a,b}}:a,b\in \R\}$ such that
$$T_{p_{a,b}}k_b=k_a$$
and the heat transform $\mathcal H_{\frac{1}{2}}p_{a,b}$ can be computed explicitly. The first condition suggests the use of Weyl operators $W_a$ (see Section \ref{sec:conterexample-BC} for the definition). Indeed, if the Toeplitz operator $T_p$ fixes $k_0$ (i.e., $T_pk_0=k_0$), then
$$
W_aT_pW_{b}^{\ast}k_b=k_a.
$$
This observation leads us to seek a symbol $p$ with this fixed-point property for which the product $W_aT_pW_b^{\ast}$ admits a Toeplitz representation $T_{p_{a,b}}$ for all $a,b\in \R$. Motivated by this problem, we show that (see Theorem \ref{thm:Toeplitz-product}) for a Schwartz function $g$ and $a,b\in \C$, there exists a Schwartz function $h$ such that
$W_aT_gW_b^{\ast}=T_h$ if and only if $e^{-i\pi(\bar a\xi+b\bar\xi)}\widehat{g}(\xi)$ is a Schwartz function, where $\widehat{g}(\xi)$ denotes the Fourier transform of $g$ given by
$$\widehat{g}(\xi)=\int_{\R^2}g(x)e^{-2\pi i (x_1\xi_1+x_2\xi_2)}dx_1dx_2$$
for $\xi=\xi_1+i\xi_2.$
In this case, $h$ is uniquely determined by
$$
\widehat{h}(\xi)
=e^{b\bar a-\frac{|a|^2+|b|^2}{2}-i\pi(\bar a\xi+b\bar\xi)}\widehat{g}\left(\xi-\frac{i(a-b)}{\pi}\right),\quad \xi\in\C.
$$

For our purposes, we take $p(z)=3e^{-2|z|^2}$. Then
$$W_aT_pW_b^{\ast}=T_{p_{a,b}},\quad p_{a,b}(z)=3e^{(b-a)^2}e^{4i(a-b)\operatorname{Im}z}e^{-2|z-\frac{a+b}{2}|^2},$$
and
$$\mathcal H_{\frac{1}{2}}p_{a,b}(z)=\frac{3}{2}e^{-2i(b-a)\operatorname{Im}z}e^{-|z-\frac{a+b}{2}|^2}.$$
A basic observation is that $T_{p_{a,b}}$ maps $k_b$ to $k_a$, whereas the maximal  modulus of $\mathcal H_{\frac{1}{2}}p_{a,b}$ depends on $a$ and $b$ only through their midpoint $\frac{a+b}{2}$. This allows us to control the action of the Toeplitz operators on normalized reproducing kernels and the behavior of their critical heat transforms simultaneously  by choosing $a$ and $b$ appropriately. With this in mind, the functions $f$ and $g$ in Theorem \ref{thm:BC-conterexample} for $n=1$ can be chosen as
$$f(z)=\sum_{j=0}^{\infty}p_{j,c(j)}(z),\quad g(z)=\sum_{j=0}^{\infty}p_{j,\sigma(j)}(z),\quad z\in \C,$$
where
$$c(j)=\lfloor \sqrt{j}\rfloor(\lfloor \sqrt{j}\rfloor+1),\quad \sigma(j)=2c(j)-j,\quad j\in \mathbb N.$$

Next, we introduce the truncated higher order two-variable Berezin transforms to characterize the compactness of Toeplitz operators with symbols satisfying \eqref{eq:g-admissibility}. For a measurable function $g$ on $\C^n$ satisfying \eqref{eq:g-admissibility} and $r>0$, the truncated two-variable Berezin transform $\widetilde{g}_r^{[0]}(z,w)$ of $g$ is defined by
\begin{equation}\label{eq:dfnt-2Berez-localized}
	\widetilde{g}_r^{[0]}(z,w)=\chi_{\{\zeta\in\C^n:|\zeta|>r\}}(z)\widetilde{g}^{[0]}(z,w),\qquad z,w\in\mathbb C^n,
\end{equation}
where $\widetilde{g}^{[0]}$ is defined by \eqref{eq:dfnt-2Berez} and $\chi_{\{\zeta\in\C^n:|\zeta|>r\}}$ is the characteristic function on $\{\zeta\in\C^n:|\zeta|>r\}$. The truncated higher order two-variable Berezin transforms of $g$ are defined below.

\begin{definition}\label{Localized-Higer-order-dfnt}
Let $g$ be a measurable function on $\C^n$ satisfying \eqref{eq:g-admissibility} and $r>0$. Let $\widetilde{g}_r^{[0]}(\cdot,\cdot)$ be the truncated two-variable Berezin transform of $g$ defined by \eqref{eq:dfnt-2Berez-localized}. We define the truncated higher order two-variable Berezin transforms recursively. At each step $m\geq 1$, if
\begin{equation}\label{eq:Integrable-r}
\int_{\C^n}\left|\widetilde{g}_r^{[m-1]}(u,z)\right|^2\,dv(u)<\infty \qquad\text{for all }z\in\C^n,
\end{equation}
we define
\begin{equation}\label{eq:gmr-dfnt}
\widetilde{g}_r^{[m]}(z,w)=\frac{1}{\pi^n}\int_{\C^n}\widetilde{g}_r^{[m-1]}(u,w)\overline{\widetilde{g}_r^{[m-1]}(u,z)}\,dv(u),\qquad z,w\in\C^n.
\end{equation}
If, at some step $k\geq1$, there is a $z\in\C^n$ such that
$$\int_{\C^n}\left|\widetilde{g}_r^{[k]}(u,z)\right|^2\,dv(u)=\infty,$$
we terminate the recursion and adopt the convention
$$\widetilde{g}_r^{[j]}(z,w)=+\infty,\qquad j\geq k+1,\quad z,w\in\C^n.$$
We call $\widetilde{g}_r^{[m]}(\cdot,\cdot)$ the truncated $m$-th two-variable Berezin transform of $g$.
\end{definition}

For an operator $T$ on $F^2(\C^n)$, let $\|T\|_e$ denote the essential norm of $T$:
$$\|T\|_e=\inf\Big\{\|T-K\|: K \text{ is compact on }F^2(\C^n)\Big\}.$$

\begin{theorem}\label{thm:compacteness}
For a measurable function $g$ on $\C^n$ satisfying \eqref{eq:g-admissibility}, the Toeplitz operator $T_g$ is compact on $F^2(\C^n)$ if and only if
\begin{equation}\label{eq:condition-compactness}
\lim_{r\to\infty}\sup_{m\geq 0}\Big(\sup_{z\in \C^n}\big|\widetilde{g}_r^{[m]}(z,z)\big|\Big)^{\frac{1}{2^m}}=0.
\end{equation}
Moreover, if $T_g$ is bounded on $F^2(\C^n)$, then
\begin{equation}\label{eq:exact-essential-norm}
 \|T_g\|_e=\lim_{r\to\infty}\sup_{m\geq 0}\Big(\sup_{z\in \C^n}\big|\widetilde{g}_r^{[m]}(z,z)\big|\Big)^{\frac{1}{2^m}}.
\end{equation}
\end{theorem}

Theorem \ref{thm:bddness} is also useful to shed light on the following  interesting problem on function theoretic operators:
\begin{question}[{\bf Reproducing Kernel Thesis}]
Can the boundedness or compactness of a Toeplitz operator be completely determined by  its behavior on the normalized reproducing kernels?	
\end{question}

On the Bergman space of the unit disk $\mathbb D$, in \cite{AZ}, Axler and the second author showed that the reproducing kernel thesis holds for the compactness of Toeplitz operators with bounded symbols, i.e., the vanishing of the Berezin transform of $T_g$ on the unit circle for a bounded symbol $g$ implies that $T_g$ is compact on the Bergman space of the unit disk. In \cite{En}  Engli\v{s} showed that the reproducing kernel thesis holds for the compactness of Toeplitz operators with bounded symbols on the Fock space. For more details on the reproducing kernel thesis, see \cite{MW}. Applying the Hahn-Banach theorem and power series expansions of real-analytic functions, Nazarov \cite{Na} showed that, on the Bergman space of unit disk, there is no positive constant $C$ such that
$$\|T_f\|\leq C\sup_{z\in \mathbb D}\|T_fk_z\|$$
uniformly for $f\in L^{\infty}(\mathbb D, dA)$.

Using  Theorem \ref{thm:bddness}, we get the following general version of the Nazarov theorem on the Fock space.

\begin{theorem}\label{thm:no-constant}
	There exists a sequence $\{g_k\}_{k=1}^{\infty}$ of real-valued radial functions in $C_c^{\infty}(\C^n)$ such that, for every $k\geq 1$, $\|T_{g_k}\|=1$ and
	\begin{equation}\label{eq:sup-gk-Berezin}
		\sup_{m\geq 0}\left(\sup_{z\in\C^n}|\widetilde{g_k}^{[m]}(z,z)|\right)\leq \frac{e}{\sqrt{2\pi k}}.
	\end{equation}
	In particular, for each fixed integer $m\geq 0$, there is no constant $C_m>0$ such that
	$$\|T_g\|\leq C_m\left(\sup_{z\in\C^n}|\widetilde{g}^{[m]}(z,z)|\right)^{\frac{1}{2^m}}$$
uniformly	for  $g\in L^{\infty}(\C^n,dv)$.
	\end{theorem}

Using Theorem \ref{thm:bddness}, we will show that the reproducing kernel thesis and its higher-order analogues fail to characterize the boundedness of Toeplitz operators on the Fock space. In fact, we will show that even if  $\sup_{z\in\C^n}|\widetilde{g}^{[m]}(z,z)|$ is finite for each $m$,  the corresponding Toeplitz operator $T_g$  may not be bounded  by constructing a real-valued radial symbol with the help of Fourier series.

\begin{theorem}\label{thm:finite-term-not-enough}
There is a real-valued radial symbol $g$ satisfying
$$\sup_{z\in\C^n}|\widetilde{g}^{[m]}(z,z)|<\infty,\quad \forall\,\, m\geq 0,$$
while
$$\sup_{m\geq 0}\Big(\sup_{z\in \C^n}\big|\widetilde{g}^{[m]}(z,z)\big|\Big)^{\frac{1}{2^m}}=\infty,$$
and hence $T_{g}$ is not bounded.
\end{theorem}
In particular, since $\widetilde{g}^{[1]}(z,z)=\|T_gk_z\|^2$, the case $m=1$ yields a counterexample to the classical reproducing kernel thesis.


We also show that vanishing of all higher order two-variable Berezin transforms of $g$ at infinity does not imply the compactness of $T_g$.

\begin{theorem}\label{thm:compact-example}
There is a real-valued radial symbol $g$ satisfying \eqref{eq:g-admissibility} such that $T_g$ is bounded and
\begin{equation}\label{eq:vanishing-condition}
\lim_{|z|\to\infty}\sup_{m\geq0}|\widetilde{g}^{[m]}(z,z)|=0,
\end{equation}
while $T_g$ is not compact on $F^2(\C^n)$.
\end{theorem}

In \cite{En}, Engli\v{s} showed that for $g\in L^{\infty}(\C^n,dv)$, $T_g$ is compact if and only if the Berezin transform $\widetilde{g}^{[0]}(z,z)$ of $g$ vanishes at infinity. Bauer and Isralowitz \cite{BI} showed that an operator in the Toeplitz algebra, the $C^{\ast}$-algebra generated by $\{T_g:g\in L^{\infty}(\C^n,dv)\}$, is compact if and only if its Berezin transform vanishes at infinity; see also \cite{IMW, Xia}. However, Theorem \ref{thm:compact-example} shows that, for Toeplitz operators whose symbols satisfy \eqref{eq:g-admissibility}, vanishing of the Berezin transform at infinity does not characterize compactness. As a result, there exist bounded Toeplitz operators that do not belong to the Toeplitz algebra generated by Toeplitz operators with bounded symbols.

 Finally, as we are able to get better estimates on the higher order two-variable Berezin transform
 $\widetilde{g}^{[m]}(z,z)$ for some special symbols $g$, we apply Theorem \ref{thm:bddness} to give a unified treatment of the cases considered in \cite[Theorem 4.1]{CHS} and \cite[Proposition 4.1]{CHSW} and to show that the Berger-Coburn conjecture holds for Toeplitz operators whose symbols are exponentials of complex-valued inhomogeneous quadratic polynomials:
$$ g(z)=\exp\bigl(\lambda|z|^2+\langle A\bar z, z\rangle+\langle z,c\rangle-\langle d,z\rangle\bigr),$$
where $c,d\in\C^n$ and $A$ is a complex symmetric $n\times n$ matrix. To make sure that $g$ satisfies \eqref{eq:g-admissibility}, we need to require (see Lemma \ref{lem:exponetial-symbol})
\begin{equation}\label{eq:A-condition1}
\operatorname{Re}\lambda+\|A\|<\frac{1}{2}.
\end{equation}
The special cases $A=0$ or $c=0=d$ were treated in \cite[Proposition 4.1]{CHSW} and \cite[Theorem 4.1]{CHS}, respectively.

\begin{theorem}\label{thm:CHS}
Assume
\begin{equation*}
 g(z)=\exp\bigl(\lambda|z|^2+\langle A\bar z, z\rangle+\langle z,c\rangle-\langle d,z\rangle\bigr),\quad \lambda\in\C;\,c,d\in \C^n,
\end{equation*}
where $A$ is a complex symmetric $n\times n$ matrix satisfying \eqref{eq:A-condition1}.
Then the following statements are equivalent:
\begin{enumerate}
\item [(1)] $T_g$ is bounded on $F^2(\C^n)$;
\item [(2)] $\sup_{w\in\C^n}\|T_gk_w\|<\infty$;
\item [(3)] $\mathcal H_{\frac{1}{2}}g\in L^{\infty}(\C^n,dv)$.
\end{enumerate}
\end{theorem}

We also apply Theorem \ref{thm:bddness} to show that the Berger-Coburn conjecture holds for Toeplitz operators whose symbols depend only on the real part of the variable; see Theorem \ref{thm:real-part}. This result was previously obtained in \cite{JT} using the Bargmann transform.

In Section \ref{sec:higher-order-Berezin}, we obtain some basic properties of higher order two-variable Berezin transforms. In Section \ref{sec:Criteria}, we present the proofs of Theorems \ref{thm:bddness} and \ref{thm:compacteness}. In Section \ref{sec:conterexample-BC}, counterexamples to both directions of the Berger-Coburn conjecture are presented and the proof of Theorem \ref{thm:BC-conterexample} is included. In Section \ref{sec:TKT}, we present the proofs of Theorems
\ref{thm:no-constant}, \ref{thm:finite-term-not-enough} and \ref{thm:compact-example}. The last section contains the proof of Theorem \ref{thm:CHS}.

Using some ideas in this paper,  we will address the boundedness of time-frequency localization operators, pseudodifferential operators and Toeplitz operators on the Bergman space in other papers.

\section{Higher order two-variable Berezin transforms}\label{sec:higher-order-Berezin}
In this section, we study the basic properties of the higher order two-variable Berezin transforms introduced in Definition \ref{Higer-order-dfnt}.

By \eqref{eq:gm-dfnt}, an application of the Cauchy-Schwarz inequality shows that, for $m\geq 1$,
\begin{equation}\label{eq:gm-CS}
\big|\widetilde{g}^{[m]}(z,w)\big|^2\leq \widetilde{g}^{[m]}(z,z)\widetilde{g}^{[m]}(w,w),\quad z,w\in\C^n.
\end{equation}
Moreover, if $g$ satisfies \eqref{eq:g-admissibility}, then
\begin{equation}\label{eq:g1-formula}
\widetilde{g}^{[1]}(z,w)=\frac{1}{\pi^n}\int_{\C^n}\big\langle T_gk_w,\,k_u\big\rangle\overline{\big\langle T_gk_z,\,k_u\big\rangle}\,dv(u)=\langle T_gk_w,\,T_gk_z\rangle
\end{equation}
and
$$\left|\widetilde{g}^{[1]}(z,z)\right|=\|T_gk_z\|^2<\infty,\quad z\in\C^n.$$
Combining this with \eqref{eq:gm-CS} yields
$$\big|\widetilde{g}^{[1]}(z,w)\big|^2\leq \|T_gk_z\|^2\|T_gk_w\|^2<\infty,\quad z,w\in\C^n.$$
However, for $m\geq 2$, Condition \eqref{eq:g-admissibility} on $g$ does not ensure that
$$\int_{\C^n}\left|\widetilde{g}^{[m-1]}(u,z)\right|^2\,dv(u)<\infty,$$
as the following example shows.

\begin{example}
Let $n=1$ and $g(z)=e^{\frac{z^2}{3}}$. Then $g$ satisfies \eqref{eq:g-admissibility}, while
$$\frac{1}{\pi}\int_{\C}|\widetilde{g}^{[1]}(u,0)|^2\,dv(u)=\infty.$$
\end{example}
\begin{proof}
 For any $w\in \C$, we have
\begin{align*}
\|gk_w\|_{L^2(\C,d\lambda)}^2
&=\frac{1}{\pi}\int_{\C}\big|e^{\frac{z^2}{3}}\big|^2e^{\bar zw+z\bar w-|w|^2-|z|^2}dv(z)\\
&\leq \frac{1}{\pi}\int_{\C}e^{-\frac{|z|^2}{3}+\bar zw+z\bar w-|w|^2}dv(z)\\
&=\frac{e^{2|w|^2}}{\pi}\int_{\C}e^{-\frac{|z-3w|^2}{3}}dv(z)<\infty.
\end{align*}
Thus, $g$ satisfies \eqref{eq:g-admissibility}. Since $g$ is entire, by \eqref{eq:g1-formula} we have
$$\widetilde{g}^{[1]}(z,w)=\langle gk_w,gk_z\rangle,\quad z,w\in \C.$$
If we write $\zeta=x+iy$, then
\begin{align*}
\widetilde{g}^{[1]}(z,0)
&=\langle g,gk_z\rangle=\frac{1}{\pi}e^{-\frac{|z|^2}{2}}\int_{\C}\big|e^{\frac{\zeta^2}{3}}\big|^2e^{z\bar{\zeta}-|\zeta|^2}dv(\zeta)\\
&=\frac{1}{\pi}e^{-\frac{|z|^2}{2}}\int_{\C}e^{\frac{2\operatorname{Re}(\zeta^2)}{3}}e^{z\bar{\zeta}-|\zeta|^2}dv(\zeta)\\
&=\frac{e^{-\frac{|z|^2}{2}}}{\pi}\int_{\R}\int_{\R}e^{-\frac{x^2}{3}-\frac{5}{3}y^2+z(x-iy)}dxdy\\
&=\frac{e^{-\frac{|z|^2}{2}}}{\pi}\left(\int_{\R}e^{-\frac{x^2}{3}+zx}dx\right)\left(\int_{\R}e^{-\frac{5}{3}y^2-izy}dy\right)\\
&=\frac{3}{\sqrt{5}}e^{-\frac{|z|^2}{2}+\frac{3}{5}z^2}.
\end{align*}
As a result, we have
\begin{align*}
\widetilde{g}^{[2]}(0,0)
&=\frac{1}{\pi}\int_{\C}|\widetilde{g}^{[1]}(u,0)|^2\,dv(u)=\frac{9}{5\pi}\int_{\R}\int_{\R}e^{\frac{x^2}{5}-\frac{11}{5}y^2}dxdy=+\infty,
\end{align*}
to complete the proof.
\end{proof}

We next establish a reproducing property for $\widetilde{g}^{[k]}$. Let $\widetilde{\mathbbm 1}^{[0]}$ denote the two-variable Berezin transform of the constant function $1$:
\begin{equation}\label{eq:1(z,w)-dfnt}
\widetilde{\mathbbm 1}^{[0]}(z,w)=\langle k_w,\,k_z\rangle=e^{\langle z,w\rangle-\frac{|w|^2+|z|^2}{2}}.
\end{equation}

\begin{theorem}\label{Reproducing-Property}
Let $g$ be a measurable function on $\C^n$ satisfying \eqref{eq:g-admissibility}. If there is an $m\geq 1$ such that
$$C:=\sup_{z\in\C^n}\widetilde{g}^{[m]}(z,z)<\infty,$$
then for $0\leq k\leq m$ we have
\begin{equation}\label{eq:reproducing-gm}
\widetilde{g}^{[k]}(z,w)=\frac{1}{\pi^n}\int_{\C^n}\widetilde{g}^{[k]}(z,u)\widetilde{\mathbbm 1}^{[0]}(u,w)dv(u),\quad z,w\in\C^n,
\end{equation}
and the integral in \eqref{eq:reproducing-gm} converges absolutely. Consequently, for all $k\geq 0$ we have
\begin{equation}\label{eq:sup-compare}
\sup_{z\in\C^n}|\widetilde{g}^{[k]}(z,z)|\leq \left(\sup_{z\in\C^n}|\widetilde{g}^{[k+1]}(z,z)|\right)^{1/2},
\end{equation}
and
\begin{equation}\label{eq:lim=sup}
\sup_{k\geq 1}\left(\sup_{z\in\C^n}|\widetilde{g}^{[k]}(z,z)|\right)^{\frac{1}{2^k}}=\lim_{k\to\infty}\left(\sup_{z\in\C^n}|\widetilde{g}^{[k]}(z,z)|\right)^{\frac{1}{2^k}}.
\end{equation}
\end{theorem}

To prove Theorem \ref{Reproducing-Property}, we need the following lemma.

\begin{lemma}\label{lem:integral-estimate}
Let $g$ be a measurable function on $\C^n$ satisfying \eqref{eq:g-admissibility}. Assume that there is an $m\geq 1$ such that
$$C:=\sup_{z\in\C^n}\widetilde{g}^{[m]}(z,z)<\infty.$$
For $r>0$, let
$$E_r=\{z\in\C^n:|z|\leq r,\quad \max_{1\leq j\leq m}\widetilde{g}^{[j]}(z,z)\leq r\}.$$
Then for all $1\leq j\leq m$ and $r>0$ we have
\begin{equation}\label{eq:integral-on-Er}
\int_{\C^n}\left|\int_{E_r}\widetilde{g}^{[j-1]}(\zeta,u)\widetilde{\mathbbm 1}^{[0]}(u,w) \frac{ dv(u)}{\pi^n}\right|^2 \frac{dv(\zeta)}{\pi^n}\leq (4^nC)^{\frac{1}{2^{m-j}}},\quad \forall \,\,w\in\C^n,
\end{equation}
where $\widetilde{\mathbbm 1}^{[0]}$ is defined by \eqref{eq:1(z,w)-dfnt}.
\end{lemma}
\begin{proof}
By Definition \ref{Higer-order-dfnt}, for all $1\leq j\leq m$ we have
$$\widetilde{g}^{[j]}(z,z)=\frac{1}{\pi^n}\int_{\C^n}\left|\widetilde{g}^{[j-1]}(u,z)\right|^2\,dv(u)<\infty, \qquad\forall \,z\in\C^n.$$
For $w\in \C^n$ and $r>0$, we write
\begin{equation}\label{eq:Ij-dfnt}
I_j(w,r):=\int_{\C^n}\left|\int_{E_r}\widetilde{g}^{[j-1]}(\zeta,u)\widetilde{\mathbbm 1}^{[0]}(u,w) \frac{ dv(u)}{\pi^n}\right|^2 \frac{dv(\zeta)}{\pi^n}.
\end{equation}
We first show
\begin{equation}\label{eq:Ij-formula}
I_j(w,r)=\int_{E_r}\int_{E_r}\widetilde{g}^{[j]}(z,u)\widetilde{\mathbbm 1}^{[0]}(u,w)\widetilde{\mathbbm 1}^{[0]}(w,z)\frac{dv(z)}{\pi^n}\frac{dv(u)}{\pi^n}.
\end{equation}
Indeed, by \eqref{eq:gm-dfnt} and  Fubini's theorem we have
\begin{align*}
&I_j(w,r)=\int_{\C^n}\left|\int_{E_r}\widetilde{g}^{[j-1]}(\zeta,u)\widetilde{\mathbbm 1}^{[0]}(u,w) \frac{ dv(u)}{\pi^n}\right|^2 \frac{dv(\zeta)}{\pi^n}\nonumber\\
&=\int_{\C^n}\left(\int_{E_r}\widetilde{g}^{[j-1]}(\zeta,u)\widetilde{\mathbbm 1}^{[0]}(u,w) \frac{dv(u)}{\pi^n}\right)\left(\overline{\int_{E_r}\widetilde{g}^{[j-1]}(\zeta,z)\widetilde{\mathbbm 1}^{[0]}(z,w) \frac{dv(z)}{\pi^n}}\right)\frac{ dv(\zeta)}{\pi^n}\nonumber\\
&=\int_{E_r}\int_{E_r}\left(\int_{\C^n}\widetilde{g}^{[j-1]}(\zeta,u)\overline{\widetilde{g}^{[j-1]}(\zeta,z)}\frac{dv(\zeta)}{\pi^n}\right)\widetilde{\mathbbm 1}^{[0]}(u,w)\widetilde{\mathbbm 1}^{[0]}(w,z) \frac{dv(z)}{\pi^n}\frac{dv(u)}{\pi^n}\nonumber\\
&=\int_{E_r}\int_{E_r}\widetilde{g}^{[j]}(z,u)\widetilde{\mathbbm 1}^{[0]}(u,w)\widetilde{\mathbbm 1}^{[0]}(w,z) \frac{dv(z)}{\pi^n}\frac{dv(u)}{\pi^n},
\end{align*}
where the applicability of Fubini's theorem can be verified using the Cauchy-Schwarz inequality and the definition of $E_r$:
\begin{align*}
&\int_{E_r}\int_{E_r}\left(\int_{\C^n}|\widetilde{g}^{[j-1]}(\zeta,u)||\widetilde{g}^{[j-1]}(\zeta,z)|\frac{dv(\zeta)}{\pi^n}\right)|\widetilde{\mathbbm 1}^{[0]}(u,w)||\widetilde{\mathbbm 1}^{[0]}(w,z)| \frac{dv(z)}{\pi^n}\frac{dv(u)}{\pi^n}\\
&\leq \int_{E_r}\int_{E_r}\widetilde{g}^{[j]}(z,z)^{1/2}\widetilde{g}^{[j]}(u,u)^{1/2}|\widetilde{\mathbbm 1}^{[0]}(u,w)||\widetilde{\mathbbm 1}^{[0]}(w,z)| \frac{dv(z)}{\pi^n}\frac{dv(u)}{\pi^n}\\
&\leq r e^{-|w|^2}\left(\int_{\C^n}|e^{\langle u,w\rangle}|e^{-\frac{|u|^2}{2}}\frac{dv(u)}{\pi^n}\right)\left(\int_{\C^n}|e^{\langle z,w\rangle}|e^{-\frac{|z|^2}{2}} \frac{dv(z)}{\pi^n}\right)<\infty.
\end{align*}

Next, we show \eqref{eq:integral-on-Er} by induction. For $j=m$, by \eqref{eq:gm-CS}, \eqref{eq:1(z,w)-dfnt} and \eqref{eq:Ij-formula} we have
\begin{align*}
I_m(w,r)
&\leq \int_{E_r}\int_{E_r}|\widetilde{g}^{[m]}(z,u)||\widetilde{\mathbbm 1}^{[0]}(u,w)||\widetilde{\mathbbm 1}^{[0]}(w,z)|\frac{dv(z)}{\pi^n}\frac{dv(u)}{\pi^n}\\
&\leq \left(\sup_{z\in\C^n}|\widetilde{g}^{[m]}(z,z)|\right)\left(\int_{E_r}|\widetilde{\mathbbm 1}^{[0]}(u,w)|\frac{dv(u)}{\pi^n}\right)^2\\
&\leq   C\left(\frac{1}{\pi^n}\int_{\C^n}\big|e^{\langle u,w\rangle-\frac{|w|^2+|u|^2}{2}}\big|dv(u)\right)^2\\
&= C\left(\frac{1}{\pi^n}\int_{\C^n}e^{-\frac{|u-w|^2}{2}}dv(u)\right)^2\\
&=4^nC.
\end{align*}
We assume that \eqref{eq:integral-on-Er} holds for some $j$ with $2\leq j\leq m$, namely,
$$I_j(w,r)\leq(4^nC)^{\frac{1}{2^{m-j}}},\quad \forall\, w\in\C^n.$$
Then by \eqref{eq:Ij-dfnt}, \eqref{eq:Ij-formula} and the Cauchy-Schwarz inequality we have
\begin{align*}
I_{j-1}(w,r)
&\leq\left(\int_{E_r}\left|\int_{E_r}\widetilde{g}^{[j-1]}(z,u)\widetilde{\mathbbm 1}^{[0]}(u,w)\frac{dv(u)}{\pi^n}\right|^2 \frac{dv(z)}{\pi^n}\right)^{1/2}\\
&\quad \times \left(\frac{1}{\pi^n}\int_{E_r}|\widetilde{\mathbbm 1}^{[0]}(w,z)|^ 2v(z)\right)^{1/2}\\
&\leq\left(\int_{\C^n}\left|\int_{E_r}\widetilde{g}^{[j-1]}(z,u)\widetilde{\mathbbm 1}^{[0]}(u,w) \frac{dv(u)}{\pi^n}\right|^2 \frac{dv(z)}{\pi^n}\right)^{1/2}\\
&=I_j(w,r)^{1/2}\leq (4^nC)^{\frac{1}{2^{m-(j-1)}}}
\end{align*}
By induction, we get \eqref{eq:integral-on-Er}.
\end{proof}

Now, we are ready to prove Theorem \ref{Reproducing-Property}.

\begin{proof}[Proof of Theorem \ref{Reproducing-Property}]
We prove \eqref{eq:reproducing-gm} by induction. We first show that it is true for $k=0$:
\begin{align*}
\widetilde{g}^{[0]}(z,w)
&=\langle T_gk_w,\,k_z\rangle=\langle k_w,\,T_{\bar g}k_z\rangle\\
&=\frac{1}{\pi^n}\int_{\C^n}k_w(u)\overline{T_{\bar g}k_z(u)}e^{-|u|^2}dv(u)\\
&=\frac{1}{\pi^n}\int_{\C^n}\langle T_gk_u,\,k_z\rangle \langle k_w,k_u\rangle dv(u)\\
&=\frac{1}{\pi^n}\int_{\C^n}\widetilde{g}^{[0]}(z,u)\widetilde{\mathbbm 1}^{[0]}(u,w) dv(u).
\end{align*}
The integral converges absolutely by the Cauchy-Schwarz inequality.

Assume \eqref{eq:reproducing-gm} holds for $0\leq k<m$ and the integral converges absolutely. We will show
\begin{equation}\label{eq:g(k+1)-leq}
\sup_{z\in\C^n}\widetilde{g}^{[k+1]}(z,z)\leq (4^nC)^{\frac{1}{2^{m-k-1}}}.
\end{equation}
For $r>0$, let
$$E_r=\{z\in\C^n:|z|\leq r,\quad \max_{1\leq j\leq m}\widetilde{g}^{[j]}(z,z)\leq r\}.$$
Then the set $E_r$ exhaust $\C^n$ as $r\to\infty$, and thus
$$\lim_{r\to\infty}\frac{1}{\pi^n}\int_{E_r}\widetilde{g}^{[k]}(u,\zeta)\widetilde{\mathbbm 1}^{[0]}(\zeta,z)dv(\zeta)=\widetilde{g}^{[k]}(u,z),\quad \forall \, u,z\in\C^n.$$
Combining this with Fatou's lemma and Lemma \ref{lem:integral-estimate} gives
\begin{align*}
\widetilde{g}^{[k+1]}(z,z)
&=\frac{1}{\pi^n}\int_{\C^n}|\widetilde{g}^{[k]}(u,z)|^2dv(u)\\
&\leq \liminf_{r\to\infty} \frac{1}{\pi^n}\int_{\C^n}\left|\frac{1}{\pi^n}\int_{E_r}\widetilde{g}^{[k]}(u,\zeta)\widetilde{\mathbbm 1}^{[0]}(\zeta,z)dv(\zeta)\right|^2dv(u)\\
&\leq (4^nC)^{\frac{1}{2^{m-k-1}}},\quad \forall\,z\in\C^n.
\end{align*}
This proves \eqref{eq:g(k+1)-leq}. By the Cauchy-Schwarz inequality, we have
\begin{align}
&\quad \frac{1}{\pi^n}\int_{\C^n}\left(\frac{1}{\pi^n}\int_{\C^n}|\widetilde{g}^{[k]}(u,\zeta)||\widetilde{g}^{[k]}(u,z)|dv(u)\right)|\widetilde{\mathbbm 1}^{[0]}(\zeta,w)|\,dv(\zeta)\nonumber\\
&\leq \frac{1}{\pi^n}\int_{\C^n}\sqrt{\widetilde{g}^{[k+1]}(\zeta,\zeta)\widetilde{g}^{[k+1]}(z,z)}|\widetilde{\mathbbm 1}^{[0]}(\zeta,w)|\,dv(\zeta)\nonumber\\
&\leq (4^nC)^{\frac{1}{2^{m-k-1}}}\left(\frac{1}{\pi^n}\int_{\C^n}|\widetilde{\mathbbm 1}^{[0]}(\zeta,w)|\,dv(\zeta)\right)<\infty.\label{eq:Fubini-condition}
\end{align}
Then from \eqref{eq:Fubini-condition} and Fubini's theorem, we derive
\begin{align*}
\widetilde{g}^{[k+1]}(z,w)
&=\frac{1}{\pi^n}\int_{\C^n}\widetilde{g}^{[k]}(u,w)\overline{\widetilde{g}^{[k]}(u,z)}\,dv(u)\\
&=\frac{1}{\pi^n}\int_{\C^n}\left(\frac{1}{\pi^n}\int_{\C^n}\widetilde{g}^{[k]}(u,\zeta)\widetilde{\mathbbm 1}^{[0]}(\zeta,w)\,dv(\zeta)\right)\overline{\widetilde{g}^{[k]}(u,z)}\,dv(u)\\
&=\frac{1}{\pi^n}\int_{\C^n}\left(\frac{1}{\pi^n}\int_{\C^n}\widetilde{g}^{[k]}(u,\zeta)\overline{\widetilde{g}^{[k]}(u,z)}\,dv(u)\right)\widetilde{\mathbbm 1}^{[0]}(\zeta,w)\,dv(\zeta)\\
&=\frac{1}{\pi^n}\int_{\C^n}\widetilde{g}^{[k+1]}(z,\zeta)\widetilde{\mathbbm 1}^{[0]}(\zeta,w)dv(\zeta),
\end{align*}
and the integral converses absolutely by \eqref{eq:Fubini-condition}. This proves \eqref{eq:reproducing-gm} by induction.

Finally, we prove \eqref{eq:sup-compare}. If the right hand of \eqref{eq:sup-compare} is infinity, the inequality holds trivially. If the right hand of \eqref{eq:sup-compare} is finite, the inequality follows from \eqref{eq:reproducing-gm} and the Cauchy-Schwarz inequality. The Equality \eqref{eq:lim=sup} is a direct consequence of  \eqref{eq:sup-compare}.
\end{proof}

Our next goal is to compute the higher order two-variable Berezin transforms of certain special functions. We begin by radial symbols: $g(z)=g(|z|)$.

For $\beta=(\beta_1,\beta_2,\ldots,\beta_n)\in \mathbb N^n$, we write
$$z^{\beta}=z_1^{\beta_1}z_2^{\beta_2}\cdots z^{\beta_n},\quad |\beta|=\beta_1+\beta_2+\cdots+\beta_n,\quad \beta!=\beta_1!\beta_2!\cdots \beta_n!.$$
An orthonormal basis of $F^2(\C^n)$ is given by
$$\big\{e_{\beta}:\beta\in \mathbb N^n\big\}$$
where $e_{\beta}(z)=\frac{z^{\beta}}{\sqrt{\beta!}}$.

In order to construct examples later we need the following formula about higher order two-variable Berezin transforms $\widetilde{g}^{[m]}$ for a radial measurable function $g$.
\begin{proposition}\label{prop:radial-symbol}
Let $g$ be a radial measurable function on $\C^n$ satisfying \eqref{eq:g-admissibility}. Then for every integer $m\geq 0$ the $m$-th two-variable Berezin transform of $g$ is given by
\begin{equation}\label{eq:Radial-gm}
\widetilde{g}^{[m]}(z,w)=
\begin{cases}
e^{-\frac{|z|^2+|w|^2}{2}}\sum_{j=0}^\infty\mu_j\frac{ \langle z,\,w\rangle^j}{j!},& m=0,\\\noalign{\vskip 6pt}
e^{-\frac{|z|^2+|w|^2}{2}}\sum_{j=0}^\infty|\mu_j|^{2^m}\frac{ \langle z,\,w\rangle^j}{j!},& m\geq 1,
\end{cases}
\end{equation}
where series converges absolutely and locally uniformly on $\C^n\times\C^n$ and
\begin{equation}\label{eq:muj-dfnt}
\mu_j=\frac{2}{\Gamma(j+n)}\int_0^\infty g(r)r^{2(j+n)-1}e^{-r^2}\,dr.
\end{equation}
\end{proposition}
\begin{proof}
We first show
\begin{equation}\label{eq:muj-estimate}
|\mu_j|\leq 2^j\|g\|_{L^2(\C^n,d\lambda)},\quad j\geq 0.
\end{equation}
Using the polar coordinates (see \cite[Section 1.4.3]{Rudin} for example), we have
\begin{align}
\|g\|_{L^2(\C^n,d\lambda)}^2
&=\frac{1}{\pi^n}\int_{\C^n}|g(z)|^2e^{-|z|^2}dv(z) \nonumber\\
&=\frac{2}{(n-1)!}\int_{0}^{\infty}|g(r)|^2r^{2n-1}e^{-r^2}dr.\label{eq:g-2norm}
\end{align}
An application of the Cauchy-Schwarz inequality to \eqref{eq:muj-dfnt} gives
\begin{align}
|\mu_j|
&\leq\frac{2}{\Gamma(j+n)}\int_0^\infty |g(r)|r^{2(j+n)-1}e^{-r^2}\,dr=\frac{2}{\Gamma(j+n)}\int_0^\infty |g(r)|r^{2j}(r^{2n-1}e^{-r^2})\,dr\nonumber\\
&\leq \frac{2}{\Gamma(j+n)}\left(\int_0^\infty |g(r)|^2r^{2n-1}e^{-r^2}\,dr\right)^{1/2}\left(\int_0^\infty r^{4j+2n-1}e^{-r^2}\,dr\right)^{1/2}\nonumber\\
&= \frac{2}{\Gamma(j+n)}\left(\int_0^\infty |g(r)|^2r^{2n-1}e^{-r^2}\,dr\right)^{1/2}\left(\frac{1}{2}\int_0^\infty r^{2j+n-1}e^{-r}\,dr\right)^{1/2}\nonumber\\
&=\|g\|_{L^2(\C^2,d\lambda)}\frac{\sqrt{(n-1)!\Gamma(2j+n)}}{\Gamma(j+n)}.\label{eq:g-integral}
\end{align}
where the last equality follows from \eqref{eq:g-2norm}. This implies
\begin{equation}\label{eq:muj-estimate1}
|\mu_j|^2\leq \|g\|_{L^2(\C^2,d\lambda)}^2\frac{(n-1)!\Gamma(2j+n)}{\Gamma(j+n)^2}.
\end{equation}
For $j\geq 1$, we have
\begin{equation}\label{eq:Gamma}
\frac{(n-1)!\Gamma(2j+n)}{\Gamma(j+n)^2} =\prod_{l=0}^{j-1}\frac{n+j+l}{n+l}\le\prod_{l=0}^{j-1}\frac{1+j+l}{1+l}
 =\binom{2j}{j}\leq4^j.
 \end{equation}
Then \eqref{eq:muj-estimate} follows from \eqref{eq:muj-estimate1} and \eqref{eq:Gamma}.

From \eqref{eq:muj-estimate}, we conclude that, for any $m\geq 1$, the series in \eqref{eq:Radial-gm} converges absolutely and locally uniformly on $\C^n\times\C^n$:
$$\sum_{j=0}^\infty|\mu_j|^{2^m}\frac{ |\langle z,\,w\rangle|^j}{j!}\leq \|g\|_{L^2(\C^n,d\lambda)}^{2^m}\sum_{j=0}^\infty\frac{ (2^{2^m}|z||w|)^j}{j!}=\|g\|_{L^2(\C^n,d\lambda)}^{2^m}e^{2^{2^m}|z||w|}.$$

We now turn to prove \eqref{eq:Radial-gm} for $m=1$.  Let $\mathbb S_n$ denote the unit sphere of $\C^n$. The normalized surface area measure on $\mathbb S_n$ will be denoted by $d\sigma$. Then we have
$$dv(z)=\frac{2\pi^n}{(n-1)!}r^{2n-1}dr d\sigma(\zeta),\quad z=r\zeta;$$
see \cite[Section 1.4.3]{Rudin} for example. Since $gk_w\in L^2(\C^n,d\lambda)$ for all $w\in \C^n$, by \cite[Proposition 1.4.9]{Rudin} and Fubini's theorem we have
\begin{align}
\langle T_gk_w,\,e_{\beta}\rangle
&=\int_{\C^n}g(z)k_w(z)\overline{e_{\beta}(z)}d\lambda(z)\nonumber\\
&=\frac{1}{\pi^n\sqrt{\beta!}}e^{-\frac{|w|^2}{2}}\int_{\C^n}g(z)e^{\langle z,w\rangle}\overline{z}^{\beta}e^{-|z|^2}dv(z)\nonumber\\
&=\frac{1}{\sqrt{\beta!}}e^{-\frac{|w|^2}{2}}\int_{0}^{\infty}g(r)r^{|\beta|+2n-1}e^{-r^2}\left(\frac{2}{(n-1)!}\int_{\mathbb S_n}e^{\langle r\zeta,w\rangle}\overline{\zeta}^{\beta}d\sigma(\zeta)\right)dr\nonumber\\
&=e^{-\frac{|w|^2}{2}}\frac{\bar{w}^{\beta}}{\sqrt{\beta!}}\int_{0}^{\infty}g(r)r^{2|\beta|+2n-1}e^{-r^2}\left(\frac{2}{(n-1)!\beta!}\int_{\mathbb S_n}|\zeta^{\beta}|^2d\sigma(\zeta)\right)dr\nonumber\\
&=e^{-\frac{|w|^2}{2}}\overline{e_{\beta}(w)}\frac{2}{\Gamma(|\beta|+n)}\int_{0}^{\infty}g(r)r^{2|\beta|+2n-1}e^{-r^2}dr\nonumber\\
&=e^{-\frac{|w|^2}{2}}\mu_{|\beta|}\overline{e_{\beta}(w)}.\label{eq:radial-eigen}
\end{align}
As a result, we have
$$T_gk_w(z)=e^{-\frac{|w|^2}{2}}\sum_{\beta\in \mathbb N^n}\mu_{|\beta|}\overline{e_{\beta}(w)}e_{\beta}(z).$$
Combining this with \eqref{eq:g1-formula}, we obtain
\begin{align*}
\widetilde{g}^{[0]}(z,w)
&=\langle T_gk_w,\,k_z\rangle=e^{-\frac{|w|^2+|z|^2}{2}}\sum_{\beta\in \mathbb N^n}\mu_{|\beta|}\overline{e_{\beta}(w)}e_{\beta}(z)\\
&=e^{-\frac{|w|^2+|z|^2}{2}}\sum_{j=0}^{\infty}\mu_j\sum_{\beta\in \mathbb N^n,|\beta|=j}\frac{\bar{w}^{\beta}z^{\beta}}{\beta!}\\
&=e^{-\frac{|w|^2+|z|^2}{2}}\sum_{j=0}^{\infty}\mu_j\frac{\langle z,w\rangle^j}{j!}.
\end{align*}
and
\begin{align}
\widetilde{g}^{[1]}(z,w)
&=\langle T_gk_w,\,T_gk_z\rangle=e^{-\frac{|w|^2+|z|^2}{2}}\sum_{\beta\in \mathbb N^n}|\mu_{|\beta|}|^2\overline{e_{\beta}(w)}e_{\beta}(z)\nonumber\\
&=e^{-\frac{|w|^2+|z|^2}{2}}\sum_{j=0}^{\infty}|\mu_j|^2\sum_{\beta\in \mathbb N^n,|\beta|=j}\frac{\bar{w}^{\beta}z^{\beta}}{\beta!}\nonumber\\
&=e^{-\frac{|w|^2+|z|^2}{2}}\sum_{j=0}^{\infty}|\mu_j|^2\frac{\langle z,w\rangle^j}{j!}.\label{eq:radial-case-m=1}
\end{align}

Finally, we prove \eqref{eq:Radial-gm} for $m\geq 1$ by induction. The case $m=1$ has been proved. Assume \eqref{eq:Radial-gm} is true for $m$. Similarly to \eqref{eq:radial-case-m=1}, we have
$$\widetilde{g}^{[m]}(z,w)=e^{-\frac{|w|^2+|z|^2}{2}}\sum_{\beta\in \mathbb N^n}|\mu_{|\beta|}|^{2^m}\overline{e_{\beta}(w)}e_{\beta}(z).$$
Then
\begin{align*}
\widetilde{g}^{[m+1]}(z,w)
&=\frac{1}{\pi^n}\int_{\C^n}\widetilde{g}^{[m]}(u,w)\overline{\widetilde{g}^{[m]}(u,z)}\,dv(u)\\
&=e^{-\frac{|w|^2+|z|^2}{2}}\sum_{\beta\in \mathbb N^n}|\mu_{|\beta|}|^{2^{m+1}}\overline{e_{\beta}(w)}e_{\beta}(z)\\
&=e^{-\frac{|w|^2+|z|^2}{2}}\sum_{j=0}^{\infty}|\mu_j|^{2^{m+1}}\sum_{\beta\in \mathbb N^n,|\beta|=j}\frac{\bar{w}^{\beta}z^{\beta}}{\beta!}\nonumber\\
&=e^{-\frac{|w|^2+|z|^2}{2}}\sum_{j=0}^{\infty}|\mu_j|^{2^{m+1}}\frac{\langle z,w\rangle^j}{j!},
\end{align*}
where the third equality follows from the fact that the series converges absolutely. Then Equality \eqref{eq:Radial-gm} follows by induction.
\end{proof}

\begin{remark}\label{remark}
If $g$ is a radial measurable function on $\C^n$ satisfying \eqref{eq:g-admissibility}, then
$$
(T_ge_{\beta})(z)=\mu_{|\beta|}e_{\beta}(z),\quad \beta \in \mathbb N^n,
$$
where $\mu_j$ is define by \eqref{eq:muj-dfnt} for integer $j\geq 0$. Indeed, by \eqref{eq:radial-eigen} we have
$$(T_ge_{\beta})(z)=e^{\frac{|z|^2}{2}}\langle T_ge_{\beta},\,k_z\rangle=e^{\frac{|z|^2}{2}}\overline{\langle T_gk_z ,\,e_{\beta}\rangle}=\mu_{|\beta|}e_{\beta}(z).$$
\end{remark}

We then compute the higher order two-variable Berezin transforms of functions on $\C^n$ that depend only on the real part of the variable. Before proceeding, we introduce some notations and recall the basic definitions related to the short-time Fourier transform.

For $z\in\C^n$, we write
$$\operatorname{Re}z=(\operatorname{Re}z_1,\operatorname{Re}z_2,\ldots,\operatorname{Re}z_n),\quad \operatorname{Im}z=(\operatorname{Im}z_1,\operatorname{Im}z_2,\ldots,\operatorname{Im}z_n)$$
Then each $z$ in $\C^n$ can be written as $z=x+iy$ with $x,y\in \R^n$. Let $\phi$ denote the following normalized Gaussian function on $\R^n$:
\begin{equation}\label{eq:gaussian-window}
 \phi(x)=\left(\frac{2}{\pi}\right)^{\frac{n}{4}}e^{-|x|^2},\quad x\in \R^n.
\end{equation}
Define the translation operator and the modulation operator on $L^2(\R^n)$ by
$$(\tau_xf)(u)=f(u-x),\qquad (M_\omega f)(u)=e^{2\pi i\omega\cdot u}f(u).$$
The short-time Fourier transform of a function $f\in L^2(\R^n)$ with respect to Gaussian window $\phi$ is defined by
\begin{equation}\label{eq:stft-dfnt}
 V_{\phi}f(x,\omega)=\langle f,M_\omega \tau_x\phi\rangle_{L^2(\R^n)}=\int_{\R^n}f(y)\phi(y-x)e^{-2\pi i\omega\cdot y}\,dy,
\end{equation}
where $\omega\cdot y$ is the inner product of $\omega$ and $x$ in $\R^n$. Clearly, we have
\begin{equation}\label{eq:stft-Fourier}
V_{\phi}f(x,\omega)=\widehat{f\tau_x\phi}(\omega),
\end{equation}
where $\widehat{f\tau_x\phi}$ is the Fourier transform of $f\tau_x\phi$. We refer to \cite{Gr} for further details on short-time Fourier transform.

For $z=x+iy$ with $x,y\in \R^n$, we define a function $\psi_z$ in $L^2(\R^n)$ by
\begin{equation}\label{eq:psi-z-dfn}
 \psi_z(u)=e^{i x\cdot y}M_{-\frac{y}{\pi}}\tau_x\phi(u),\quad u\in \R^n.
\end{equation}
Then for $z=x+iy$ we have
\begin{equation}\label{eq:psi-z-formula}
\psi_z(u)=\left(\frac{2}{\pi}\right)^{\frac{n}{4}}e^{ix\cdot y}e^{-2iy\cdot u}e^{-|u-x|^2}
\end{equation}
and
\begin{equation}\label{eq:f-psi-z-inner}
 \langle f,\psi_z\rangle_{L^2(\R^n)}=e^{-ix\cdot y}V_{\phi}f\left(x,-\frac{y}{\pi}\right).
 \end{equation}
Indeed, $\psi_z$ and $k_z$ satisfy (see \cite[Theorem 3.4.3]{Gr} and its proof)
\begin{equation}\label{eq:psiz-kz-relation}
\mathcal B\psi_z=k_z,\quad z\in\C^n,
\end{equation}
where $\mathcal B$ is the Bargmann transform from $L^2(\R^n)$ onto $F^2(\C^n)$ defined by
$$\mathcal Bf(z)=\left(\frac{2}{\pi}\right)^{\frac{n}{4}}\int_{\R^n}f(x)e^{2x\cdot z-x\cdot x-\frac{z^2}{2}}dx,\quad x\cdot z=\sum_{j=1}^nx_jz_j,\,\,z^2=\sum_{j=1}^nz_j^2.$$

For $t>0$, the heat transform $\mathcal{H}_{t}g(z)$ of $g$ on $\C^n$ is defined by
\begin{equation}\label{eq:heat-transform-dfnt}
\mathcal{H}_{t}g(z)=\frac{1}{(t\pi)^n} \int_{\mathbb{C}^n} g(w) e^{-\frac{|z-w|^{2}}{t}} dv(w), \quad z \in \mathbb{C}^n.
\end{equation}
In particular, if $g$ depends only on the real part of the variable ($g(z)=g(\operatorname{Re}z)$), then $\mathcal{H}_{t}g(z)=\mathcal{H}_{t}g(\operatorname{Re}z)$ and
$$\mathcal{H}_{t}g(x)=\frac{1}{(t\pi)^{\frac{n}{2}}} \int_{\R^n} g(u) e^{-\frac{|x-u|^{2}}{t}} du, \quad x \in \R^n.$$

\begin{lemma}\label{lemma-g0-real}
Let $g$ be a measurable function on $\C^n$ satisfying \eqref{eq:g-admissibility}, and suppose that $g(z)=g({\rm Re}\,z)$. Then
$$\widetilde{g}^{[0]}(z,w)=\int_{\R^n}\mathcal H_{\frac{1}{2}}g(u)\psi_w(u)\overline{\psi_z(u)}du.$$
\end{lemma}
\begin{proof}
Since the Bargmann transform $\mathcal B$ is  a unitary operator from $L^2(\R^n)$ onto $F^2(\C^n)$, by \eqref{eq:psiz-kz-relation} we have
\begin{equation}\label{eq:psi-z-k-z}
\langle\psi_z,\,\psi_w\rangle_{L^2(\R^n)}=\langle k_z,\,k_w\rangle_{F^2(\C^n)},\quad z,w\in\C^n.
\end{equation}
Combining this with \eqref{eq:f-psi-z-inner} and Fubini's theorem gives
\begin{align}
\widetilde{g}^{[0]}(z,w)
&=\int_{\C^n}g(\zeta)k_w(\zeta)\overline{k_z(\zeta)}\,d\lambda(\zeta)\nonumber\\
&=\frac{1}{\pi^n}\int_{\C^n}g(\operatorname{Re}\zeta)\langle k_w,k_\zeta\rangle\overline{\langle k_z,k_\zeta\rangle}\,dv(\zeta)\nonumber\\
&=\frac{1}{\pi^n}\int_{\C^n}g(\operatorname{Re}\zeta)\langle\psi_w,\psi_\zeta\rangle\overline{\langle\psi_z,\psi_\zeta\rangle}\,dv(\zeta)\nonumber\\
&=\frac{1}{\pi^n}\int_{\R^n}\int_{\R^n}g(x)V_{\phi}\psi_w\left(x,-\frac{y}{\pi}\right)\overline{V_{\phi}\psi_z\left(x,-\frac{y}{\pi}\right)}dxdy\nonumber\\
&=\int_{\R^n}g(x)\left(\int_{\R^n}V_{\phi}\psi_w\left(x,y\right)\overline{V_{\phi}\psi_z\left(x,y\right)}dy\right)dx.\label{eq:g0-real}
\end{align}
By \eqref{eq:stft-Fourier} and Plancherel's theorem, we have
\begin{align}
\int_{\R^n}V_{\phi}\psi_w\left(x,y\right)\overline{V_{\phi}\psi_z\left(x,y\right)}dy
&=\int_{\R^n}\widehat{\psi_w\tau_x\phi}(y)\overline{\widehat{\psi_z\tau_x\phi}(y)}dy\nonumber\\
&=\int_{\R^n}\psi_w(y)(\tau_x\phi)(y)\overline{\psi_z(y)(\tau_x\phi)(y)}dy\nonumber\\
&=\int_{\R^n}|\phi(y-x)|^2\psi_w(y)\overline{\psi_z(y)}dy.\label{eq:Vphi-psi}
\end{align}
Inserting this into \eqref{eq:g0-real} and then using Fubini's theorem again yields
\begin{align*}
\widetilde{g}^{[0]}(z,w)
&=\int_{\R^n}g(x)\left(\int_{\R^n}|\phi(u-x)|^2\psi_w(u)\overline{\psi_z(u)}du\right)dx\\
&=\int_{\R^n}\left(\int_{\R^n}g(x)|\phi(x-u)|^2dx\right)\psi_w(u)\overline{\psi_z(u)}du\\
&=\int_{\R^n}\mathcal H_{\frac{1}{2}}g(u)\psi_w(u)\overline{\psi_z(u)}du.
\end{align*}
Here, the applicability of Fubini's theorem is verified as follows. By the Cauchy-Schwarz inequality, Plancherel's theorem, \eqref{eq:f-psi-z-inner} and \eqref{eq:psi-z-k-z}, we have
\begin{align*}
\int_{\R^n}\int_{\R^n}\big(|g(x)||\psi_w(u)|\big)|\psi_z(u)||\phi(u-x)|^2 dudx
\leq \sqrt{I_wI_z},
\end{align*}
where
$$I_z=\int_{\R^n}\int_{\R^n}|\psi_z(u)|^2|\phi(u-x)|^2 dudx=\|\psi_z\|_{L^2(\R^n)}^2\|\phi\|_{L^2(\R^n)}^2=1,$$
and
\begin{align*}
I_w
&=\int_{\R^n}|g(x)|^2\int_{\R^n}|\psi_w(u)|^2|\phi(u-x)|^2dudx=\int_{\R^n}|g(x)|^2\int_{\R^n}|(\psi_w\tau_x\phi)(u)|^2dudx\\
&=\int_{\R^n}|g(x)|^2\int_{\R^n}|(\widehat{\psi_w\tau_x\phi})(u)|^2dudx=\int_{\R^n}|g(x)|^2\int_{\R^n}|V_{\phi}\psi_w\left(x,y\right)|^2dydx\\
&=\frac{1}{\pi^n}\int_{\R^n}|g(x)|^2\int_{\R^n}|V_{\phi}\psi_w\left(x,-\frac{y}{\pi}\right)|^2dydx\\
&=\frac{1}{\pi^n}\int_{\R^n}\int_{\R^n}|g(x)|^2|\langle \psi_w,\,\psi_{x+iy}\rangle_{L^2(\R^n)}|^2dydx\\
&=\frac{1}{\pi^n}\int_{\C^n}|g(\operatorname{Re}\zeta)|^2|\langle k_w,\,k_{\zeta}\rangle_{F^2(\C^n)}|^2dv(\zeta)\\
&=\frac{1}{\pi^n}\int_{\C^n}|g(\operatorname{Re}\zeta)k_w(\zeta)|^2e^{-|\zeta|^2}dv(\zeta)\\
&=\|gk_w\|_{L^2(\C^n,d\lambda)}^2<\infty.
\end{align*}
We complete the proof.
\end{proof}

The following proposition gives a formula $\widetilde{g}^{[k]}$ for a special class of functions $g$.
\begin{proposition}\label{prop:HBerezin-g-real-part}
Let $g$ be a measurable function on $\C^n$ satisfying
\eqref{eq:g-admissibility}, and suppose that $g(z)=g({\rm Re}\,z)$.
For each integer $m\geq 1$, if
$$
\int_{\R^n}|\mathcal H_{\frac{1}{2}}g(u)|^{2^m}|\psi_z(u)|^2\,du<\infty \qquad\text{for every }z\in\C^n,
$$
then for all $1\leq k\leq m$ we have
\begin{equation}\label{eq:widetilde-gk-real}
\widetilde{g}^{[k]}(z,w)=\int_{\R^n}|\mathcal H_{\frac{1}{2}}g(u)|^{2^k}\psi_w(u)\overline{\psi_z(u)}du,\qquad z,w\in\C^n.
\end{equation}
\end{proposition}
\begin{proof}
We first show the case $k=1$. By Lemma \ref{lemma-g0-real} and \eqref{eq:f-psi-z-inner}, for $z=x+iy$ we have
$$\widetilde{g}^{[0]}(z,w)=\big\langle(\mathcal H_{\frac{1}{2}}g)\psi_w,\,\psi_z\big\rangle_{L^2(\R^n)}=e^{-ix\cdot y}V_{\phi}\big[(\mathcal H_{\frac{1}{2}}g)\psi_w\big]\left(x,-\frac{y}{\pi}\right).$$
As a result, we have
\begin{align}
\widetilde{g}^{[1]}(z,w)
&=\frac{1}{\pi^n}\int_{\C^n}\widetilde{g}^{[0]}(u,w)\overline{\widetilde{g}^{[0]}(u,z)}dv(u)\nonumber\\
&=\frac{1}{\pi^n}\int_{\R^n}\int_{\R^n}V_{\phi}\big[(\mathcal H_{\frac{1}{2}}g)\psi_w\big]\left(x,-\frac{y}{\pi}\right)\overline{V_{\phi}\big[(\mathcal H_{\frac{1}{2}}g)\psi_z\big]\left(x,-\frac{y}{\pi}\right)}dxdy\nonumber\\
&=\int_{\R^n}\int_{\R^n}V_{\phi}\big[(\mathcal H_{\frac{1}{2}}g)\psi_w\big]\left(x,y\right)\overline{V_{\phi}\big[(\mathcal H_{\frac{1}{2}}g)\psi_z\big]\left(x,y\right)}dxdy\nonumber\\
&=\big\langle (\mathcal H_{\frac{1}{2}}g)\psi_w,\,(\mathcal H_{\frac{1}{2}}g)\psi_z\big\rangle_{L^2(\R^{n})}\|\phi\|_{L^2(\R^n)}^2\nonumber\\
&=\int_{\R^n}|\mathcal H_{\frac{1}{2}}g(u)|^{2}\psi_w(u)\overline{\psi_z(u)}du,\label{eq:g1-real}
\end{align}
where the second-to-last equality follows from Moyal's identity; see \cite[Theorem 3.2.1]{Gr} for exmaple.

We next prove the general case by induction. Since $|\psi_z(u)|^2\,du$ is a probability measure, we derive from the Cauchy-Schwarz inequality and the assumption that, for $1\leq j<m$,
$$\int_{\R^n}|\mathcal H_{\frac{1}{2}}g(u)|^{2^j}|\psi_z(u)|^2\,du<\infty \qquad\text{for every }z\in\C^n.$$
We assume that \eqref{eq:widetilde-gk-real} is true for $k=j$ with $1\leq j<m$, that is,
$$
\widetilde{g}^{[j]}(z,w)=\int_{\R^n}|\mathcal H_{\frac{1}{2}}g(u)|^{2^j}\psi_w(u)\overline{\psi_z(u)}\,du,\qquad z,w\in\C^n.
$$
Then by \eqref{eq:f-psi-z-inner}, for $z=x+iy$ we have
$$\widetilde{g}^{[j]}(z,w)=\big\langle|\mathcal H_{\frac{1}{2}}g|^{2^j}\psi_w,\,\psi_z\big\rangle_{L^2(\R^n)}=e^{-ix\cdot y}V_{\phi}\big[|\mathcal H_{\frac{1}{2}}g|^{2^j}\psi_w\big]\left(x,-\frac{y}{\pi}\right).$$
Similarly to \eqref{eq:g1-real}, we have
\begin{align*}
\widetilde{g}^{[j+1]}(z,w)
&=\frac{1}{\pi^n}\int_{\C^n}\widetilde{g}^{[j]}(u,w)\overline{\widetilde{g}^{[j]}(u,z)}dv(u)\\
&=\int_{\R^n}\int_{\R^n}V_{\phi}\big[|\mathcal H_{\frac{1}{2}}g|^{2^j}\psi_w\big]\left(x,y\right)\overline{V_{\phi}\big[|\mathcal H_{\frac{1}{2}}g|^{2^j}\psi_z\big]\left(x,y\right)}dxdy\\
&=\big\langle |\mathcal H_{\frac{1}{2}}g|^{2^j}\psi_w,\,|\mathcal H_{\frac{1}{2}}g|^{2^j}\psi_z\big\rangle_{L^2(\R^{n})}\|\phi\|_{L^2(\R^n)}^2\\
&=\int_{\R^n}|\mathcal H_{\frac{1}{2}}g(u)|^{2^{j+1}}\psi_w(u)\overline{\psi_z(u)}du.
\end{align*}
Thus Equation \eqref{eq:widetilde-gk-real} holds for $k=j+1$. By induction, \eqref{eq:widetilde-gk-real} is true for all $1\leq k\leq m$. We complete the proof.
\end{proof}

We conclude this section with the following proposition.

\begin{proposition}\label{prop:gk-exponential-decay}
Let $g$ be a measurable function on $\C^n$ satisfying \eqref{eq:g-admissibility}. If there are $k\geq0$ and two positive constants $A$ and $B$ such that
$$|\widetilde{g}^{[k]}(z,w)|\leq Ae^{-\frac{B}{2}|z-w|^2},$$
then for $m\geq k$ we have
$$|\widetilde{g}^{[m]}(z,w)|\leq \frac{A^{2^{m-k}}2^{[2^{m-k}-(m-k+1)]n}}{B^{(2^{m-k}-1)n}}e^{-\frac{B}{2^{m-k+1}}|z-w|^2}.$$
\end{proposition}
\begin{proof}
We prove by induction. The case $m=k$ follows from the assumption. We assume that the result is true for $m$. Then by \eqref{eq:gm-dfnt}, we have
\begin{align*}
&|\widetilde{g}^{[m+1]}(z,w)|\\
&\leq \frac{1}{\pi^n}\int_{\C^n}\big|\widetilde{g}^{[m]}(u,w)\big|\big|\widetilde{g}^{[m]}(u,z)\big|\,dv(u)\\
&\leq\left(\frac{A^{2^{m-k}}2^{[2^{m-k}-(m-k+1)]n}}{B^{(2^{m-k}-1)n}}\right)^2 \int_{\C^n}e^{-\frac{B}{2^{m-k+1}}(|u-w|^2+|u-z|^2)}\frac{dv(u)}{\pi^n}\\
&=\left(\frac{A^{2^{m-k}}2^{[2^{m-k}-(m-k+1)]n}}{B^{(2^{m-k}-1)n}}\right)^2 \int_{\C^n}e^{-\frac{B}{2^{m-k+1}}\left(2\big|u-\frac{w+z}{2}\big|^2+\frac{|w-z|^2}{2}\right)}\frac{dv(u)}{\pi^n}\\
&=\left(\frac{A^{2^{m-k}}2^{[2^{m-k}-(m-k+1)]n}}{B^{(2^{m-k}-1)n}}\right)^2 e^{-\frac{B}{2^{m-k+2}}|z-w|^2}\int_{\C^n}e^{-\frac{B}{2^{m-k}}\big|u-\frac{w+z}{2}\big|^2}\frac{dv(u)}{\pi^n}\\
&=\frac{A^{2^{m-k+1}}2^{[2^{m-k+1}-(m-k+2)]n}}{B^{(2^{m-k+1}-1)n}}e^{-\frac{B}{2^{m-k+2}}|z-w|^2}.
\end{align*}
This completes the proof.
\end{proof}

\section{Criteria for Boundedness and compactness }\label{sec:Criteria}

We first give the proof of Theorem \ref{thm:bddness}, which characterizes the boundedness of the Toeplitz operators on $F^2(\C^n)$ in terms of higher order two-variable Berezin transforms.

\begin{proof}[Proof of Theorem \ref{thm:bddness}]
\emph{Necessity}: Assume $T_g$ is bounded on $F^2(\C^n)$. Since
$$\widetilde{g}^{[0]}(z,w)=\langle T_gk_w,\,k_z\rangle=e^{-\frac{|z|^2}{2}}T_gk_w(z),$$
we have
$$|\widetilde{g}^{[0]}(z,w)|\leq \|T_g\|,\quad \forall\,z,w\in\C^n,$$
and
\begin{align}
\widetilde{g}^{[1]}(z,w)
&=\frac{1}{\pi^n}\int_{\C^n}\widetilde{g}^{[0]}(u,w)\overline{\widetilde{g}^{[0]}(u,z)}dv(u)\nonumber\\
&=\frac{1}{\pi^n}\int_{\C^n}T_gk_w(u)\overline{T_gk_z(u)}e^{-|u|^2}dv(u)\nonumber\\
&=\langle T_gk_w,\,T_gk_z\rangle=\langle T_g^{\ast}T_gk_w,\,k_z\rangle.\label{eq:casem=1}
\end{align}
Next, we show, by induction, that, for $m\geq 1$,
\begin{equation}\label{eq:gm-formula}
\widetilde{g}^{[m]}(z,w)=\big\langle (T_g^{\ast}T_g)^{2^{m-1}}k_w,\,k_z\big\rangle,\quad z,w\in\C^n.
\end{equation}
The case $m=1$ follows from \eqref{eq:casem=1}. Assume \eqref{eq:gm-formula} is true for $m$. Then we have
\begin{align*}
\widetilde{g}^{[m+1]}(z,w)
&=\frac{1}{\pi^n}\int_{\C^n}\widetilde{g}^{[m]}(u,w)\overline{\widetilde{g}^{[m]}(u,z)}dv(u)\\
&=\frac{1}{\pi^n}\int_{\C^n}\big\langle (T_g^{\ast}T_g)^{2^{m-1}}k_w,\,k_u\big\rangle\overline{\big\langle (T_g^{\ast}T_g)^{2^{m-1}}k_z,\,k_u\big\rangle}dv(u)\\
&=\frac{1}{\pi^n}\int_{\C^n}(T_g^{\ast}T_g)^{2^{m-1}}k_w(u)\overline{ (T_g^{\ast}T_g)^{2^{m-1}}k_z(u)}e^{-|u|^2}dv(u)\\
&=\big\langle (T_g^{\ast}T_g)^{2^{m-1}}k_w,\, (T_g^{\ast}T_g)^{2^{m-1}}k_z \big\rangle\\
&=\big\langle (T_g^{\ast}T_g)^{2^{m}}k_w,\, k_z \big\rangle.
\end{align*}
This proves \eqref{eq:gm-formula}. Then applying the Cauchy-Schwarz inequality to \eqref{eq:gm-formula} yields, for any $m\geq 1$ and all $z,w\in\C^n$,
$$|\widetilde{g}^{[m]}(z,w)|\leq \|(T_g^{\ast}T_g)^{2^{m-1}}\|\leq \|T_g\|^{2^m}.$$
It follows that
\begin{equation}\label{eq:Tg-norm1}
\sup_{m\geq 0}\Big(\sup_{z\in \C^n}\big|\widetilde{g}^{[m]}(z,z)\big|\Big)^{\frac{1}{2^m}}\leq \|T_g\|.
\end{equation}

\emph{Sufficiency}: Assume
$$C:=\sup_{m\geq 0}\Big(\sup_{z\in\C^n}\big|\widetilde{g}^{[m]}(z,z)\big|\Big)^{\frac{1}{2^m}}<\infty.$$
Then for $m\geq 0$ we have
\begin{equation}\label{eq:gm-leq-C}
|\widetilde{g}^{[m]}(z,z)|\leq C^{2^m},\quad z\in\C^n.
\end{equation}

We first show that the integral operator $A$, defined by
\begin{equation}\label{eq:dfnt-AOper}
Af(z)=\frac{1}{\pi^n}\int_{\C^n}f(w)\widetilde{g}^{[0]}(z,w)dv(w),
\end{equation}
is a bounded operator from $L^2(\C^n,\frac{dv}{\pi^n})$ to $L^2(\C^n,\frac{dv}{\pi^n})$ with $\|A\|\leq C$. To this end, we introduce some auxiliary integral operators.

For an integer $m\geq 0$ and $f\in L^1(\C^n,\frac{dv}{\pi^n})\cap L^2(\C^n,\frac{dv}{\pi^n})$, we define
$$(A_mf)(z)=\frac{1}{\pi^n}\int_{\C^n}f(w)\widetilde{g}^{[m]}(z,w)\,dv(w),\quad z\in \C^n.$$
Then $A_0=A$. We will show that, for all $m\geq 0$,
$$A_mf\in L^2\Big(\C^n,\frac{dv}{\pi^n}\Big),\qquad\forall\, f\in  L^1\Big(\C^n,\frac{dv}{\pi^n}\Big)\cap L^2\Big(\C^n,\frac{dv}{\pi^n}\Big).$$
We denote the norms on $L^1\Big(\C^n,\frac{dv}{\pi^n}\Big)$ and $L^2\Big(\C^n,\frac{dv}{\pi^n}\Big)$ by $\|\cdot\|_1$ and $\|\cdot\|_2$, respectively. For $f\in  L^1(\C^n,\frac{dv}{\pi^n})\cap L^2(\C^n,\frac{dv}{\pi^n})$, an application of Minkowski integral inequality gives
\begin{align}
\|A_mf\|_{2}
&=\left(\frac{1}{\pi^n}\int_{\C^n}\left|\frac{1}{\pi^n}\int_{\C^n}f(w)\widetilde{g}^{[m]}(z,w)\,dv(w)\right|^2dv(z)\right)^{1/2}\nonumber\\
&\leq \left(\frac{1}{\pi^n}\int_{\C^n}\left(\frac{1}{\pi^n}\int_{\C^n}|f(w)||\widetilde{g}^{[m]}(z,w)|\,dv(w)\right)^2dv(z)\right)^{1/2}\nonumber\\
&\leq \frac{1}{\pi^n}\int_{\C^n}\left(\frac{1}{\pi^n}\int_{\C^n}|\widetilde{g}^{[m]}(z,w)|^2\,dv(z)\right)^{1/2}|f(w)|dv(w)\nonumber\\
&\leq \frac{1}{\pi^n}\int_{\C^n}\widetilde{g}^{[m+1]}(w,w)^{1/2}|f(w)|dv(w)\nonumber\\
&\leq \left(\sup_{w\in \C^n}\widetilde{g}^{[m+1]}(w,w)^{1/2}\right)\|f\|_{1}\nonumber\\
&\leq C^{2^m}\|f\|_{1}.\label{eq:norm-Am}
\end{align}
Thus, for $m\geq 0$ each $A_m$ is a densely defined operator in $L^2(\C^n,\frac{dv}{\pi^n})$.

We will show that, for $m\geq 1$ and $f\in  L^1(\C^n,\frac{dv}{\pi^n})\cap L^2(\C^n,\frac{dv}{\pi^n})$,
\begin{equation}\label{eq:bmf-equ}
b_m(f):=\langle A_mf,\,f\rangle_{L^2(\C^n,\frac{dv}{\pi^n})}=\|A_{m-1}f\|_{2}^2.
\end{equation}
By the Cauchy-Schwarz inequality and \eqref{eq:gm-leq-C}, for $m\geq 1$ we have
\begin{align*}
&\quad \frac{1}{\pi^n}\int_{\C^n}|\widetilde{g}^{[m-1]}(u,w)||\widetilde{g}^{[m-1]}(u,z)|\,dv(u)\\
&\leq\left(\frac{1}{\pi^n}\int_{\C^n}|\widetilde{g}^{[m-1]}(u,w)|^2dv(u)\right)^{1/2}\left(\frac{1}{\pi^n}\int_{\C^n}|\widetilde{g}^{[m-1]}(u,z)|^2\,dv(u)\right)^{1/2}\\
&=\widetilde{g}^{[m]}(w,w)^{1/2}\widetilde{g}^{[m]}(z,z)^{1/2}\\
&\leq C^{2^{m}}.
\end{align*}
Then for any $f\in  L^1(\C^n,\frac{dv}{\pi^n})\cap L^2(\C^n,\frac{dv}{\pi^n})$ and $m\geq 1$ we have
\begin{align}
&|b_m(f)|\nonumber\\
&\leq \int_{\C^n}\int_{\C^n} \int_{\C^n}|f(w)||f(z)||\widetilde{g}^{[m-1]}(u,w)||\widetilde{g}^{[m-1]}(u,z)|\frac{dv(u)}{\pi^{n}}\frac{dv(z)}{\pi^{n}}\frac{dv(w)}{\pi^{n}}\nonumber\\
&=\int_{\C^n}\int_{\C^n}|f(w)||f(z)|\left(\int_{\C^n}|\widetilde{g}^{[m-1]}(u,w)||\widetilde{g}^{[m-1]}(u,z)|\frac{dv(u)}{\pi^{n}}\right)\frac{dv(z)}{\pi^{n}}\frac{dv(w)}{\pi^{n}}\nonumber\\
&\leq C^{2^{m}}\|f\|_1^2.\label{eq:bmf-ineq}
\end{align}
Based on \eqref{eq:bmf-ineq}, an application of Fubini's theorem gives
\begin{align*}
b_m(f)
&=\langle A_mf,\,f\rangle_{L^2(\C^n,\frac{dv}{\pi^n})}=\frac{1}{\pi^n}\int_{\C^n}\left(\frac{1}{\pi^n}\int_{\C^n}f(w)\widetilde{g}^{[m]}(z,w)dv(w)\right)\overline{f(z)}dv(z)\nonumber\\
&=\int_{\C^n}\int_{\C^n} \left(\int_{\C^n} \widetilde{g}^{[m-1]}(u,w)\overline{\widetilde{g}^{[m-1]}(u,z)}\frac{dv(u)}{\pi^n}\right)f(w)\frac{ dv(w)}{\pi^n}\overline{f(z)}\frac{dv(z)}{\pi^n}\nonumber\\
&=\int_{C^n}\left(\int_{\C^n} \widetilde{g}^{[m-1]}(u,w)f(w)\frac{ dv(w)}{\pi^n}\right)\left(\overline{\int_{\C^n} \widetilde{g}^{[m-1]}(u,z)f(z)\frac{ dv(z)}{\pi^n}}\right)\frac{dv(u)}{\pi^n}\nonumber\\
&=\frac{1}{\pi^n}\int_{C^n}|A_{m-1}f(u)|^2\,dv(u)\nonumber\\
&=\|A_{m-1}f\|_2^2.
\end{align*}
This implies \eqref{eq:bmf-equ}.

By \eqref{eq:bmf-equ} and the Cauchy-Schwarz inequality, for any $f$ in the intersection of $L^1(\C^n,\frac{dv}{\pi^n})$ and $L^2(\C^n,\frac{dv}{\pi^n})$ we have
\begin{equation}\label{eq:bmf-ineq2}
b_m(f)\leq \|A_mf\|_2\|f\|_2\leq b_{m+1}(f)^{\frac{1}{2}}\|f\|_2.
\end{equation}
From \eqref{eq:bmf-equ} and \eqref{eq:bmf-ineq2}, we derive that, for any $m\geq 1$ and $f\in  L^1(\C^n,\frac{dv}{\pi^n})\cap L^2(\C^n,\frac{dv}{\pi^n})$,
\begin{align}
\|Af\|_2
&=\|A_0f\|_2=b_1(f)^{\frac{1}{2}}\leq \Big[b_2(f)^{\frac{1}{2}}\|f\|_2\Big]^{\frac{1}{2}}=b_2(f)^{\frac{1}{4}}\|f\|_2^{\frac{1}{2}}\nonumber\\
&\leq \Big[b_3(f)^{\frac{1}{2}}\|f\|_2\Big]^{\frac{1}{4}}\|f\|_2^{\frac{1}{2}}=b_3(f)^{\frac{1}{2^3}}\|f\|_2^{\frac{1}{2}+\frac{1}{2^2}}\nonumber\\
&\leq \cdots\nonumber\\
&\leq b_m(f)^{\frac{1}{2^m}}\|f\|_2^{\sum_{k=1}^{m-1}\frac{1}{2^{k}}}=b_m(f)^{\frac{1}{2^m}}\|f\|_2^{1-\frac{1}{2^{m-1}}}\nonumber\\
&\leq C\|f\|_1^{\frac{1}{2^{m-1}}}\|f\|_2^{1-\frac{1}{2^{m-1}}}, \label{eq:Af-inequ}
\end{align}
where the last inequality follows from \eqref{eq:bmf-ineq}. Letting $m\to \infty$ in \eqref{eq:Af-inequ} gives
$$\|Af\|_2\leq C\|f\|_2,\qquad \forall \,\,f\in  L^1\big(\C^n,\frac{dv}{\pi^n}\big)\cap L^2\big(\C^n,\frac{dv}{\pi^n}\big).$$
This proves that the operator $A$, defined by \eqref{eq:dfnt-AOper}, is a bounded operator from $L^2(\C^n,\frac{dv}{\pi^n})$ to $L^2(\C^n,\frac{dv}{\pi^n})$ with $\|A\|\leq C$.

To show the boundedness of $T_g$, we define an operator $V$ from $F^2(\C^n)$ to $L^2(\C^n,\frac{dv}{\pi^n})$ by
\begin{equation}\label{eq:V-dfnt-0}
Vf(z)=\langle f,\,k_z\rangle=e^{-\frac{|z|^2}{2}}f(z),
\end{equation}
where $\langle \cdot,\,\cdot\rangle$ is the inner product in $F^2(\C^n)$. Clearly, $V$ is an isometry. Moreover, by \eqref{eq:dfnt-2Berez} and \eqref{eq:dfnt-AOper} for $f\in \mathcal D$ we have
\begin{align}
AVf(z)
&=\frac{1}{\pi^n}\int_{\C^n}\langle f,\,k_w\rangle\langle T_gk_w,\,k_z\rangle dv(w)\nonumber\\
&=\frac{1}{\pi^n}\int_{\C^n}f(w)\overline{(T_{\bar{g}}k_z)(w)} e^{-|w|^2}dv(w)\nonumber\\
&=\langle f,\,T_{\bar{g}}k_z\rangle=\langle T_gf,\,k_z\rangle\nonumber\\
&=VT_gf(z).\label{eq:AV=VTg}
\end{align}
This implies that, for $f\in\mathcal D$, we have
\begin{align*}
\|T_gf\|_{F^2(\C^n)}
&=\|VT_gf\|_{L^2(\C^n,\frac{1}{\pi^n}dv)}=\|AVf\|_{L^2(\C^n,\frac{1}{\pi^n}dv)}\\
&\leq \|A\|\|Vf\|_{L^2(\C^n,\frac{1}{\pi^n}dv)}=\|A\|\|f\|_{F^2(\C^n)}.
\end{align*}
It follows that $T_g$ is bounded on $F^2(\C^n)$ with
\begin{equation}\label{eq:Tg-norm2}
\|T_g\|\leq \sup_{m\geq 1}\Big(\sup_{z\in\C^n}\big|\widetilde{g}^{[m]}(z,z)\big|\Big)^{\frac{1}{2^m}}.
\end{equation}

Finally, by \eqref{eq:Tg-norm1}, \eqref{eq:Tg-norm2} and Proposition \ref{Reproducing-Property}, we get \eqref{eq:exact-norm}. This completes the proof.
\end{proof}

\begin{corollary}\label{cor:gm-exponential-decay}
Let $g$ be a measurable function on $\C^n$ satisfying \eqref{eq:g-admissibility}. If there are $k\geq 0$ and two positive constants $A$ and $B$ such that
$$|\widetilde{g}^{[k]}(z,w)|\leq Ae^{-\frac{B}{2}|z-w|^2},$$
then $T_g$ is bounded on $F^2(\C^n)$ with
$$\|T_g\|\leq \frac{A^{\frac{1}{2^{k}}}2^{\frac{n}{2^k}}}{B^{\frac{n}{2^{k}}}}. $$
\end{corollary}
\begin{proof}
By Proposition \ref{prop:gk-exponential-decay}, for $m\geq k$ we have
$$|\widetilde{g}^{[m]}(z,w)|\leq \frac{A^{2^{m-k}}2^{[2^{m-k}-(m-k+1)]n}}{B^{(2^{m-k}-1)n}}e^{-\frac{B}{2^{m-k+1}}|z-w|^2}.$$
Then we have
$$\lim_{m\to\infty}\Big(\sup_{z,w\in \C^n}\big|\widetilde{g}^{[m]}(z,w)\big|\Big)^{\frac{1}{2^m}}\leq \frac{A^{\frac{1}{2^{k}}}2^{\frac{n}{2^k}}}{B^{\frac{n}{2^{k}}}},$$
where the existence of the limit follows from Proposition \ref{Reproducing-Property}. Applying Theorem \ref{thm:bddness} and Proposition \ref{Reproducing-Property} shows that $T_g$ is bounded on $F^2(\C^n)$ with
$$\|T_g\|\leq \frac{A^{\frac{1}{2^{k}}}2^{\frac{n}{2^k}}}{B^{\frac{n}{2^{k}}}}. $$
We complete the proof.
\end{proof}

From the proof of sufficiency in Theorem~\ref{thm:bddness}, we extract a general boundedness criterion for integral operators.

\begin{theorem}\label{thm:boundnesss-general}
Let $(X,\mu)$ be a $\sigma$-finite measure space, and let $q_0$ be
a measurable function on $X\times X$. For $m\geq 1$, define
\begin{equation}\label{eq:qm-defnt}
 q_{m}(x,y)=\int_X q_{m-1}(u,y)\overline{q_{m-1}(u,x)}\,d\mu(u).
\end{equation}
If the integral in \eqref{eq:qm-defnt} converges absolutely for all $m\geq 1$ and there is some constant $C>0$ such that
\begin{equation}\label{eq:qm-condition}
q_m(x,x)\le C^{2^m},\qquad x\in X,\ m\ge1,
\end{equation}
then $Af\in L^2(\mu)$ for all $f\in L^1(\mu)\cap L^2(\mu)$, where
\begin{equation}\label{eq:A-dfnt}
Af(x)=\int_{X}f(y)q_0(x,y)d\mu(y),\quad x\in X,
\end{equation}
and the operator $A$ extends to a bounded linear operator on
$L^2(\mu)$ with $\|A\|\leq C$.
\end{theorem}

The proof of Theorem \ref{thm:boundnesss-general} follows by adapting the sufficiency argument in Theorem \ref{thm:bddness}, replacing $\C^n$ and $\frac{dv}{\pi^n}$ with $X$ and  $d\mu$, respectively. We omit the details.

We remark that the kernel of a bounded integral operator of the form \eqref{eq:A-dfnt} need not satisfy the condition in  Theorem \ref{thm:boundnesss-general}. An example is given below. We consider $L^2[0,1]$ with respect to the Lebesgue measure. Define
$$E_j=(2^{-j},2^{-j+1}],\quad j\geq 1,$$
and
$$q_0(x,y)=\sum_{j=1}^{\infty}2^{j}\chi_{E_j}(x)\chi_{E_j}(y).$$
Since the sets $E_j$, $j\geq 1$, are pairwise disjoint, we have
$$\int_{0}^1|q_0(x,y)|dx=1,\quad \int_{0}^1|q_0(x,y)|dy=1.$$
It follows from the Schur test (see \cite[Theorem 3.6]{Zhu} for example) that the operator $A$ on $L^2[0,1]$, defined by
$$Af(x)=\int_0^1f(y)q_0(x,y)dy,$$
is bounded. However,
$$q_1(x,y)=\int_{0}^1q_0(u,y)\overline{q_0(u,x)}du=q_0(x,y).$$
Then, for $m\geq 1$ we have
$$q_m(x,y)=q_0(x,y),$$
and thus, for $m\geq 1$,
$$q_m(x,x)=2^{j},\quad x\in E_j.$$
It follows that
$$\sup_{x\in [0,1]}q_m(x,x)=\infty. $$

\begin{theorem}\label{thm:boundedness-kerner-property}
Let $(X,\mu)$ be a $\sigma$-finite measure space, and let $q_0$ be a measurable function on $X\times X$.
If the integral operator $A$ , defined by
$$Af(x)=\int_{X}f(y)q_0(x,y)d\mu(y),$$
is bounded on $L^2(\mu)$ and $q_0$ satisfies
\begin{equation}\label{eq:q0-condition}
M:=\sup_{x\in X}\left(\int_{X}|q_0(x,y)|^2dy\right)^{1/2}<\infty,
\end{equation}
then, for $m\geq 1$, the kernel function $q_m$ defined by \eqref{eq:qm-defnt} satisfies
$$q_m(x,x)\leq \max\{M,\|A\|\}^{2^{m}},\quad x\in X. $$
\end{theorem}
\begin{proof}
For $x\in X$, we define
$$\phi_x(y)=q_0(x,y),\quad y\in X.$$
By \eqref{eq:q0-condition}, $\phi_x\in L^2(\mu)$ for all $x\in X$ and
$$\sup_{x\in X}\|\phi_x\|\leq M.$$
Then we have
\begin{equation}\label{eq:q1}
q_1(x,y)=\langle \phi_y,\,\phi_x\rangle,\quad x,y\in X,
\end{equation}
and
$$Af(x)=\langle f,\,\phi_x\rangle.$$

Next, we apply induction to show that, for $m\geq 1$,
\begin{equation}\label{eq:qm-formula}
q_m(x,y)=\langle (A^{\ast}A)^{2^{m-1}-1}\phi_y,\,\phi_x\rangle=A((A^{\ast}A)^{2^{m-1}-1}\phi_y)(x),\quad x,y\in X.
\end{equation}
By \eqref{eq:q1}, it is true for $m=1$. Assume the equality holds for $m$. Then
\begin{align*}
q_{m+1}(x,y)
&=\int_X q_{m}(u,y)\overline{q_{m}(u,x)}\,d\mu(u)\\
&=\int_{X}[A((A^{\ast}A)^{2^{m-1}-1}\phi_y)(u)]\overline{[A((A^{\ast}A)^{2^{m-1}-1}\phi_u)(u)]}\,d\mu(u)\\
&=\Big\langle A((A^{\ast}A)^{2^{m-1}-1}\phi_y),\, A((A^{\ast}A)^{2^{m-1}-1}\phi_u)\Big\rangle\\
&=\Big\langle (A^{\ast}A)^{2^{m-1}}\phi_y,\, ((A^{\ast}A)^{2^{m-1}-1}\phi_u)\Big\rangle\\
&=\Big\langle (A^{\ast}A)^{2^{m}-1}\phi_y,\, \phi_u)\Big\rangle.
\end{align*}
By induction, the equality \eqref{eq:qm-formula} holds.

It follows from \eqref{eq:qm-formula} and the Cauchy-Schwarz inequality that
\begin{align*}
q_m(x,x)
&=\langle (A^{\ast}A)^{2^{m-1}-1}\phi_x,\,\phi_x\rangle\leq \|(A^{\ast}A)^{2^{m-1}-1}\phi_x\|\|\phi_x\|\\
&\leq \|A\|^{2^m-2}\|\phi_x\|^2\leq \max\{M,\|A\|\}^{2^m}.
\end{align*}
We complete the proof.
\end{proof}

We next prove Theorem \ref{thm:compacteness}, which characterizes the compactness of Toeplitz operators in terms of truncated higher order two-variable Berezin transforms introduce in Definition \ref{Localized-Higer-order-dfnt}.

By \eqref{eq:gmr-dfnt}, an application of the Cauchy-Schwarz inequality shows that, for $m\geq 1$,
\begin{equation}\label{eq:gmr-CS}
\big|\widetilde{g}_r^{[m]}(z,w)\big|^2\leq \widetilde{g}^{[m]}_r(z,z)\widetilde{g}_r^{[m]}(w,w),\quad z,w\in\C^n.
\end{equation}

To prove Theroem \ref{thm:compacteness}, we begin with the following lemma.

\begin{lemma}\label{lem:compactness}
Let $g$ be a measurable function on $\C^n$ satisfying \eqref{eq:g-admissibility}. For any $r>0$, we have
$$\sup_{|w|\leq r}\|gk_w\|_{L^2(\C^n,d\lambda)}<\infty.$$
\end{lemma}
\begin{proof}
For any $w\in \C^n$, we have
\begin{align}
\|gk_w\|_{L^2(\C^n,d\lambda)}^2
&=\int_{\C^n}|g(z)|^2|k_w(z)|^2d\lambda(z)\nonumber\\
&=e^{-|w|^2}\int_{\C^n}|g(z)|^2e^{2\operatorname{Re} \langle z,w\rangle}d\lambda(z).\label{eq:gkw-norm}
\end{align}
Define
$$F(w)=\int_{\C^n}|g(z)|^2e^{2\operatorname{Re} \langle z,w\rangle}d\lambda(z).$$
Since the exponential function is convex, for $w_1,w_2\in\C^n$ and $0\leq t\leq 1$ we have
\begin{align*}
e^{2\operatorname{Re} \langle z,tw_1+(1-t)w_2\rangle}
&=e^{t 2\operatorname{Re} \langle z,w_1\rangle+(1-t)2\operatorname{Re} \langle z,w_2\rangle}\\
&\leq te^{2\operatorname{Re} \langle z,w_1\rangle}+(1-t)e^{2\operatorname{Re} \langle z,w_2\rangle}.
\end{align*}
As a result, $F$ is a convex function:
\begin{align*}
F(tw_1+&(1-t)w_2)
=\int_{\C^n}|g(z)|^2e^{t 2\operatorname{Re} \langle z,w_1\rangle+(1-t)2\operatorname{Re} \langle z,w_2\rangle}d\lambda(z)\\
&\leq t\int_{\C^n}|g(z)|^2e^{2\operatorname{Re} \langle z,w_1\rangle}d\lambda(z)+(1-t)\int_{\C^n}|g(z)|^2e^{2\operatorname{Re} \langle z,w_2\rangle}d\lambda(z)\\
&= tF(w_1)+(1-t)F(w_2).
\end{align*}
We identify $\C^n$ with $\R^{2n}$. Choose a closed cube $Q$ centered at $0$, with vertices $v_1,\ldots,v_{2^{2n}}\in \R^{2n}$, such that $\{z\in\C^n:|z|\leq r\}\subset Q$. Then every $z\in Q$ is a convex combination of these vertices:
$$z=\sum_{j=1}^{2^{2n}} t_jv_j,\qquad t_j\ge0,\qquad \sum_{j=1}^{2^{2n}} t_j=1,$$
and, by the convexity of $F$, we have
$$0\le F(z)\le\sum_{j=1}^{2^{2n}} t_jF(v_j)\leq\max_{1\leq j\leq 2^{2n}} F(v_j)<\infty.$$
This implies
$$\sup_{|w|\leq r}F(w)<\infty.$$
Combining this with \eqref{eq:gkw-norm} gives
$$\sup_{|w|\leq r}\|gk_w\|_{L^2(\C^n,d\lambda)}^2=\sup_{|w|\leq r}e^{-|w|^2}F(w)<\infty.$$
We complete the proof of the lemma.
\end{proof}

We now turn to the proof of  Theorem \ref{thm:compacteness}.

\begin{proof}[Proof of Theorem \ref{thm:compacteness}]
We first prove the sufficiency. Assume that Condition \eqref{eq:condition-compactness} is true. Let  $A$ be the densely defined integral operator on $L^2(\C^n,\frac{dv}{\pi^n})$ given by
\begin{equation}\label{eq:dfnt-AOper-comp}
Af(z)=\frac{1}{\pi^n}\int_{\C^n}f(w)\widetilde{g}^{[0]}(z,w)dv(w),\quad f\in L^1\Big(\C^n,\frac{dv}{\pi^n}\Big)\cap L^2\Big(\C^n,\frac{dv}{\pi^n}\Big).
\end{equation}
This is well defined, as shown in the proof of the sufficiency part of Theorem \ref{thm:bddness}. We will show that $A$ extends to a compact operator on $L^2(\C^n,\frac{dv}{\pi^n})$.

For $r>0$, we define $A_r$ on $L^2(\C^n,\frac{dv}{\pi^n})$ by
\begin{equation}\label{eq:Ar-dfnt}
A_rf(z)=\frac{1}{\pi^n}\int_{\C^n}f(w)\chi_{\{\zeta\in\C^n:|\zeta|\leq r\}}(z)\widetilde{g}^{[0]}(z,w)dv(w)
\end{equation}
By Lemma \ref{lem:compactness}, we have
\begin{align}
&\quad \frac{1}{\pi^n}\int_{\C^n}\int_{\C^n}|\chi_{\{\zeta\in\C^n:|\zeta|\leq r\}}(z)\widetilde{g}^{[0]}(z,w)|^2dv(w)dv(z)\nonumber\\
&=\int_{\{z\in \C^n:|z|\leq r\}}\int_{\C^n}\big|\big\langle T_gk_w,\,k_z\big\rangle\big|^2\frac{dv(w)}{\pi^n}dv(z)\nonumber\\
&=\int_{\{z\in \C^n:|z|\leq r\}}\int_{\C^n}\big|(T_{\bar g}k_z)(w)\big|^2e^{-|w|^2}\frac{dv(w)}{\pi^n}dv(z)\nonumber\\
&= \int_{\{z\in \C^n:|z|\leq r\}}\left\|P(\overline{g}k_z)\right\|^2_{F^2(\C^n)}dv(z)\nonumber\\
&\leq\int_{\{z\in \C^n:|z|\leq r\}}\|gk_z\|_{L^2(\C^n,d\lambda)}^2dv(z)\nonumber\\
&\leq\left(\frac{\pi^nr^{2n}}{n!}\right) \sup_{|z|\leq r}\|gk_z\|_{L^2(\C^n,d\lambda)}<\infty.\label{eq:kernel-2-norm}
\end{align}
It follows that $A_r$ is a Hilbert-Schmidt operator on $L^2(\C^n,\frac{dv}{\pi^n})$.

We next show $\|A-A_r\|\to 0$ as $r$ goes to $\infty$. Let $S_r=A-A_r$. Then $S_r$ is the following integral operator:
\begin{equation}\label{eq:Sr-dfnt}
S_rf(z)=\frac{1}{\pi^n}\int_{\C^n}f(w)\widetilde{g}_r^{[0]}(z,w)dv(w),
\end{equation}
where $\widetilde{g}_r^{[0]}$ is defined by \eqref{eq:dfnt-2Berez-localized}. By Condition \eqref{eq:condition-compactness}, for any $\varepsilon>0$ there is a $R>0$ such that, for all $r>R$,
$$\sup_{m\geq 0}\Big(\sup_{z\in \C^n}\big|\widetilde{g}_r^{[m]}(z,z)\big|\Big)^{\frac{1}{2^m}}<\varepsilon.$$
An application of Theorem \ref{thm:boundnesss-general} with $X=\C^n$ and $d\mu=\frac{dv}{\pi^n}$ shows that, for $r>R$, $S_r$ is bounded on $L^2(\C^n,\frac{dv}{\pi^n})$ and
$$\|S_r\|\leq\sup_{m\geq 0}\Big(\sup_{z\in \C^n}\big|\widetilde{g}_r^{[m]}(z,z)\big|\Big)^{\frac{1}{2^m}}<\varepsilon.$$
It follows that
$$\lim_{r\to \infty}\|A-A_r\|=\lim_{r\to \infty}\|S_r\|=0,$$
and thus $A$ is compact.

Let $V$ be the operator from $F^2(\C^n)$ to $L^2(\C^n,\frac{dv}{\pi^n})$ defined by
\begin{equation}\label{eq:V-dfnt}
Vf(z)=\langle f,\,k_z\rangle=f(z)e^{-\frac{|z|^2}{2}},
\end{equation}
where $\langle \cdot,\,\cdot\rangle$ is the inner product in $F^2(\C^n)$. Clearly, $V$ is an isometry. By \eqref{eq:AV=VTg}, we have
\begin{equation}\label{eq:AV=VT_g}
AVf=VT_gf,\quad f\in \mathcal D.
\end{equation}
Then $V^{\ast}AV$ is the compact extension of $T_g$. Thus, $T_g$ is compact on $F^2(\C^n)$.

Clearly, the necessity follows from Equation \eqref{eq:exact-essential-norm}. Thus, it remains to prove \eqref{eq:exact-essential-norm}. Assume $T_g$ is bounded on $F^2(\C^n)$. Let $A$, $A_r$ and $S_r$ be the operators on $L^2(\C^n,\frac{dv}{\pi^n})$ defined by \eqref{eq:dfnt-AOper-comp}, \eqref{eq:Ar-dfnt} and \eqref{eq:Sr-dfnt}, respectively. Then all of them are bounded. By Theorem \ref{thm:bddness}, we have
$$\sup_{m\geq 0}\Big(\sup_{z\in \C^n}\big|\widetilde{g}^{[m]}(z,z)\big|\Big)^{\frac{1}{2^m}}<\infty.$$
For $r>0$, $A_r$ is compact by \eqref{eq:kernel-2-norm}, and thus $V^{\ast}A_rV$ is compact on $F^2(\C^n)$. Since $T_g=V^{\ast}AV$ by \eqref{eq:AV=VT_g}, we derive from Theorem \ref{thm:boundnesss-general} that, for any $r>0$,
\begin{align*}
\|T_g\|_e
&\leq \|T_g-V^{\ast}A_rV\|=\|V^{\ast}AV-V^{\ast}A_rV\|\leq \|A-A_r\|\\
&=\|S_r\|\leq \sup_{m\geq 0}\Big(\sup_{z\in \C^n}\big|\widetilde{g}_r^{[m]}(z,z)\big|\Big)^{\frac{1}{2^m}}.
\end{align*}
This implies
\begin{equation}\label{eq:essential-norm-leq1}
\|T_g\|_e\leq \liminf_{r\to \infty}\sup_{m\geq 0}\Big(\sup_{z\in \C^n}\big|\widetilde{g}_r^{[m]}(z,z)\big|\Big)^{\frac{1}{2^m}}.
\end{equation}

On the other hand, since $S_r$ is bounded and
\begin{align*}
\sup_{z\in\C^n}\int_{\C^n}|\widetilde{g}_r^{[0]}(z,w)|^2\frac{dv(w)}{\pi^n}
&=\sup_{|z|\geq r}\int_{\C^n}|\langle T_gk_w,\,k_z\rangle|^2\frac{dv(w)}{\pi^n}\\
&=\sup_{|z|\geq r}\|T_{\bar g}k_z\|^2\leq \|T_g\|^2,
\end{align*}
we apply Theorem \ref{thm:boundedness-kerner-property} to obtain
$$
\sup_{m\geq 1}\Big(\sup_{z\in \C^n}\big|\widetilde{g}_r^{[m]}(z,z)\big|\Big)^{\frac{1}{2^m}}\leq \|S_r\|.
$$
Since $\big|\widetilde{g}_r^{[0]}(z,z)\big|\leq \big|\widetilde{g}_r^{[1]}(z,z)\big|^{\frac{1}{2}}$, we have
\begin{equation}\label{eq:supsup-leq-Sr}
\sup_{m\geq 0}\Big(\sup_{z\in \C^n}\big|\widetilde{g}_r^{[m]}(z,z)\big|\Big)^{\frac{1}{2^m}}\leq \|S_r\|.
\end{equation}
For $r>0$, let $M_r$ denote the following multiplication operator on $L^2(\C^n,\frac{dv}{\pi^n})$:
\begin{equation}\label{eq:Mr-dfnt}
M_rf(z)=\chi_{\{\zeta\in\C^n:|\zeta|> r\}}(z)f(z).
\end{equation}
We next show $S_r=M_rVT_gV^{\ast}$. Indeed, for any  $h\in L^2\Big(\C^n,\frac{dv}{\pi^n}\Big)$ we have
\begin{align}
M_rVT_gV^{\ast}h(z)
&=\chi_{\{\zeta\in\C^n:|\zeta|> r\}}(z)(VT_gV^{\ast}h)(z)\nonumber\\
&=\chi_{\{\zeta\in\C^n:|\zeta|> r\}}(z)\langle T_gV^{\ast}h,\,k_z\rangle_{F^2(\C^n)}\nonumber\\
&=\chi_{\{\zeta\in\C^n:|\zeta|> r\}}(z)\langle h,\,VT_{\bar g}k_z\rangle_{L^2(\C^n,dv/\pi^n)}\nonumber\\
&=\chi_{\{\zeta\in\C^n:|\zeta|> r\}}(z)\int_{\C^n}h(w)\overline{\langle T_{\bar g}k_z,k_w\rangle}_{F^2(\C^n)}\frac{dv(w)}{\pi^n}\nonumber\\
&=\chi_{\{\zeta\in\C^n:|\zeta|> r\}}(z)\int_{\C^n}h(w)\langle T_{g}k_w,k_z\rangle_{F^2(\C^n)}\frac{dv(w)}{\pi^n}\nonumber\\
&=\frac{1}{\pi^n}\int_{\C^n}h(w)\widetilde{g}_r^{[0]}(z,w)dv(w)\nonumber\\
&=S_rh(z).\label{eq:MrVTgV=Sr}
\end{align}
Let $K$ be a compact operator on $F^2(\C^n)$. Combining \eqref{eq:MrVTgV=Sr} and the triangle inequality, we have
\begin{align}
\|S_r\|
&=\|M_rVT_gV^{\ast}\|\leq \|M_rVT_g\|\nonumber\\
&\leq \|M_rV(T_g-K)\|+\|M_rVK\|\nonumber\\
&\leq \|T_g-K\|+\|M_rVK\|.\label{eq:essential-norm}
\end{align}
Since $M_r$ converges to $0$ in strong operator topology as $r$ goes to $\infty$ and $VK$ is compact, we get
\begin{equation}\label{eq:limit-vanishing}
\lim_{r\to \infty}\|M_rVK\|=0.
\end{equation}
It follows from \eqref{eq:supsup-leq-Sr}, \eqref{eq:essential-norm} and \eqref{eq:limit-vanishing} that
$$\limsup_{r\to \infty}\sup_{m\geq 0}\Big(\sup_{z\in \C^n}\big|\widetilde{g}_r^{[m]}(z,z)\big|\Big)^{\frac{1}{2^m}}\leq \|T_g-K\|.$$
Taking the infimum over all compact operators on $F^2(\C^n)$ gives
\begin{equation}\label{eq:essential-norm-leq2}
\limsup_{r\to \infty}\sup_{m\geq 0}\Big(\sup_{z\in \C^n}\big|\widetilde{g}_r^{[m]}(z,z)\big|\Big)^{\frac{1}{2^m}}\leq \|T_g\|_e.
\end{equation}
Now, Equality \eqref{eq:exact-essential-norm} follows from \eqref{eq:essential-norm-leq1} and \eqref{eq:essential-norm-leq2}. We complete the proof.
\end{proof}

\section{The Berger-Coburn conjecture}\label{sec:conterexample-BC}

In this section, we apply Theorem \ref{thm:bddness} to prove Theorem \ref{thm:BC-conterexample}, which provides counterexamples to both directions of the Berger-Coburn conjecture.
Recall that for $t>0$, the heat transform $\mathcal{H}_{t}g(z)$ of $g$ on $\C^n$ is defined by
\begin{equation*}
\mathcal{H}_{t}g(z)=\frac{1}{(t\pi)^n} \int_{\mathbb{C}^n} g(w) e^{-\frac{|z-w|^{2}}{t}} dv(w), \quad z \in \mathbb{C}^n.
\end{equation*}

To prove Theorem \ref{thm:BC-conterexample}, we first consider the case $n=1$ and use the Weyl operators on $F^2(\C)$ to construct the required functions. We then deduce the higher-dimensional case from the case $n=1$.

For $a\in \C$, the Weyl operator $W_a$ on $F^2(\C)$ is defined by
$$W_af(z)=f(z-a)k_a(z),\quad f\in F^2(\C).$$
Each $W_a$ is a unitary operator on $F^2(\C)$. The map $a\rightarrow W_a$ gives   a unitary representation of
the Heisenberg group. The basic properties of the Weyl operator are given below.

\begin{proposition}\label{prop:Weyl-operator-property}
For $a,b\in \C$, the following statements hold.
\begin{enumerate}
\item [(1)] $W_a^{\ast}=W_{-a}$.
\item [(2)] $W_aW_b=e^{i\operatorname{Im}(b\bar a)}W_{a+b}$.
\item [(3)] $W_aT_fW_a^{\ast}=T_{f(\cdot-a)}$.
\item [(4)] The Weyl operator $W_a$ admits the Toeplitz representation
$$W_a=e^{\frac{|a|^2}{2}}T_{\phi_a}$$
where $\phi_a(z)=e^{2i\operatorname{Im}(\bar az)}$.
\end{enumerate}
\end{proposition}
\begin{proof}
We refer to \cite[Section 3]{BergerCoburn2} and \cite[Section 2.6]{Zhu1} and omit the details.
\end{proof}

To construct the functions required in Theorem \ref{thm:BC-conterexample}, we seek a family of Toeplitz operators $\{T_{p_{a,b}}:a,b\in \R\}$ such that
$$T_{p_{a,b}}k_b=k_a$$
and the heat transform $\mathcal H_{\frac{1}{2}}p_{a,b}$ can be computed explicitly. We observe that if the Toeplitz operator $T_p$ fixes $k_0$ (i.e., $T_pk_0=k_0$), then
$$
W_aT_pW_{b}^{\ast}k_b=k_a.
$$
This motivates us to seek a symbol $p$ with this fixed-point property for which the product $W_aT_pW_b^{\ast}$ admits a Toeplitz representation $T_{p_{a,b}}$ for all $a,b\in \R$.
More generally, we consider the following question.
\begin{question}\label{que:ToepProd}
Under what conditions is the product $W_aT_gW_b^{\ast}$ a Toeplitz operator?
\end{question}
We will restrict ourselves to the special case in which $g$ is a Schwartz function. It is worth noting that Question \ref{que:ToepProd} can be reformulated as a question about the product of two Toeplitz operators. Indeed, by Proposition \ref{prop:Weyl-operator-property}, we have
$$W_aT_pW_{b}^{\ast}=W_aT_pW_a^{\ast}W_aW_{b}^{\ast}=e^{\frac{|a-b|^2}{2}-i\operatorname{Im}(b\bar a)}T_{p(\cdot-a)}T_{\phi_{a-b}},\quad a,b\in\C.$$
A related question was studied by Coburn in \cite{Coburn}. However, the class of symbols considered here is not contained in the class studied in \cite{Coburn}.

Throughout this section, we identify $\C$ with $\R^2$. Under this identification, the inner product of $z$ and $w$ in $\mathbb{R}^{2}$ is given by
\begin{equation}\label{eq:dot}
z \cdot w= \operatorname{Re}(z\bar w).
\end{equation}
Let $\mathcal S(\C)$ denote the Schwartz space on $\C\cong \R^2$. For $f\in \mathcal S(\C)$, its Fourier transform $\widehat{f}$ is defined by
$$ \widehat{f}(\xi)=\int_{\C}f(z)e^{-2\pi i \operatorname{Re}(z\bar{\xi})}\,dv(z).$$
The Fourier inversion formula is given by
$$f(z)=\int_{\C}\widehat{f}(\xi)e^{2\pi i \operatorname{Re}(z\bar{\xi})}\,dv(\xi),\quad f\in \mathcal S(\C).$$

\begin{theorem}\label{thm:Toeplitz-product}
Let $g\in\mathcal S(\C)$ and $a,b\in \C$. Then there is an $h\in \mathcal S(\C)$ such that
$$W_aT_gW_b^{\ast}=T_h$$
if and only if
\begin{equation}\label{eq:Toeplitz-product-condition}
e^{-i\pi(\bar a\xi+b\bar\xi)}\widehat{g}(\xi)\in\mathcal S(\C).
\end{equation}
In this case, $h$ is uniquely determined by
\begin{equation}\label{eq:Fourier-h}
\widehat{h}(\xi)
=e^{b\bar a-\frac{|a|^2+|b|^2}{2}-i\pi(\bar a\xi+b\bar\xi)}\widehat{g}\left(\xi-\frac{i(a-b)}{\pi}\right),\quad \xi\in\C.
\end{equation}
\end{theorem}

To prove Theorem \ref{thm:Toeplitz-product}, we need the following two lemmas.

\begin{lemma}\label{lem:integral-Tg}
For $g\in \mathcal S(\C)$, the Toeplitz operator $T_g$ admits the integral representation
\begin{equation}\label{eq:integral-formula-Tg}
T_g=\int_{\C}\widehat{g}(\xi)e^{-\frac{\pi^2|\xi|^2}{2}}W_{-i\pi \xi}\,dv(\xi),
\end{equation}
where the operator-valued integral is taken as Bochner integral.
\end{lemma}
\begin{proof}
By the Fourier inversion formula, we have
\begin{equation}\label{eq:g-Fourier-Inversion}
g(z)=\int_{\C}\widehat{g}(\xi)E_{\xi}(z)dv(\xi),\quad E_{\xi}(z)=e^{2\pi i \operatorname{Re}(z\bar{\xi})}.
\end{equation}
We first show that $T_g$ admits the following operator-valued integral:
\begin{equation}\label{eq:T-g-integral-formula}
T_g=\int_{\C}\widehat{g}(\xi)T_{E_{\xi}}\,dv(\xi),
\end{equation}
where the integral is taken as Bochner integral. Since $g\in \mathcal S(\C)$ and $E_{\xi}$ has modulus one, the integral in \eqref{eq:T-g-integral-formula} converges absolutely. It follows from \eqref{eq:g-Fourier-Inversion} and Fubini's theorem that for $u,v\in F^2(\C)$ we have
\begin{align*}
\langle T_gu,\,v\rangle
&=\int_{\C}g(z)u(z)\overline{v(z)}d\lambda(z)=\int_{\C}\left(\int_{\C}\widehat{g}(\xi)E_{\xi}(z)dv(\xi)\right)u(z)\overline{v(z)}d\lambda(z)\\
&=\int_{\C}\widehat{g}(\xi)\left(\int_{\C}E_{\xi}(z)u(z)\overline{v(z)}d\lambda(z)\right)dv(\xi)\\
&=\int_{\C}\widehat{g}(\xi)\langle T_{E_{\xi}}u,\,v\rangle dv(\xi),
\end{align*}
where the applicability of Fubini's theorem can be verifies as follows:
$$\int_{\C}\int_{\C}|\widehat{g}(\xi)||E_{\xi}(z)||u(z)||v(z)|d\lambda(z)dv(\xi)\leq \|\widehat{g}\|_1\|u\|_{F^2(\C)}\|v\|_{F^2(\C)}.$$
By part (4) of Proposition \ref{prop:Weyl-operator-property} and the definition of $E_{\xi}$, we have
\begin{equation}\label{eq:T-E-Weyl}
T_{E_{\xi}}=e^{-\frac{\pi^2|\xi|^2}{2}}W_{-i\pi \xi},\quad \xi\in\C.
\end{equation}
Then \eqref{eq:integral-formula-Tg} follows from \eqref{eq:T-g-integral-formula} and \eqref{eq:T-E-Weyl}. We complete the proof.
\end{proof}

\begin{lemma}\label{lem:Weyl-integral-injectivity}
Let $f\in L^1(\C,dv)$. If
$$
\int_{\C}f(\xi)W_{-i\pi\xi}\,dv(\xi)=0,
$$
then $f=0$ almost everywhere on $\C$.
\end{lemma}
\begin{proof}
For every $z\in\C$, we have
$$0=\int_{\C}f(\xi)
\langle W_{-i\pi\xi}k_z,k_z\rangle\,dv(\xi)=\int_{\C}f(\xi)e^{-\frac{\pi^2}{2}|\xi|^2}
e^{2\pi i\operatorname{Re}(z\bar\xi)}\,dv(\xi).$$
The result follows from the injectivity of the Fourier transform on $L^1(\C,dv)$.
\end{proof}

\begin{proof}[Proof of Theorem \ref{thm:Toeplitz-product}]
By Lemma \ref{lem:integral-Tg}, we have
\begin{equation}\label{eq:WaTgWb}
W_aT_gW_b^{\ast}=\int_{\C}\widehat{g}(\xi)e^{-\frac{\pi^2|\xi|^2}{2}}W_aW_{-i\pi \xi}W_{b}^{\ast}\,dv(\xi).
\end{equation}
By parts (1) and (2) of Proposition \ref{prop:Weyl-operator-property}, we have
\begin{equation}\label{eq:WaWxiWb}
W_aW_{-i\pi\xi}W_b^{\ast}=e^{i\operatorname{Im}(a\bar b)}e^{-i\pi\operatorname{Re}((a+b)\bar\xi)}W_{a-b-i\pi\xi}, \quad a,b,\xi\in\C.
\end{equation}
Inserting \eqref{eq:WaWxiWb} into \eqref{eq:WaTgWb}, making the change of variables $\eta=\xi+\frac{i(a-b)}{\pi}$ and then relabeling $\eta$ as $\xi$, we obtain
\begin{align}
W_aT_gW_b^{\ast}
&=e^{i\operatorname{Im}(a\bar b)}\int_{\C}\widehat{g}(\xi)e^{-\frac{\pi^2|\xi|^2}{2}}e^{-i\pi\operatorname{Re}((a+b)\bar\xi)}W_{a-b-i\pi\xi}\,dv(\xi)\nonumber\\
&=e^{b\bar a-\frac{|a|^2+|b|^2}{2}}\int_{\C}\widehat{g}\left(\xi-\frac{i(a-b)}{\pi}\right)e^{-i\pi(\bar a\xi+b\bar\xi)}e^{-\frac{\pi^2}{2}|\xi|^2}W_{-i\pi\xi}\,dv(\xi).\label{eq:WaTgWb-1}
\end{align}
For convenience, we write
$$G_{a,b}(\xi)=e^{b\bar a-\frac{|a|^2+|b|^2}{2}-i\pi(\bar a\xi+b\bar\xi)}\widehat{g}\left(\xi-\frac{i(a-b)}{\pi}\right).$$

By Lemma \ref{lem:integral-Tg} again, for any $h\in \mathcal S(\C)$ we have
\begin{equation}\label{eq:Th-integral}
T_h=\int_{\C}\widehat{h}(\xi)e^{-\frac{\pi^2|\xi|^2}{2}}W_{-i\pi \xi}\,dv(\xi).
\end{equation}
It follows from \eqref{eq:WaTgWb-1}, \eqref{eq:Th-integral} and Lemma \ref{lem:Weyl-integral-injectivity} that the following statements are equivalent:
\begin{enumerate}
\item [(a)] $W_aT_gW_b^{\ast}=T_h$ for some $h\in \mathcal S(\C)$;
\item [(b)] $G_{a,b}(\xi)=\widehat{h}(\xi)$ for some $h\in \mathcal S(\C)$;
\item [(c)] $G_{a,b}\in\mathcal S(\C)$.
\end{enumerate}
Then \eqref{eq:Fourier-h} follows from (b). Moreover, observe that
\begin{align*}
G_{a,b}\left(\xi+\frac{i(a-b)}{\pi}\right)=e^{\frac{|a-b|^2}{2}+i\operatorname{Im}(a\bar b)}e^{-i\pi(\bar a\xi+b\bar\xi)}\widehat{g}(\xi).
\end{align*}
This implies that (c) is equivalent to \eqref{eq:Toeplitz-product-condition}. We complete the proof.
\end{proof}

By Theorem \ref{thm:Toeplitz-product}, if $p$ is of the form $\alpha e^{-\beta|z|^2}$ with $\beta>0$, then $W_aT_pW_{b}^{\ast}$ is a Toeplitz operator for all $a,b\in \C$. In particular, we define
\begin{equation}\label{eq:p-dfnt}
p(z)=3e^{-2|z|^2},\quad z\in \C.
\end{equation}
Then for $h\in F^2(\C)$ we have
\begin{align}
T_ph(z)
&=\frac{1}{\pi}\int_{\C}p(w)h(w)e^{z\bar w}e^{-|w|^2}dv(w)\nonumber\\
&=\frac{3}{\pi}\int_{\C}h(w)e^{z\bar w}e^{-3|w|^2}dv(w)=h\Big(\frac{z}{3}\Big).\label{eq:Tp-action}
\end{align}

\begin{lemma}\label{lem:Tpab}
For $a,b\in \R$, on $F^2(\C)$ we have
\begin{equation}\label{eq:WaTpWb}
W_aT_{p}W_b^{\ast}=T_{p_{a,b}},
\end{equation}
where  $p$ is defined by \eqref{eq:p-dfnt} and
\begin{equation}\label{eq:pab-dfnt}
p_{a,b}(z)=3e^{(b-a)^2}e^{4i(a-b)\operatorname{Im}z}e^{-2\big|z-\frac{a+b}{2}\big|^2},\quad z\in\C.
\end{equation}
In particular, for any $w\in \C$ we have
\begin{equation}\label{eq:Tpabkw}
T_{p_{a,b}}k_w=e^{-\frac{4|w-b|^2}{9}}e^{i(\frac{a}{3}-b)\operatorname{Im}w}k_{a+\frac{w-b}{3}},
\end{equation}
and
\begin{equation}\label{eq:pab-two-Berezin-0}
|\widetilde{p_{a,b}}^{[0]}(z,w)|\leq e^{-\frac{|z-a|^2+|w-b|^2}{3}}.
\end{equation}
\end{lemma}
\begin{proof}
Writing $z=x+iy$ and $\xi=u+iv$, we apply the Fourier transform formula for Gaussian functions to obtain
\begin{align*}
\widehat{p}(\xi)
&=3\int_{\C}e^{-2|z|^2}e^{-2\pi i\operatorname{Re}(z\bar\xi)}\,dv(z)\\
&=3\left(\int_{\R}e^{-2x^2}e^{-2\pi ixu}\,dx\right)\left(\int_{\R}e^{-2y^2}e^{-2\pi iyv}\,dy\right)\\
&=\frac{3\pi}{2}e^{-\frac{\pi^2}{2}(u^2+v^2)}=\frac{3\pi}{2}e^{-\frac{\pi^2}{2}|\xi|^2}.
\end{align*}
As a result, for any $a,b\in\R$ the function $e^{-i\pi(\bar a\xi+b\bar\xi)}\widehat{p}(\xi)$ belongs to $\mathcal S(\C)$. It follows from Theorem \ref{thm:Toeplitz-product} that
$$W_aT_{p}W_b^{\ast}=T_{p_{a,b}},$$
where $p_{a,b}\in \mathcal S(\C)$ and
\begin{align}
\widehat{p_{a,b}}(\xi)
&=e^{b a-\frac{a^2+b^2}{2}-i\pi(\bar a\xi+b\bar\xi)}\widehat{p}\left(\xi-\frac{i(a-b)}{\pi}\right)\nonumber\\
&=\frac{3\pi}{2}e^{-\frac{(a-b)^2}{2}-i\pi( a\xi+b\bar\xi)}e^{-\frac{\pi^2}{2}|\xi-\frac{i(a-b)}{\pi}|^2}.\label{eq:pab-Fourier}
\end{align}
Since $\xi=u+iv$, we have
\begin{equation}\label{eq:axi+bbarxi}
-i\pi( a\xi+b\bar\xi)=-i\pi (a+b)u+\pi(a-b)v
\end{equation}
and
\begin{align}\label{eq:square}
-\frac{\pi^2}{2}\left|\xi-\frac{i(a-b)}{\pi}\right|^2
&=-\frac{\pi^2}{2}\left[u^2+\left(v-\frac{a-b}{\pi}\right)^2\right]\nonumber\\
&=-\frac{\pi^2}{2}(u^2+v^2)+\pi(a-b)v-\frac{(a-b)^2}{2}.
\end{align}
Substituting \eqref{eq:axi+bbarxi} and \eqref{eq:square} into \eqref{eq:pab-Fourier} gives
\begin{align}
\widehat{p_{a,b}}(\xi)
&=\frac{3\pi}{2}e^{-i\pi (a+b)u}e^{-\frac{\pi^2}{2}(u^2+v^2)+2\pi(a-b)v-(a-b)^2}\nonumber\\
&=\frac{3\pi}{2}e^{(a-b)^2}e^{-i\pi (a+b)u}e^{-\frac{\pi^2}{2}[u^2+(v-\frac{2(a-b)}{\pi})^2]}\nonumber\\
&=e^{(a-b)^2}e^{-i\pi (a+b)u}\frac{3\pi}{2}e^{-\frac{\pi^2}{2}\left|\xi-\frac{2i(a-b)}{\pi}\right|^2}\nonumber\\
&=e^{(a-b)^2}e^{-i\pi (a+b)\operatorname{Re}\xi}\widehat{p}\left(\xi-\frac{2i(a-b)}{\pi}\right)
\end{align}
By the Fourier inversion formula, we have
\begin{align*}
p_{a,b}(z)
&=\int_{\C}\widehat{p_{a,b}}(\xi)e^{2\pi i\operatorname{Re}(z\bar\xi)}\,dv(\xi)\\
&=e^{(a-b)^2}\int_{\C}\widehat{p}\left(\xi-\frac{2i(a-b)}{\pi}\right)e^{-\pi i(a+b)\operatorname{Re}\xi}e^{2\pi i\operatorname{Re}(z\bar\xi)}\,dv(\xi)\\
&=e^{(a-b)^2}\int_{\C}\widehat{p}\left(\xi-\frac{2i(a-b)}{\pi}\right)e^{2\pi i\operatorname{Re}\left[\left(z-\frac{a+b}{2}\right)\bar\xi\right]}\,dv(\xi).
\end{align*}
Making the change of variables $\eta=\xi-\frac{2i(a-b)}{\pi}$, we obtain
\begin{align*}
p_{a,b}(z)
&=e^{(a-b)^2}\int_{\C}\widehat{p}(\eta)e^{2\pi i\operatorname{Re}\left[\left(z-\frac{a+b}{2}\right)\left(\bar \eta-\frac{2i(a-b)}{\pi}\right)\right]}\,dv(\eta)\\
&=e^{(a-b)^2}e^{4i(a-b)\operatorname{Im}(z-\frac{a+b}{2})}\int_{\C}\widehat{p}(\eta)e^{2\pi i\operatorname{Re}\left[\left(z-\frac{a+b}{2}\right)\bar \eta\right]}\,dv(\eta)\\
&=e^{(a-b)^2}e^{4i(a-b)\operatorname{Im}z}p\left(z-\frac{a+b}{2}\right)\\
&=3e^{(a-b)^2}e^{4i(a-b)\operatorname{Im}z}e^{-2\left|z-\frac{a+b}{2}\right|^2}.
\end{align*}

For any $w\in \C$, by Proposition \ref{prop:Weyl-operator-property} we have
$$W_b^{\ast}k_w=e^{-ib\operatorname{Im} w}k_{w-b}.$$
According to \eqref{eq:Tp-action}, for any $\zeta\in\C$ we have
$$T_pk_{\zeta}=e^{-\frac{4}{9}|\zeta|^2}k_{\frac{\zeta}{3}}.$$
As a result, we have
$$T_pW_b^{\ast}k_w=e^{-ib\operatorname{Im} w}e^{-\frac{4}{9}|w-b|^2}k_{\frac{w-b}{3}}.$$
By \eqref{eq:WaTpWb} and Proposition \ref{prop:Weyl-operator-property} again, we get
\begin{align*}
T_{p_{a,b}}k_w
&=W_a(T_pW_b^{\ast}k_w)=e^{-ib\operatorname{Im} w}e^{-\frac{4}{9}|w-b|^2}(W_ak_{\frac{w-b}{3}})\\
&=e^{-ib\operatorname{Im} w}e^{-\frac{4}{9}|w-b|^2}\left(e^{i\frac{a}{3}\operatorname{Im}w}k_{a+\frac{w-b}{3}}\right)\\
&=e^{-\frac{4|w-b|^2}{9}}e^{i(\frac{a}{3}-b)\operatorname{Im}w}k_{a+\frac{w-b}{3}}.
\end{align*}
This proves \eqref{eq:Tpabkw}.

Finally, we prove \eqref{eq:pab-two-Berezin-0}. Using \eqref{eq:Tpabkw}, we get
\begin{align}
\widetilde{p_{a,b}}^{[0]}(z,w)
&=\langle T_{p_{a,b}}k_w,\,k_z\rangle=e^{-\frac{4|w-b|^2}{9}}e^{i(\frac{a}{3}-b)\operatorname{Im}w}\langle k_{a+\frac{w-b}{3}},\,k_z\rangle\nonumber\\
&=e^{-\frac{4|w-b|^2}{9}}e^{i(\frac{a}{3}-b)\operatorname{Im}w}e^{(a+\frac{\bar w-b}{3})z-\frac{|a+\frac{w-b}{3}|^2}{2}}e^{-\frac{|z|^2}{2}}\nonumber\\
&=e^{-\frac{|z|^2+|w|^2+a^2+b^2}{2}+\frac{z\bar w}{3}+(a-\frac{b}{3})z+(b-\frac{a}{3})\bar w+\frac{ab}{3}},\label{eq:pab-two-Berezin-0-eq}
\end{align}
where the last equality follows from the following equalities:
\begin{align*}
&\quad-\frac{4|w-b|^2}{9}-\frac{|a+\frac{w-b}{3}|^2}{2}+i(\frac{a}{3}-b)\operatorname{Im}w\\
&=-\frac{|w-b|^2}{2}-\frac{a^2}{2}-\frac{a}{3}\operatorname{Re}w+\frac{ab}{3}-i(b-\frac{a}{3})\operatorname{Im}w\\
&=-\frac{|w|^2+a^2+b^2}{2}+\left(b-\frac a3\right)\bigl(\operatorname{Re}w-i\operatorname{Im}w\bigr)+\frac{ab}{3}\\
&=-\frac{|w|^2+a^2+b^2}{2}+\left(b-\frac a3\right)\bar w+\frac{ab}{3},
\end{align*}
and
$$\Big(a+\frac{\bar w-b}{3}\Big)z-\frac{|z|^2}{2}=\frac{z\bar w}{3}+\Big(a-\frac b3\Big)z-\frac{|z|^2}{2}.$$
Taking absolute values on both sides of \eqref{eq:pab-two-Berezin-0-eq} gives
\begin{align}
|\widetilde{p_{a,b}}^{[0]}(z,w)|
&=e^{-\frac{|z|^2+|w|^2+a^2+b^2}{2}+\frac{1}{3}\operatorname{Re}(z\bar w)+(a-\frac{b}{3})\operatorname{Re}z+(b-\frac{a}{3})\operatorname{Re} w+\frac{ab}{3}}\nonumber\\
&=e^{-\frac{|z-a|^2+|w-b|^2}{2}+\frac{1}{3}\operatorname{Re}((z-a)\overline{(w-b)})}.\label{eq:|pab|-two-Berezin-0-eq}
\end{align}
Since
$$\operatorname{Re}((z-a)\overline{(w-b)})=\frac{1}{2}\left(|z-a|^2+|w-b|^2-|(z-a)-(w-b)|^2\right),$$
we derive from \eqref{eq:|pab|-two-Berezin-0-eq} that
\begin{align*}
|\widetilde{p_{a,b}}^{[0]}(z,w)|
&=e^{-\frac{|z-a|^2+|w-b|^2}{3}}e^{-\frac{1}{6}|(z-a)-(w-b)|^2}\\
&\leq e^{-\frac{|z-a|^2+|w-b|^2}{3}}.
\end{align*}
We complete the proof.
\end{proof}

\begin{lemma}\label{lem:pab-heat-transform}
For $a,b\in \R$, we have
$$\|p_{a,b}k_w\|_{L^2(\C,d\lambda)}^2=\frac{9}{5}e^{2(b-a)^2-\frac{4}{5}\big|w-\frac{a+b}{2}\big|^2},\quad w\in \C,$$
and
$$\mathcal H_{\frac{1}{2}}p_{a,b}(z)=\frac{3}{2}e^{-2i(b-a)\operatorname{Im}z}e^{-\big|z-\frac{a+b}{2}\big|^2},$$
where $p_{a,b}$ is defined by \eqref{eq:pab-dfnt}.
\end{lemma}
\begin{proof}
By \eqref{eq:pab-dfnt}, we have
\begin{align*}
\|p_{a,b}k_w\|_{L^2(\C,d\lambda)}^2
&=\frac{1}{\pi}\int_{\C}|p_{a,b}(z)|^2e^{-|w-z|^2}dv(z)\\
&=9e^{2(b-a)^2}\frac{1}{\pi}\int_{\C}e^{-4|z-\frac{a+b}{2}|^2-|w-z|^2}dv(z)\\
&=\frac{9}{5}e^{2(b-a)^2-\frac{4}{5}\big|w-\frac{a+b}{2}\big|^2}
\end{align*}
where the last equality follows from
$$4\Big|z-\frac{a+b}{2}\Big|^2+|w-z|^2=5\Big|z-\frac{2(a+b)+w}{5}\Big|^2+\frac{4}{5}\Big|w-\frac{a+b}{2}\Big|^2.$$

We write $z=x+iy$ and $w=u+iv$. Then we have
\begin{align*}
\mathcal H_{\frac{1}{2}}p_{a,b}(z)
&=\frac{2}{\pi} \int_{\mathbb{C}} p_{a,b}(w) \mathrm{e}^{-2|z-w|^{2}}dv(w)\\
&=\frac{6}{\pi}e^{(b-a)^2}\int_{\R}\int_{\R} e^{-2(u-\frac{a+b}{2})^2-2v^2-4i(b-a)v}e^{-2(x-u)^2-2(y-v)^2}dudv\\
&=\frac{6}{\pi}e^{(b-a)^2}\left(\int_{\R} e^{-2(u-\frac{a+b}{2})^2-2(x-u)^2}du\right)\left(\int_{\R}e^{-2v^2-2(y-v)^2}e^{-4i(b-a)v}dv\right).
\end{align*}
Since
$$2\left(u-\frac{a+b}{2}\right)^2+2(x-u)^2=4\left[u-\left(\frac{x}{2}+\frac{a+b}{4}\right)\right]^2+\left(x-\frac{a+b}{2}\right)^2$$
and
$$2v^2+2(y-v)^2=4\left(v-\frac{y}{2}\right)^2+y^2,$$
we have
\begin{align*}
\mathcal H_{\frac{1}{2}}p_{a,b}(z)
&=\frac{6}{\pi}e^{(b-a)^2-\left(x-\frac{a+b}{2}\right)^2-y^2}\\
&\quad \times\left(\int_{\R} e^{-4\left[u-\left(\frac{x}{2}+\frac{a+b}{4}\right)\right]^2}du\right)\left(\int_{\R}e^{-4\left(v-\frac{y}{2}\right)^2}e^{-4i(b-a)v}dv\right)\\
&=\frac{6}{\pi}e^{(b-a)^2-\left(x-\frac{a+b}{2}\right)^2-y^2}\times \frac{\sqrt{\pi}}{2}\times \frac{\sqrt{\pi}}{2}e^{-(b-a)^2-2i(b-a)y}\\
&=\frac{3}{2}e^{-2i(b-a)\operatorname{Im}z}e^{-\big|z-\frac{a+b}{2}\big|^2}
\end{align*}
to complete the proof.
\end{proof}

Now, we are ready to prove Theorem \ref{thm:BC-conterexample}.

\begin{proof}[Proof of Theorem \ref{thm:BC-conterexample}]
We only need to consider the case $n=1$. Indeed, if $f$ and $g$ have the required properties for $n=1$, then the functions $F$ and $G$ on $\C^n$, defined by
$$F(z)=f(z_1),\quad G(z)=g(z_1),\quad z=(z_1,z_2,\ldots,z_n)\in\C^n,$$
 have the required properties in dimension $n$.

For $a,b\in \R$, let $p_{a,b}$ be the function on $\C$ defined by \eqref{eq:pab-dfnt}.  For any integer $m\geq 0$, let $J_m$ denote the following set of integers:
\begin{equation}\label{eq:Jm-dfnt}
J_m=\{m^2,m^2+1,\ldots,(m+1)^{2}-1\}.
\end{equation}
Each $J_m$ has $2m+1$ elements, and $\{J_m:m\in \mathbb N\}$ forms a partition of $\mathbb N$:
\begin{equation}\label{eq:decomposition-N}
\mathbb N=\bigcup_{m=0}^{\infty}J_m.
\end{equation}
For $j\in J_m$, we define
$$c(j)=m(m+1),$$
which is the midpoint of $J_m$. Then we have
\begin{equation}\label{eq:c(j)-dfnt}
c(j)=\lfloor \sqrt{j}\rfloor(\lfloor \sqrt{j}\rfloor+1),\quad j\in \mathbb N.
\end{equation}
where $\lfloor x\rfloor$ denotes the greatest integer less than or equal to $x$. We observe that, if $j\in J_m$, then $m^2\leq j\leq (m+1)^2-1$ and thus
\begin{equation}\label{eq:c(j)-property}
\quad [j-c(j)]^2\leq m^2\leq j,\quad c(j)=m(m+1)\geq \frac{(m+1)^2-1}{2}\geq \frac{j}{2}.
\end{equation}

(1)
Define
$$f(z)=\sum_{j=0}^{\infty}p_{j,c(j)}(z),\quad z\in \C,$$
where $p_{a,b}$ is defined by \eqref{eq:pab-dfnt}.
We first show that $f$ satisfies \eqref{eq:g-admissibility}. By \eqref{eq:pab-dfnt} and \eqref{eq:c(j)-property}, we have
\begin{align*}
|p_{j,c(j)}(x+iy)|
&=3e^{[c(j)-j]^2}e^{-2\big|x+iy-\frac{j+c(j)}{2}\big|^2}\\
&\leq 3e^{-2y^2}e^{j+c(j)}e^{-2\big(x-\frac{j+c(j)}{2}\big)^2}\\
&=3e^{-2y^2}e^{-2\left[\left(\frac{j+c(j)}{2}\right)^2-(j+c(j))(x+\frac{1}{2})\right]-2x^2}\\
&=3e^{\frac{1}{2}}e^{2x-2y^2}e^{-2\left(\frac{j+c(j)}{2}-x-\frac{1}{2}\right)^2}.
\end{align*}
This implies
\begin{align}
|f(x+iy)|
&\leq \sum_{j=0}^{\infty}|p_{j,c(j)}(x+iy)|\nonumber\\
&\leq 3e^{\frac{1}{2}}e^{2x-2y^2}\sum_{j=0}^{\infty}e^{-2\left(\frac{j+c(j)}{2}-x-\frac{1}{2}\right)^2}\nonumber\\
&\leq 3C_1e^{\frac{1}{2}}e^{2x-2y^2}\label{eq:|f(x+iy)|-estimate}
\end{align}
where
$$C_1=\sup_{t\in \R}\sum_{j=0}^{\infty}e^{-2\left(\frac{j+c(j)}{2}-t\right)^2}<\infty.$$
Here, $C_1$ is finite since $\frac{j+c(j)}{2}$ are distinct points of $\frac{1}{2}\mathbb Z$. As a result, for any $w=u+iv\in \C$ we have
\begin{align*}
\|fk_w\|_{L^2(\C,d\lambda)}^2
&=\frac{1}{\pi}\int_{\C}|f(z)|^2e^{-|w-z|^2}dv(z)\\
&\leq  \frac{(3C_1e^{\frac{1}{2}})^2}{\pi}\int_{\R}\int_{\R}e^{4x-4y^2}e^{-(x-u)^2-(y-v)^2}dxdy\\
&\leq \frac{(3C_1e^{\frac{1}{2}})^2}{\pi}\left(\int_{\R}e^{4x-(x-u)^2}dx\right)\left(\int_{\R}e^{-4y^2-(y-v)^2}dy\right)\\
&<\infty.
\end{align*}
Thus $f$ satisfies \eqref{eq:g-admissibility}.

We next show $\mathcal H_{\frac{1}{2}}f\in L^{\infty}(\C,dv)$. By \eqref{eq:|f(x+iy)|-estimate}, we have
\begin{align*}
\int_{\C}\sum_{j=0}^{\infty}|p_{j,c(j)}(w)|e^{-2|z-w|^2}
&dv(w)\leq 3C_1e^{\frac{1}{2}}\int_{\R}\int_{\R}e^{2x-2y^2}e^{-2(x-u)^2-2(y-v)^2}dxdy\\
&= 3C_1e^{\frac{1}{2}}\left(\int_{\R}e^{2x-2(x-u)^2}dx\right)\left(\int_{\R}e^{-2y^2}e^{-2(y-v)^2}dy\right)\\
&<\infty.
\end{align*}
It follows from Fubini's theorem that
\begin{align}
\mathcal H_{\frac{1}{2}}f(z)
&=\frac{2}{\pi}\int_{\C}\sum_{j=0}^{\infty}p_{j,c(j)}(w)e^{-2|z-w|^2}dv(w)\nonumber\\
&=\sum_{j=0}^{\infty}\frac{2}{\pi}\int_{\C}p_{j,c(j)}(w)e^{-2|z-w|^2}dv(w)\nonumber\\
&=\sum_{j=0}^{\infty}(\mathcal H_{\frac{1}{2}}p_{j,c(j)})(z).\label{eq:heat-tran-f}
\end{align}
Applying Lemma \ref{lem:pab-heat-transform} shows that, if we write $z=x+iy$, then
$$
|\mathcal H_{\frac{1}{2}}f(z)|\leq \sum_{j=0}^{\infty}|\mathcal H_{\frac{1}{2}}p_{j,c(j)}(z)|\leq \frac{3}{2}e^{-y^2}\sum_{j=0}^{\infty}e^{-\left(x-\frac{k+c(k)}{2}\right)^2}\leq \frac{3}{2}\sum_{\ell\in\mathbb Z}e^{-(x-\ell/2)^2}.
$$
This implies $\mathcal H_{\frac{1}{2}}f\in L^{\infty}(\C,dv)$ with
$$\sup_{z\in\C}|\mathcal H_{\frac{1}{2}}f(z)|\leq \frac{3}{2}\sup_{x\in\R}\sum_{\ell\in\mathbb Z}e^{-(x-\ell/2)^2}<\infty.$$

We then show
\begin{equation}\label{eq:Tfkw-sum}
T_fk_w=\sum_{j=0}^{\infty}T_{p_{j,c(j)}}k_w,\quad w\in \C.
\end{equation}
Indeed, if $j>2|w|$, then
$$\Big|w-\frac{c(j)+j}{2}\Big|\geq\frac{c(j)+j}{2}-|w|\geq \frac{j}{2}-|w|>0.$$
By Lemma \ref{lem:pab-heat-transform} and \eqref{eq:c(j)-property}, for any $w\in \C$ we have
\begin{align*}
\sum_{j=0}^{\infty}\|p_{j,c(j)}k_w\|_{L^2(\C,d\lambda)}
&= \sum_{j=0}^{\infty}\frac{3}{\sqrt{5}}e^{[c(j)-j]^2-\frac{2}{5}\big|w-\frac{c(j)+j}{2}\big|^2}\\
&\leq \sum_{0\leq j\leq 2|w|}\frac{3}{\sqrt{5}}e^{j-\frac{2}{5}\big|w-\frac{c(j)+j}{2}\big|^2}+\sum_{ j> 2|w|}\frac{3}{\sqrt{5}}e^{j-\frac{2}{5}\big|w-\frac{c(j)+j}{2}\big|^2}\\
&\leq \sum_{0\leq j\leq 2|w|}\frac{3}{\sqrt{5}}e^{j-\frac{2}{5}\big|w-\frac{c(j)+j}{2}\big|^2}+ \sum_{j>2|w|}\frac{3}{\sqrt{5}}e^{j-\frac{2}{5}\big(\frac{j}{2}-|w|\big)^2}\\
&<\infty.
\end{align*}
This implies \eqref{eq:Tfkw-sum} since the projection from $L^2(\C,d\lambda)$ on $F^2(\C)$ has norm $1$.

If $j\in J_m$, then $c(j)=m(m+1)$, and by Lemma \ref{lem:Tpab} we have
\begin{equation}\label{eq:Tpjk}
T_{p_{j,m(m+1)}}k_{m(m+1)}=k_j,\quad k_j(z)=e^{jz-\frac{j^2}{2}}.
\end{equation}
We observe that
\begin{equation}\label{eq:kskt-inner}
\langle k_s,\,k_t\rangle=e^{-\frac{(s-t)^2}{2}}>0,\quad \forall\, s,t\in\R.
\end{equation}
From \eqref{eq:g1-formula}, \eqref{eq:Tpabkw}, \eqref{eq:Tfkw-sum}, \eqref{eq:Tpjk} and \eqref{eq:kskt-inner}, we derive that
\begin{align*}
\widetilde{f}^{[1]}(m(m+1)&,m(m+1))
=\|T_fk_{m(m+1)}\|^2=\Big\|\sum_{j=0}^{\infty}T_{p_{j,c(j)}}k_{m(m+1)}\Big\|^2\\
&=\Big\|\sum_{j\in J_m}T_{p_{j,m(m+1)}}k_{m(m+1)}+\sum_{\{\ell\in \mathbb N:\ell\notin J_m\}}T_{p_{\ell,c(\ell)}}k_{m(m+1)}\Big\|^2\\
&=\Big\|\sum_{j\in J_m}k_{j}+\sum_{\{\ell\in \mathbb N:\ell\notin J_m\}}e^{-\frac{4}{9}[m(m+1)-c(\ell)]^2}k_{\ell+\frac{m(m+1)-\frac{\ell+c(\ell)}{2}}{3}}\Big\|^2\\
&\geq \Big\|\sum_{j\in J_m}k_{j}\Big\|^2\geq \sum_{j\in J_m}\|k_{j}\|^2=2m+1\to\infty,\quad m\to\infty.
\end{align*}
where the inequalities follow from \eqref{eq:kskt-inner}:
$$\left\langle \sum_{j\in J_m}k_{j},\,\sum_{\{\ell\in \mathbb N:\ell\notin J_m\}}e^{-\frac{4}{9}[m(m+1)-c(\ell)]^2}k_{\ell+\frac{m(m+1)-\frac{\ell+c(\ell)}{2}}{3}}\right\rangle> 0$$
and
$$\langle k_{j_1},\,k_{j_2}\rangle> 0,\quad \,j_1,j_2\in J_m;\,j_1\neq j_2.$$
Thus,
$$\sup_{z,w\in\C^n}|\widetilde{f}^{[1]}(z,w)|=\infty.$$

(2) For $j\in \mathbb N$, let
$$\sigma(j)=2c(j)-j,$$
where $c(j)$ is defined by \eqref{eq:c(j)-dfnt}. Indeed, $\sigma$ is a bijection on $\mathbb N$, and $\sigma$ reverses the order of the integers in $J_m$ for each $m\in \mathbb N$ where
$$J_m=\{m^2,m^2+1,\ldots,(m+1)^{2}-1\}.$$
Define
$$g(z)=\sum_{j=0}^{\infty}p_{j,\sigma(j)}(z),\quad z\in \C,$$
where $p_{a,b}$ is defined by \eqref{eq:pab-dfnt}. We show that $g$ satisfies \eqref{eq:g-admissibility}. By \eqref{eq:pab-dfnt}, \eqref{eq:decomposition-N} and \eqref{eq:c(j)-property}, we have
\begin{align}
|g(x+iy)|
&\leq \sum_{j=0}^{\infty}|p_{j,\sigma(j)}(x+iy)|=3\sum_{j=0}^{\infty}e^{(\sigma(j)-j)^2}e^{-2\big|x+iy-\frac{j+\sigma(j)}{2}\big|^2}\nonumber\\
&\leq 3e^{-2y^2}\sum_{j=0}^{\infty}e^{4(c(j)-j)^2}e^{-2(x-c(j))^2}\nonumber\\
&=3e^{-2y^2}\sum_{m=0}^{\infty}\sum_{j\in J_m}e^{4(c(j)-j)^2}e^{-2(x-c(j))^2}\nonumber\\
&=3e^{-2y^2}\sum_{m=0}^{\infty}e^{-2(x-m(m+1))^2}\sum_{j\in J_m}e^{4(m(m+1)-j)^2}\nonumber\\
&=3e^{-2y^2}\sum_{m=0}^{\infty}e^{-2(x-m(m+1))^2}\sum_{j=-m}^me^{4j^2}\nonumber\\
&\leq 3e^{-2y^2}\sum_{m=0}^{\infty}(2m+1)e^{4m^2}e^{-2(x-m(m+1))^2}\nonumber\\
&\leq 3e^{-2y^2}\sum_{m=0}^{\infty}e^{4m(m+1)}e^{-2(x-m(m+1))^2}\nonumber\\
&=3e^2e^{4x-2y^2}\sum_{m=0}^{\infty}e^{-2[m(m+1)-x-1]^2}\nonumber\\
&\leq 3 C_2e^2e^{4x-2y^2},\label{eq:g(x+iy)-estimate}
\end{align}
where
$$C_2=\sup_{t\in\R}\sum_{m=0}^{\infty}e^{-2[m(m+1)-t]^2}<\infty.$$
As a result, for any $w=u+iv\in \C$ we have
\begin{align*}
\|gk_w\|_{L^2(\C,d\lambda)}^2
&=\frac{1}{\pi}\int_{\C}|g(z)|^2e^{-|w-z|^2}dv(z)\\
&\leq \frac{(3 C_2e^2)^2}{\pi}\int_{\R}\int_{\R}e^{8x-4y^2}e^{-(x-u)^2-(y-v)^2}dxdy\\
&= \frac{(3 C_2e^2)^2}{\pi}\left(\int_{\R}e^{8x-(x-u)^2}dx\right)\left(\int_{\R}e^{-4y^2-(y-v)^2}dy\right)\\
&<\infty.
\end{align*}
Thus, $g$ satisfies \eqref{eq:g-admissibility}.

Next, we show  $\mathcal H_{\frac{1}{2}}g\notin L^{\infty}(\C,dv)$. Similarly to \eqref{eq:heat-tran-f}, by Lemma \ref{lem:pab-heat-transform} and \eqref{eq:g(x+iy)-estimate}, for $z=x+iy$ we have
\begin{equation}\label{eq:heat-transform-g}
\mathcal H_{\frac{1}{2}}g(z)=\sum_{j=0}^{\infty}\mathcal H_{\frac{1}{2}}p_{j,\sigma(j)}(z)=\frac{3}{2}\sum_{j=0}^{\infty}e^{-2i(\sigma(j)-j)\operatorname{Im}z}e^{-|z-c(j)|^2}.
\end{equation}
For an integer $m\geq 0$, let $J_m$ be defined by \eqref{eq:Jm-dfnt}. If $j\in J_m$, then $c(j)=m(m+1)$. Taking $z=m(m+1)$ in \eqref{eq:heat-transform-g}, we have
\begin{align*}
\mathcal H_{\frac{1}{2}}g(m(m+1))
&=\frac{3}{2}\sum_{j=0}^{\infty}e^{-|m(m+1)-c(j)|^2}\\
&\geq \frac{3}{2}\sum_{j\in J_m}e^{-|m(m+1)-c(j)|^2}\\
&=\frac{3}{2}(2m+1)\to \infty,\quad m\to \infty.
\end{align*}
Since $\mathcal H_{\frac{1}{2}}g$ is continuous,
 this implies $\mathcal H_{\frac{1}{2}}g\notin L^{\infty}(\C,dv)$.

Similarly to \eqref{eq:Tfkw-sum}, we have
\begin{equation}\label{eq:Tgkw-sum}
T_gk_w=\sum_{j=0}^{\infty}T_{p_{j,\sigma(j)}}k_w,\quad w\in \C.
\end{equation}
By \eqref{eq:pab-two-Berezin-0} and \eqref{eq:Tgkw-sum}, we have
\begin{align*}
|\widetilde{g}^{[0]}(z,w)|
&= \left|\sum_{j=0}^{\infty}\widetilde{p_{j,\sigma(j)}}^{[0]}(z,w)\right|\leq  \sum_{j=0}^{\infty}|\widetilde{p_{j,\sigma(j)}}^{[0]}(z,w)|\\
&\leq \sum_{j=0}^{\infty}e^{-\frac{|z-j|^2}{3}}e^{-\frac{|w-\sigma(j)|^2}{3}}.
\end{align*}
Let
$$M=\sup_{z\in\C}\sum_{j=0}^{\infty}e^{-\frac{|z-j|^2}{3}},$$
which is finite. Then we have
$$\sup_{z,w\in\C}|\widetilde{g}^{[0]}(z,w)|\leq M$$
and
\begin{align*}
\frac{1}{\pi}\int_{\C}|\widetilde{g}^{[0]}(z,w)|dv(z)
&\leq \sum_{j=0}^{\infty}e^{-\frac{|w-\sigma(j)|^2}{3}}\frac{1}{\pi}\int_{\C}e^{-\frac{|z-j|^2}{3}}dv(z)\\
&\leq 3\sum_{j=0}^{\infty}e^{-\frac{|w-\sigma(j)|^2}{3}}\leq 3M,
\end{align*}
where the last inequality follows from the fact that $\sigma$ is a bijection on $\mathbb N$.

Next, we prove by induction that, for each integer $m\geq 1$,
\begin{equation}\label{eq:gm-leq-3M}
\sup_{z,w\in\C}|\widetilde{g}^{[m]}(z,w)|\leq \frac{(3M)^{2^m}}{3}
\end{equation}
and
\begin{equation}\label{eq:gm-integral-leq-3M}
\frac{1}{\pi}\int_{\C}|\widetilde{g}^{[m]}(z,w)|dv(z)\leq (3M)^{2^m}.
\end{equation}
Assume that \eqref{eq:gm-leq-3M} and \eqref{eq:gm-integral-leq-3M} hold for $m-1$. Then we have
\begin{align*}
|\widetilde{g}^{[m]}(z,w)|
&=\frac{1}{\pi}\left|\int_{\C}\widetilde{g}^{[m-1]}(u,w)\overline{\widetilde{g}^{[m-1]}(u,z)}\,dv(u)\right|\\
&\leq \frac{1}{\pi}\int_{\C}|\widetilde{g}^{[m-1]}(u,w)||\widetilde{g}^{[m-1]}(u,z)|dv(u)\\
&\leq \frac{(3M)^{2^{m-1}}}{3}\frac{1}{\pi}\int_{\C}|\widetilde{g}^{[m-1]}(u,z)|dv(u)\\
&\leq \frac{(3M)^{2^{m}}}{3}.
\end{align*}
Moreover, by Tonelli's theorem we have
\begin{align*}
\frac{1}{\pi}\int_{\C}|\widetilde{g}^{[m]}(z,w)|dv(z)
&=\frac{1}{\pi}\int_{\C}\frac{1}{\pi}\left|\int_{\C}\widetilde{g}^{[m-1]}(u,w)\overline{\widetilde{g}^{[m-1]}(u,z)}\,dv(u)\right|dv(z)\\
&\leq\frac{1}{\pi}\int_{\C}\frac{1}{\pi}\int_{\C}|\widetilde{g}^{[m-1]}(u,w)||\widetilde{g}^{[m-1]}(u,z)|dv(u)dv(z)\\
&= \frac{1}{\pi}\int_{\C}|\widetilde{g}^{[m-1]}(u,w)|\frac{1}{\pi}\int_{\C}|\widetilde{g}^{[m-1]}(u,z)|dv(z)dv(u)\\
&\leq (3M)^{2^{m-1}}\frac{1}{\pi}\int_{\C}|\widetilde{g}^{[m-1]}(u,w)|dv(u)\\
&\leq (3M)^{2^{m}}.
\end{align*}
By induction, we conclude that  \eqref{eq:gm-leq-3M} and \eqref{eq:gm-integral-leq-3M} hold for all $m\geq 1$. It follows that
$$\sup_{m\geq 0}\Big(\sup_{z\in \C^n}\big|\widetilde{g}^{[m]}(z,z)\big|\Big)^{\frac{1}{2^m}}\leq 3M<\infty.$$
We complete the proof.
\end{proof}

\section{The reproducing kernel thesis and the general version of Nazarov theorem}\label{sec:TKT}

In this section, using   the following hat function $h$ on $[-\pi,\pi]$ we prove Theorems \ref{thm:finite-term-not-enough} and \ref{thm:compact-example}:
\begin{equation}\label{eq:h-dfnt}
h(\theta)=\begin{cases}
  1-\frac{4|\theta|}{\pi},& |\theta|\leq\frac{\pi}{4},\\ \noalign{\vskip 8pt}
  0,& \frac{\pi}{4}<|\theta|\leq\pi.
 \end{cases}
\end{equation}
For $k\in \mathbb Z$, let $\widehat{h}(k)$ denote the Fourier coefficient of $h$ at $k$  defined by
$$\widehat{h}(k)=\frac{1}{2\pi}\int_{-\pi}^{\pi}h(\theta)e^{ik\theta}d\theta.$$

\begin{lemma}\label{lem:GN-property}
Let $h$ be the function on $[-\pi,\pi]$ defined by \eqref{eq:h-dfnt}. For each positive integer $N$, $t\geq 0$,  let $
G_N(t)$ denote the $N+1$-th Fourier coefficient of the function $h(\theta)e^{(1-e^{-i\theta})t}:$
$$
G_N(t)=\frac{1}{2\pi}\int_{-{\pi}}^{{\pi}}h(\theta)e^{-i(N+1)\theta}e^{(1-e^{-i\theta})t}d\theta.
$$
Then
\begin{enumerate}
\item [(1)] there is a constant $C>0$ such that for $t\geq 0$ and an integer $N\geq 1$, we have
$$|G_N(t)|\leq \frac{C(1+t)^2e^{(1-\frac{\sqrt{2}}{2})t}}{(N+1)^2}.$$
\item [(2)] for every integer $k\geq0$, the following integral converges absolutely and
\begin{equation}\label{eq:GN-fourier-moment}
\frac{1}{k!}\int_0^\infty G_N(t)t^{k}e^{-t}dt=\widehat h(N-k).
\end{equation}
\end{enumerate}
\end{lemma}
\begin{proof}
(1)  Let
$$F_t(\theta)=h(\theta)e^{(1-e^{-i\theta})t}.$$
Then $F_t(\theta )$ is a piecewisely smooth function on $[-\pi, \pi]$. In fact,    $F_t(\theta)$ equals   $(1-\frac{4\theta}{\pi})e^{(1-e^{-i\theta})t}$ on  $(0, \frac{\pi}{4})$, thus we have
\begin{align*}
F_t^{\prime}(\theta) &=-\frac{4}{\pi}e^{(1-e^{-i\theta})t}+ite^{-i\theta}(1-\frac{4\theta}{\pi})e^{(1-e^{-i\theta})t}\\
F_t^{\prime\prime}(\theta) &=-ite^{-i\theta}\frac{8}{\pi}e^{(1-e^{-i\theta})t}+te^{-i\theta}(1-\frac{4\theta}{\pi})e^{(1-e^{-i\theta})t}-t^2e^{-2i\theta}(1-\frac{4\theta}{\pi})e^{(1-e^{-i\theta})t}.
\end{align*}
So  $F_t(\frac{\pi}{4})=0$, $F_t(0)=1$,
\begin{align}
	F_t^{\prime}(\frac{\pi}{4}^-) &=-\frac{4}{\pi}e^{(1-e^{-i\frac{\pi}{4} })t} \label{F1}\\
	F_t^{\prime}(0^+) &=-\frac{4}{\pi}+it \label{F2}\\
	|F_t^{\prime\prime}(\theta)|&\leq (1+t)^2e^{(1-\frac{\sqrt{2}}{2})t} \label{F3}
	\end{align}
for $\theta \in (0, \frac{\pi}{4}).$
Since    $F_t(\theta)$ equals   $(1+\frac{4\theta}{\pi})e^{(1-e^{-i\theta})t}$ on  $ (-\frac{\pi}{4}, 0)$, we have
\begin{align*}
	F_t^{\prime}(\theta) &=\frac{4}{\pi}e^{(1-e^{-i\theta})t}+ite^{-i\theta}(1+\frac{4\theta}{\pi})e^{(1-e^{-i\theta})t}\\
	F_t^{\prime\prime}(\theta) &=ite^{-i\theta}\frac{8}{\pi}e^{(1-e^{-i\theta})t}+te^{-i\theta}(1+\frac{4\theta}{\pi})e^{(1-e^{-i\theta})t}-t^2e^{-2i\theta}(1+\frac{4\theta}{\pi})e^{(1-e^{-i\theta})t}.
\end{align*}
Thus  $F_t(-\frac{\pi}{4})=0$,
\begin{align}
	F_t^{\prime}(-\frac{\pi}{4}^+) &=\frac{4}{\pi}e^{(1-e^{i\frac{\pi}{4} })t} \label{G1}\\
	F_t^{\prime}(0^-) &=\frac{4}{\pi}+it \label{G2}\\
	|F_t^{\prime\prime}(\theta)|&\leq (1+t)^2e^{(1-\frac{\sqrt{2}}{2})t} \label{G3}
\end{align}
for $\theta \in (-\frac{\pi}{4}, 0).$
 An application of the integration by parts gives
\begin{align}
&\int_{0}^{{\pi}}h(\theta)
e^{-i(N+1)\theta}e^{(1-e^{-i\theta})t}d\theta=\int_{0}^{\frac{\pi}{4}}h(\theta)
e^{-i(N+1)\theta}e^{(1-e^{-i\theta})t}d\theta \nonumber\\
&=\int_{0}^{\frac{\pi}{4}}F_t(\theta)e^{-i(N+1)\theta}\,d\theta\nonumber\\
&=-\frac{1}{i(N+1)}\int_{0}^{\frac{\pi}{4}}F_t(\theta)\,de^{-i(N+1)\theta}\nonumber\\
&=\frac{1}{i(N+1)}+\frac{1}{i(N+1)}\int_{0}^{\frac{\pi}{4}}F_t'(\theta)e^{-i(N+1)\theta}\,d\theta\nonumber\\
&=\frac{1}{i(N+1)}+\frac{1}{i(N+1)}\nonumber\\
&\quad \times\left[\frac{	F_t^{\prime}(0^+)}{i(N+1)}-\frac{	 F_t^{\prime}(\frac{\pi}{4}^-)e^{-i(N+1)\frac{\pi}{4}}}{i(N+1)}+\frac{1}{i(N+1)}\int_{0}^{\frac{\pi}{4}}F_t^{\prime\prime}(\theta)e^{-i(N+1)\theta}\,d\theta\right]\nonumber\\
&=\frac{1}{i(N+1)}-\frac{1}{(N+1)^2}\left[	 F_t^{\prime}(0^+)-F_t^{\prime}(\frac{\pi}{4}^-)e^{-i(N+1)\frac{\pi}{4}}+\int_{0}^{\frac{\pi}{4}}F_t^{\prime\prime}(\theta)e^{-i(N+1)\theta}\,d\theta\right].\label{eq:intergal-h}
\end{align}
Similarly,
\begin{align*}
&\int_{-{\pi}}^{0}h(\theta)e^{-i(N+1)\theta}e^{(1-e^{-i\theta})t}d\theta=\int_{-\frac{\pi}{4}}^{0}h(\theta)e^{-i(N+1)\theta}e^{(1-e^{-i\theta})t}d\theta\\
&=\int_{-\frac{\pi}{4}}^{0}F_t(\theta)e^{-i(N+1)\theta}\,d\theta\nonumber\\
&=-\frac{1}{i(N+1)}\int_{-\frac{\pi}{4}}^{0}F_t(\theta)\,de^{-i(N+1)\theta}\nonumber\\
&=-\frac{1}{i(N+1)}-\frac{1}{(N+1)^2}[F_t^{\prime}(-\frac{\pi}{4}^+)e^{i(N+1)\frac{\pi}{4}}-	F_t^{\prime}(0^-) +\int^{0}_{-\frac{\pi}{4}}F_t^{\prime\prime}(\theta)e^{-i(N+1)\theta}\,d\theta].
\end{align*}
As a result, we have
\begin{align}\label{eq:GN-estimate}
&G_N(t)=-\frac{1}{ 2\pi (N+1)^2  }[\int_{-\frac{\pi}{4}}^{\frac{\pi}{4}}F_t^{\prime\prime}(\theta)e^{-i(N+1)\theta}\,d\theta \nonumber\\ &+F_t^{\prime}(0^+)-F_t^{\prime}(\frac{\pi}{4}^-)e^{-i(N+1)\frac{\pi}{4}} +F_t^{\prime}(-\frac{\pi}{4}^+)e^{i(N+1)\frac{\pi}{4}}-	F_t^{\prime}(0^-) ].
\end{align}

Substituting \eqref{F1}, \eqref{F2}, \eqref{F3}, \eqref{G1}, \eqref{G2} and \eqref{G3} into \eqref{eq:GN-estimate}, we obtain
\begin{align*}
|G_N(t)|
&\leq \frac{1}{2\pi(N+1)^2}\left(\Big|F_t'\left(\frac{\pi}{4}^-\right)\Big|+\Big|F_t'\left(-\frac{\pi}{4}^+\right)\Big|+|F_t'(0^+)-F_t'(0^-)|\right) \\
&\quad + \frac{1}{2\pi(N+1)^2}\left(\int_{-\frac{\pi}{4}}^{\frac{\pi}{4}}|F_t''(\theta)|\,d\theta\right) \\
&\leq  \frac{C(1+t)^2e^{(1-\frac{\sqrt{2}}{2})t}}{(N+1)^2},\quad N\geq 1,\,\,t\geq 0,
\end{align*}
for the positive constant $C=\frac{16}{\pi^2}$.

(2) For $|\theta|<\frac{\pi}{4}$, we have
$$|h(\theta)e^{-i(N+1)\theta}e^{(1-e^{-i\theta})t}|\leq |h(\theta)|e^{\left(1-\frac{\sqrt{2}}{2}\right)t}.$$
This implies that, for $k\geq 0$,
\begin{align*}
\int_0^{\infty}\int_{-\frac{\pi}{4}}^{\frac{\pi}{4}}|h(\theta)e^{-i(N+1)\theta}e^{(1-e^{-i\theta})t}|t^ke^{-t} d\theta dt
&\leq \left(\int_{-\frac{\pi}{4}}^{\frac{\pi}{4}}|h(\theta)|d\theta\right)\left(\int_0^{\infty}t^ke^{-\frac{\sqrt{2}}{2}t}dt\right)\\
&<\infty.
\end{align*}
Then by Fubini's theorem and a change of variables, we get
\begin{align*}
\frac{1}{k!}\int_0^\infty G_N(t)e^{-t}t^k\,dt
&=\frac{1}{2\pi}\int_{-\frac{\pi}{4}}^{\frac{\pi}{4}}h(\theta)e^{-i(N+1)\theta}
\left(\frac{1}{k!}\int_0^\infty t^ke^{-e^{-i\theta}t}\,dt\right)d\theta\\
&=\frac{1}{2\pi}\int_{-\frac{\pi}{4}}^{\frac{\pi}{4}}h(\theta)e^{-i(N+1)\theta}e^{i(k+1)\theta}d\theta\\
&=\frac{1}{2\pi}\int_{-\frac{\pi}{4}}^{\frac{\pi}{4}}
h(\theta)e^{-i(N-k)\theta}\,d\theta\\
&=\widehat h(N-k),
\end{align*}
to complete the proof.
\end{proof}

We now turn to prove Theorem \ref{thm:finite-term-not-enough}.

\begin{proof}[Proof of Theorem \ref{thm:finite-term-not-enough}]
We first consider the case $n=1$. Let $h$ be the function on $[-\pi,\pi]$ defined by \eqref{eq:h-dfnt}. The Fourier coefficient of $h$ is given by
$$\widehat{h}(k)=\frac{1}{2\pi}\int_{-\pi}^{\pi}h(\theta)e^{ik\theta}d\theta=\frac{1}{8}\left(\frac{\sin(\pi k/8)}{\pi k/8}\right)^2, \qquad k\in\mathbb Z,$$
where the quotient at $k=0$ is interpreted as $1$. Then the Fourier coefficients of $h$ satisfy
\begin{equation}\label{eq:h-Fourier}
\widehat{h}(0)=\frac{1}{8},\quad \widehat{h}(8k)=0,\quad k\in \mathbb Z\setminus\{0\}.
\end{equation}
Moreover, there is a constant $C_0>0$, independent of $k$, such that
\begin{equation}\label{eq:h-Fourier-decay}
|\widehat{h}(k)|\leq \frac{C_0}{(1+|k|)^2},\quad k\in\mathbb Z.
\end{equation}

For an integer $N\geq 1$, let
\begin{equation}\label{eq:GN-dfnt}
G_N(t)=\frac{1}{2\pi}\int_{-\frac{\pi}{4}}^{\frac{\pi}{4}}h(\theta)e^{-i(N+1)\theta}e^{(1-e^{-i\theta})t}d\theta,\quad t\geq 0.
\end{equation}
and
\begin{equation}\label{eq:g-dfnt}
g(z)=\sum_{k=1}^{\infty}kG_{8^k}(|z|^2),\quad z\in \C.
\end{equation}
Next, we show that $g$ satisfy \eqref{eq:g-admissibility}. By Lemma \ref{lem:GN-property}, there is a positive constant $C$ such that
$$
|G_{8^k}(|z|^2)|\leq \frac{C(1+|z|^2)^2e^{(1-\frac{\sqrt{2}}{2})|z|^2}}{(8^k+1)^2},\quad \forall\, k\in \mathbb N^+.
$$
Thus, the series in \eqref{eq:g-dfnt} converges absolutely and locally uniformly, and
$$|g(z)|\leq C\left(\sum_{k=1}^{\infty}\frac{k}{(1+8^k)^2}\right)(1+|z|^2)^2e^{(1-\frac{\sqrt{2}}{2})|z|^2}.$$
As a result, for any $w\in \C$ we have
\begin{align*}
\|gk_w\|_{L^2(\C,d\lambda)}^2
&=\frac{1}{\pi}\int_{\C}|g(z)|^2e^{-|w-z|^2}dv(z)\\
&\leq\frac{C^2 e^{-|w|^2}}{\pi}\left(\sum_{k=1}^{\infty}\frac{k}{(1+8^k)^2}\right)^2\int_{\C}(1+|z|^2)^4e^{-(\sqrt{2}-1)|z|^2+2|z||w|}dv(z)\\
&<\infty.
\end{align*}
Thus, $g$ satisfies \eqref{eq:g-admissibility}.

For an integer $j\geq 0$, let
$$\mu_j=\frac{2}{j!}\int_0^\infty g(r)r^{2j+1}e^{-r^2}\,dr.$$
By Lemma \ref{lem:GN-property} and a change of variables, we have
\begin{align}
\mu_j
&=\frac{2}{j!}\int_0^\infty \left(\sum_{k=1}^{\infty}kG_{8^k}(r^2)\right)r^{2j+1}e^{-r^2}\,dr\nonumber\\
&=\sum_{k=1}^{\infty}\frac{ k}{j!}\int_0^\infty G_{8^k}(r)r^{j}e^{-r}\,dr\nonumber\\
&=\sum_{k=1}^{\infty}k\widehat{h}(8^k-j)\geq 0,\label{eq:mu-j-g}
\end{align}
where the interchange of integration and summation is justified by part (1) of Lemma \ref{lem:GN-property}. Then by \eqref{eq:h-Fourier} and \eqref{eq:mu-j-g} we have
\begin{equation}\label{eq:mu-8}
\mu_{{8^{\ell}}}=\frac{\ell}{8},\quad \ell\in\mathbb N.
\end{equation}

By Proposition \ref{prop:radial-symbol}, for $m\geq 0$ we have
$$\widetilde{g}^{[m]}(z,w)=e^{-\frac{|z|^2+|w|^2}{2}}\sum_{j=0}^\infty\mu_j^{2^m}\frac{ (z\bar w)^j}{j!}.$$
In particular,
$$\widetilde{g}^{[m]}(z,z)=e^{-|z|^2}\sum_{j=0}^\infty\mu_j^{2^m}\frac{ |z|^{2j}}{j!},\quad z\in\C.$$
Next, we show that
$$\sup_{s\ge0}e^{-s}\sum_{j=0}^{\infty}\mu_j^{2^m}\frac{s^j}{j!}<\infty \qquad\text{for every }m\ge1.$$
Since $h$ is continuous and $\sum_{k\in \mathbb Z}|\widehat{h}(k)|<\infty$ by \eqref{eq:h-Fourier-decay}, the Fourier series of $h$ converges uniformly to $f$ (see \cite[Corollary 2.3]{SS} for example), and thus
\begin{equation}\label{eq:sum-Fourier-h}
\sum_{k\in\mathbb Z}\widehat{h}(k)=h(0)=1.
\end{equation}
Thus, the Fourier coefficients of $h$ define a probability measure on $\mathbb Z$.
By \eqref{eq:mu-j-g}, we can rewrite $\mu_j$ as
$$\mu_j=\sum_{k=1}^{\infty}k\widehat{h}(8^k-j)+\sum_{\{\ell\in \mathbb Z:\ell\neq 8^k-j,k\in\mathbb N^+\}}0\cdot \widehat{h}(\ell).$$
Since for each $j$, the integers $8^k-j$ are distinct, applying Jensen's inequality  gives
$$\mu_j^{2^m}\leq \sum_{k=1}^{\infty}k^{2^m}\widehat{h}(8^k-j).$$
As a result, we have
\begin{equation}\label{eq:sumation-leq1}
e^{-s}\sum_{j=0}^{\infty}\mu_j^{2^m}\frac{s^j}{j!}\leq \sum_{k=1}^{\infty}k^{2^m}\sum_{j=0}^{\infty}\frac{e^{-s}s^j}{j!}\widehat{h}(8^k-j)
\end{equation}
Clearly, for each $j\geq 1$ the function $f_j(s)=\frac{e^{-s}s^j}{j!}$ achieves its maximum at $s=j$. Then by Stirling's formula there is a constant $C>0$, independent of $j$, such that
$$\sup_{s\geq 0}\frac{e^{-s}s^j}{j!}\leq e^{-j}\frac{j^j}{j!}\leq \frac{C}{\sqrt{j+1}},\quad j\geq 0.$$
Substituting this inequality into \eqref{eq:sumation-leq1} yields
\begin{equation}\label{eq:sumation-leq2}
e^{-s}\sum_{j=0}^{\infty}\mu_j^{2^m}\frac{s^j}{j!}\leq C\sum_{k=1}^{\infty}k^{2^m}\sum_{j=0}^{\infty}\frac{\widehat{h}(8^k-j)}{\sqrt{j+1}}.
\end{equation}
For each $k\geq 1$, we have
\begin{equation}\label{eq:split-summation}
\sum_{j=0}^{\infty}\frac{\widehat{h}(8^k-j)}{\sqrt{j+1}}=\sum_{j\geq 8^k/2}\frac{\widehat{h}(8^k-j)}{\sqrt{j+1}}+\sum_{0\leq j< 8^k/2}\frac{\widehat{h}(8^k-j)}{\sqrt{j+1}}.
\end{equation}
If $j\geq 8^k/2$, then $j+1\geq \frac{8^k+1}{2}$. Thus by \eqref{eq:sum-Fourier-h} we have
\begin{equation}\label{eq:split-summation-1}
\sum_{j\geq 8^k/2}\frac{\widehat{h}(8^k-j)}{\sqrt{j+1}}\leq \frac{\sqrt{2}}{\sqrt{8^k+1}}\sum_{j\geq 8^k/2}\widehat{h}(8^k-j)\leq \frac{\sqrt{2}}{\sqrt{8^k+1}}.
\end{equation}
If $0\leq j< 8^k/2$, then
$$1+|8^k-j|=1+8^k-j\geq \frac{8^k+1}{2},$$
and combining this with \eqref{eq:h-Fourier-decay} gives
$$\widehat{h}(8^k-j)\leq\frac{C_0}{(1+|8^k-j|)^2}\leq \frac{4C_0}{(8^k+1)^2}.$$
As a result, we have
\begin{align}
\sum_{0\leq j< 8^k/2}\frac{\widehat{h}(8^k-j)}{\sqrt{j+1}}
&\leq \frac{4C_0}{(8^k+1)^2}\sum_{0\leq j< 8^k/2}\frac{1}{\sqrt{j+1}}\leq \frac{4C_0}{(8^k+1)^2}\sum_{j=1}^{8^k+1}\frac{1}{\sqrt{j}}\nonumber\\
&\leq \frac{4C_0}{(8^k+1)^2}\int_0^{8^k+1}x^{-\frac{1}{2}}dx=\frac{8C_0}{(8^k+1)^{3/2}}.\label{eq:split-summation-2}
\end{align}
It follows from \eqref{eq:sumation-leq2}, \eqref{eq:sumation-leq2}, \eqref{eq:split-summation}, \eqref{eq:split-summation-1} and \eqref{eq:split-summation-2} that, for any $m\geq 1$,
$$\sup_{s\geq 0}e^{-s}\sum_{j=0}^{\infty}\mu_j^{2^m}\frac{s^j}{j!}\leq C(\sqrt{2}+8C_0)\sum_{k=1}^{\infty}\frac{k^{2^m}}{\sqrt{8^k+1}}<\infty.$$
From this and \eqref{eq:gm-CS}, we derive that, for any $m\geq 1$,
$$\sup_{z\in\C}\widetilde{g}^{[m]}(z,z)=\sup_{z\in\C}e^{-|z|^2}\sum_{j=0}^\infty\mu_j^{2^m}\frac{ |z|^{2j}}{j!}<\infty.$$
For $m=0$, since
$$|\widetilde{g}^{[0]}(z,z)|=|\langle T_gk_z,k_z\rangle|\leq \|T_gk_z\|=\widetilde{g}^{[1]}(z,z)^{\frac{1}{2}},$$
we also have
$$\sup_{z\in\C}|\widetilde{g}^{[0]}(z,z)|<\infty.$$

On the other hand, for each $\ell\geq 1$, by \eqref{eq:mu-8} we have
$$\sup_{z\in\C}|\widetilde{g}^{[m]}(z,z)|\geq \widetilde{g}^{[m]}(8^{\frac{\ell}{2}},8^{\frac{\ell}{2}})\geq e^{-8^{\ell}}\frac{(8^{\ell})^{8^{\ell}}}{(8^{\ell})!}\left(\frac{\ell}{8}\right)^{2^m}.$$
As a result, for any $\ell\geq 1$ we have
$$\liminf_{m\to\infty}\Big(\sup_{z\in \C^n}\big|\widetilde{g}^{[m]}(z,z)\big|\Big)^{\frac{1}{2^m}}\geq \frac{\ell}{8}.$$
Since $\ell$ is arbitrary, It follows that
$$\sup_{m\geq 0}\Big(\sup_{z\in \C^n}\big|\widetilde{g}^{[m]}(z,z)\big|\Big)^{\frac{1}{2^m}}=\infty.$$
This finishes the proof for the case $n=1$.

For the higher dimension, we define $g_n$ on $\C^n$ by
$$g_n(z_1,z_2,\ldots,z_n)=g(z_1).$$
Then $g_n$ satisfies the required conditions. We complete the proof.
\end{proof}

We next give the proof of Theorem \ref{thm:compact-example}, which shows that vanishing of all higher order two-variable Berezin transforms of $g$ at infinity does not imply the compactness of $T_g$.

\begin{proof}[Proof of Theorem \ref{thm:compact-example}]
For simplicity, we only consider the case $n=1$. The higher-dimensional case follows by a similar argument.

Let $h$ be the function defined by \eqref{eq:h-dfnt}:
\begin{equation*}
h(\theta)=\begin{cases}
  1-\frac{4|\theta|}{\pi},& |\theta|\leq\frac{\pi}{4},\\ \noalign{\vskip 8pt}
  0,& \frac{\pi}{4}<|\theta|\leq\pi.
 \end{cases}
\end{equation*}
The Fourier coefficient of $h$ is given by
$$\widehat{h}(k)=\frac{1}{2\pi}\int_{-\pi}^{\pi}h(\theta)e^{ik\theta}d\theta=\frac{1}{8}\left(\frac{\sin(\pi k/8)}{\pi k/8}\right)^2, \qquad k\in\mathbb Z,$$
where the quotient at $k=0$ is interpreted as $1$.
For an integer $N\geq 1$, we define
\begin{equation}
G_N(t)=\frac{1}{2\pi}\int_{-\frac{\pi}{4}}^{\frac{\pi}{4}}h(\theta)e^{-i(N+1)\theta}e^{(1-e^{-i\theta})t}d\theta,\quad t\geq 0.
\end{equation}
Clearly, each $G_N$ is real-valued.

Define
\begin{equation}\label{eq:g-for-compactness}
g(z)=\sum_{k=1}^{\infty}G_{8^k}(|z|^2),\quad z\in \C.
\end{equation}
By Lemma \ref{lem:GN-property}, the series in \eqref{eq:g-for-compactness} converges absolutely and locally uniformly, and
$$|g(z)|\leq C\left(\sum_{k=1}^{\infty}\frac{1}{(1+8^k)^2}\right)(1+|z|^2)^2e^{(1-\frac{\sqrt{2}}{2})|z|^2}.$$
Thus, $g$ satisfies \eqref{eq:g-admissibility}.

For an integer $j\geq 0$, let
$$\mu_j=\frac{2}{j!}\int_0^\infty g(r)r^{2j+1}e^{-r^2}\,dr.$$
By Lemma \ref{lem:GN-property} again and a change of variables, we have
\begin{align}
\mu_j
&=\frac{2}{j!}\int_0^\infty \left(\sum_{k=1}^{\infty}G_{8^k}(r^2)\right)r^{2j+1}e^{-r^2}\,dr\nonumber\\
&=\sum_{k=1}^{\infty}\frac{ 1}{j!}\int_0^\infty G_{8^k}(r)r^{j}e^{-r}\,dr\nonumber\\
&=\sum_{k=1}^{\infty}\widehat{h}(8^k-j)\geq 0,\label{eq:mu-j-g-compactness}
\end{align}
where the interchange of integration and summation is justified by part (1) of Lemma \ref{lem:GN-property}.
Since for each $j$, the integers $8^k-j$ are distinct, by \eqref{eq:mu-j-g-compactness} and \eqref{eq:sum-Fourier-h} we have
\begin{equation}\label{eq:mu-j<=1}
0\leq \mu_j=\sum_{k=1}^{\infty}\widehat{h}(8^k-j)\leq 1.
\end{equation}
Since $g$ is real-valued, by \eqref{eq:radial-eigen} we have
$$T_ge_j=\mu_je_j,\quad j\in \mathbb N,$$
where $\{e_j:j\in \mathbb N\}$ is an orthonormal basis of $F^2(\C)$ and
$$e_j(z)=\frac{1}{\sqrt{j!}}z^j,\quad j\in \mathbb N.$$
Thus, $T_g$ is bounded on $F^2(\C)$. On the other hand, by \eqref{eq:h-Fourier} and \eqref{eq:mu-j-g-compactness} we have
$$
\mu_{{8^{\ell}}}=\frac{1}{8},\quad \ell\in\mathbb N.
$$
Thus $T_g$ is not compact.

It remains to prove \eqref{eq:vanishing-condition}. By Proposition \ref{prop:radial-symbol} and \eqref{eq:mu-j<=1}, for $m\geq 0$ we have
$$\widetilde{g}^{[m]}(z,z)=e^{-|z|^2}\sum_{j=0}^\infty\mu_j^{2^m}\frac{ |z|^{2j}}{j!}\leq e^{-|z|^2}\sum_{j=0}^\infty\mu_j\frac{ |z|^{2j}}{j!}.$$
As a result, it suffices to show
$$\lim_{|z|\to \infty}e^{-|z|^2}\sum_{j=0}^\infty\mu_j\frac{ |z|^{2j}}{j!}=0.$$
Equivalently, we need to show that the series $\sum_{j=0}^{\infty}\mu_j$ is Borel summable to $0$; see \cite[Definition 2.1]{Ko} for example. By\cite[Section 5]{Ko} and \cite[Lemma 18.1]{Ko}, we only need to show that
$$\sum_{j=0}^N\mu_j=o(\sqrt{N}),\quad N\to\infty.$$
By \eqref{eq:mu-j-g-compactness}, we have
\begin{equation}\label{eq:partial-sum-mu-j}
\sum_{j=0}^N\mu_j=\sum_{j=0}^N\sum_{k=1}^{\infty}\widehat{h}(8^k-j).
\end{equation}
For each $\ell\in\mathbb Z$, the equality $8^k-j=\ell$ holds for some integer $0\leq j\leq N$ if and only if $\ell\leq 8^k\leq \ell+N$.
Consequently, the term $\widehat{h}(\ell)$ occurs $\operatorname{Card}(S\cap[\ell,\ell+N])$ times in the double sum on the right-hand side of \eqref{eq:partial-sum-mu-j}, where
$$
S=\{8^k:k\in\mathbb N^+\}.
$$
By this observation and \eqref{eq:mu-j<=1}, we have
\begin{equation}\label{eq:partial-sum-mu-j1}
\sum_{j=0}^N\mu_j=\sum_{\ell\in\mathbb Z}\widehat{h}(\ell)\times\operatorname{Card}(S\cap[\ell,\ell+N]).
\end{equation}
If $M=\operatorname{Card}(S\cap[\ell,\ell+N])$, then $N\geq 8^M-8$, and thus
\begin{equation}\label{eq:cardinality}
\operatorname{Card}(S\cap[\ell,\ell+N])\leq \frac{\log(N+8)}{\log8}.
\end{equation}
Since $\sum_{\ell\in\mathbb Z}\widehat{h}(\ell)=1$ by \eqref{eq:sum-Fourier-h}, we conclude from \eqref{eq:partial-sum-mu-j1} and \eqref{eq:cardinality} that
$$\sum_{j=0}^N\mu_j\leq \frac{\log(N+8)}{\log8}=o(\sqrt{N}),\quad N\to \infty$$
We complete the proof.
\end{proof}

To end this section we present the proof of the general version of  the Nazarov theorem on
the Fock space.

\begin{proof}[Proof of Theorem \ref{thm:no-constant}]
Fix a nonnegative smooth function $\varphi$ on $\R$ supported in $(0,1)$ and normalized so that
$$\int_0^1\varphi(t)dt=\int_0^{\infty}\varphi(t)dt=1.$$
For each integer $k\geq 1$, we define
\begin{equation}\label{eq:gk-dfnt}
g_k(z)=(-1)^{k+n-1}e^{|z|^2}\varphi^{(k+n-1)}(|z|^2),\quad z\in\C^n,
\end{equation}
where $\varphi^{(k+n-1)}$ denotes the $(k+n-1)$-th derivative of $\varphi$. Then each $g_k$ belongs to $C_c^{\infty}(\C^n)$.

Since $g_k$ is radial, Proposition \ref{prop:radial-symbol} yields
\begin{equation}\label{eq:gk-Berezin-m}
\widetilde{g_k}^{[m]}(z,z)=\begin{cases}
e^{-|z|^2}\sum_{j=0}^\infty\mu_{k,j}\frac{  |z|^{2j}}{j!},& m=0,\\[6pt]
e^{-|z|^2}\sum_{j=0}^\infty|\mu_{k,j}|^{2^m}\frac{  |z|^{2j}}{j!},& m\geq 1,
\end{cases}
\end{equation}
where
\begin{equation}\label{eq:mu-kj}
\mu_{k,j}=\frac{2}{\Gamma(j+n)}\int_0^\infty g_k(r)r^{2(j+n)-1}e^{-r^2}\,dr.
\end{equation}
Substituting \eqref{eq:gk-dfnt} into \eqref{eq:mu-kj}, making a change of variables and then integrating by parts $k+n-1$ times gives
\begin{align*}
\mu_{k,j}
&=\frac{2(-1)^{k+n-1}}{\Gamma(j+n)}\int_0^\infty \varphi^{(k+n-1)}(r^2)r^{2(j+n)-1}\,dr\\
&=\frac{(-1)^{k+n-1}}{\Gamma(j+n)}\int_0^1 \varphi^{(k+n-1)}(r)r^{j+n-1}\,dr\\
&=\frac{1}{\Gamma(j+n)}\int_0^1 \varphi(r)\left(\frac{d^{k+n-1}}{dr^{k+n-1}}r^{j+n-1}\right)\,dr.
\end{align*}
Consequently, $\mu_{k,j}\geq 0$ and
\begin{equation}\label{eq:mu-k-j}
\mu_{k,j}=\begin{cases}
0, & \text{if } j<k\\[6pt]
\frac{1}{(j-k)!}\int_0^1\varphi(r)r^{j-k}dr\leq \frac{1}{(j-k)!}, & \text{if }   j\geq k.
\end{cases}
\end{equation}
In particular, we have
$$0\leq \mu_{k,j}\leq 1,\quad \mu_{k,k}=1.$$
To estimate the term $e^{-|z|^2}\frac{|z|^{2j}}{j!}$ in \eqref{eq:gk-Berezin-m}, let $t=|z|^2\in [0,\infty)$ and $p_j(t)=e^{-t}\frac{t^j}{j!}$. For $j\geq 1$, we have
$$p_j'(t)=e^{-t}\frac{t^{j-1}}{(j-1)!}-e^{-t}\frac{t^j}{j!}.$$
Thus $p_j$ attains its maximum at $t=j$. Combining this with Stirling's inequality
$$j!\geq\sqrt{2\pi j}\left(\frac{j}{e}\right)^j,
\quad j\geq1,$$
we obtain
\begin{equation}\label{eq:p-j-estimate}
e^{-|z|^2}\frac{|z|^{2j}}{j!}=p_j(|z|^2)\leq e^{-j}\frac{j^j}{j!}\leq \frac{1}{\sqrt{2\pi j}},\quad j\geq 1.
\end{equation}
Inserting the estimates \eqref{eq:mu-k-j} and \eqref{eq:p-j-estimate} into \eqref{eq:gk-Berezin-m}, we obtain, for $m\geq 0$,
\begin{align*}
\sup_{z\in\C^n}\widetilde{g_k}^{[m]}(z,z)
&=\sup_{z\in\C^n}e^{-|z|^2}\sum_{j=k}^\infty\mu_{k,j}^{2^m}\frac{  |z|^{2j}}{j!}\leq \sum_{j=k}^\infty \frac{1}{(j-k)!}\frac{1}{\sqrt{2\pi j}}\\
&\leq \frac{1}{\sqrt{2\pi k}}\sum_{j=k}^\infty \frac{1}{(j-k)!}\leq \frac{e}{\sqrt{2\pi k}}.
\end{align*}
This proves \eqref{eq:sup-gk-Berezin}. Moreover, by Remark \ref{remark} and \eqref{eq:mu-k-j} $T_{g_k}$ is a positive operator with
$$\|T_{g_k}\|=\sup_{j\geq 0}|\mu_{k,j}|=1,\quad \forall k\geq 1. $$

Finally, for each fixed $m\geq 0$, if such a constant $C_m$ in the statement exists, then \eqref{eq:sup-gk-Berezin} implies
 $$1=\|T_{g_k}\|\leq C_m \left(\sup_{z\in\C^n}|\widetilde{g_k}^{[m]}(z,z)|\right)^{\frac{1}{2^m}}\leq C_m\left(\frac{e}{\sqrt{2\pi k}}\right)^{\frac{1}{2^m}}\to 0,\quad k\to \infty,$$
 a contradiction. This completes the proof.
\end{proof}

\section{Berger-Coburn conjecture for special symbols}
In this section, we apply Theorem \ref{thm:bddness} to show that the Berger-Coburn conjecture holds for two special classes of symbols as we are able to get nicer estimations on higher order two-variable Berezin transforms of such classes of functions.

We first give a unified treatment of the cases considered in \cite[Theorem 4.1]{CHS} and \cite[Proposition 4.1]{CHSW}; see Theorem \ref{thm:CHS}. The symbols considered in Theorem \ref{thm:CHS} are exponentials of complex-valued inhomogeneous quadratic polynomials:
$$ g(z)=\exp\bigl(\lambda|z|^2+\langle A\bar z, z\rangle+\langle z,c\rangle-\langle d,z\rangle\bigr),$$
where $c,d\in\C^n$ and $A$ is a complex symmetric $n\times n$ matrix. The special cases $A=0$ or $c=0=d$ were treated in \cite[Proposition 4.1]{CHSW} and \cite[Theorem 4.1]{CHS}. We begin with the conditions for $g$ to satisfy \eqref{eq:g-admissibility}.

\begin{lemma}\label{lem:exponetial-symbol}
Let $A$ be a complex symmetric $n\times n$ matrix. Assume
\begin{equation*}
 g(z)=\exp\bigl(\lambda|z|^2+\langle A\bar z, z\rangle+\langle z,c\rangle-\langle d,z\rangle\bigr),\quad \lambda\in\C;\,c,d\in \C^n.
\end{equation*}
Then $g$ satisfies \eqref{eq:g-admissibility} if and only if
\begin{equation}\label{eq:A-condition}
 \operatorname{Re}\lambda+\|A\|<\frac{1}{2},
\end{equation}
where $\|A\|$ is the Euclidean operator norm of $A$.
\end{lemma}
\begin{proof}
For any $w\in \C^n$, we have
\begin{align}
\|gk_w\|_{L^2(\C^n,d\lambda)}^2
&=\frac{1}{\pi^n}\int_{\C^n}|g(z)|^2|k_w(z)|^2e^{-|z|^2}dv(z)\nonumber\\
&=\frac{1}{\pi^n}\int_{\C^n}|g(z)|^2e^{2\operatorname{Re}\langle z,w\rangle}e^{-|w|^2-|z|^2}dv(z)\nonumber\\
&=\frac{e^{-|w|^2}}{\pi^n}\int_{\C^n}e^{2\operatorname{Re}\langle A\bar z, z\rangle+2\operatorname{Re}\langle z,c-d+w\rangle-(1-2\operatorname{Re}\lambda)|z|^2}dv(z)\label{eq:gkz-norm}
\end{align}

\emph{Sufficiency:} Assume $\lambda$ and $A$ satisfy \eqref{eq:A-condition}. For any $z\in\C^n$, we have
$$\operatorname{Re}\langle A\bar z, z\rangle\leq\|A\||z|^2.$$
Substituting this into \eqref{eq:gkz-norm} shows that for any $w\in \C^n$ we have
\begin{align*}
\|gk_w\|_{L^2(\C^n,d\lambda)}^2\leq\frac{e^{-|w|^2}}{\pi^n}\int_{\C^n}e^{-\big(1-2(\operatorname{Re}\lambda+\|A\|)\big)|z|^2}e^{(2|c|+2|d|+2|w|)|z|}dv(z)<\infty.
\end{align*}
It follows that $g$ satisfies \eqref{eq:g-admissibility}.

\emph{Necessity:} Assume that $g$ satisfies \eqref{eq:g-admissibility}. Since $A$ is symmetric, it follows from the Autonne-Takagi factorization (see \cite[Corollary 2.6.6 (a)]{HJ}) that there are an $n\times n$ unitary matrix $U$ and a nonnegative $n\times n$ diagonal matrix
$$D=\begin{pmatrix}
s_1 & 0 & \cdots & 0\\
0 & s_2 & \cdots & 0\\
\vdots & \vdots & \ddots & \vdots\\
0 & 0 & \cdots & s_n
\end{pmatrix}$$
 such that
$$A=UD U^{T}$$
where $\|A\|=s_1\geq s_2\geq \cdots\geq s_n\geq 0$ are singular values of $A$, and $U^{T}$ denotes the transpose of $U$. If we write $z=U\zeta$ and $\zeta=(x_1+iy_1,x_2+iy_2,\ldots,x_n+iy_n)$, then
\begin{equation}\label{eq:real-part-1}
\operatorname{Re}\langle A\bar z, z\rangle=\operatorname{Re}\langle UD U^{T}\bar z, z\rangle=\operatorname{Re}\langle D\overline{ U^{\ast} z}, U^{\ast}z\rangle=\operatorname{Re}\langle D\overline{ \zeta}, \zeta\rangle=\sum_{j=1}^ns_j(x_j^2-y_j^2).
\end{equation}
Let $\eta=U^{\ast}(c-d)$. Then we have
\begin{equation}\label{eq:real-part-2}
\operatorname{Re}\langle z,c-d\rangle=\operatorname{Re}\langle \zeta,U^{\ast}(c-d)\rangle=\sum_{j=1}^n\operatorname{Re}(\zeta_j\bar{\eta_j})=\sum_{j=1}^n(x_j\operatorname{Re}\eta_j+y_j\operatorname{Im}\eta_j).
\end{equation}
Taking $w=0$ in \eqref{eq:gkz-norm} and making a change of variable $z=U\zeta$, by \eqref{eq:real-part-1} and \eqref{eq:real-part-2} we obtain
\begin{align*}
\|g\|_{L^2(\C^n,d\lambda)}^2
&=\prod_{j=1}^{n}\int_{\R}\int_{\R}e^{-\big(1-2(\operatorname{Re}\lambda+s_j)\big)x_j^2-\big(1-2(\operatorname{Re}\lambda-s_j)\big)y_j^2+2x_j\operatorname{Re}\eta_j+2y_j\operatorname{Im}\eta_j}\frac{dx_jdy_j}{\pi}\\
&<\infty
\end{align*}
This implies
$$1-2(\operatorname{Re}\lambda+s_j)>0,\quad \forall\, 1\leq j\leq n.$$
Since $s_1=\|A\|$, we get \eqref{eq:A-condition}.
\end{proof}

We next give the proof of Theorem \ref{thm:CHS}. We need the following lemma.

\begin{lemma}\label{lem-integral}
Let $A$ be a complex symmetric $n\times n$ matrix. If $\lambda\in \C$ with $\operatorname{Re}\lambda>\|A\|$, then for any $z,w\in \C^n$ we have
$$\int_{\C^n}e^{-\lambda|\zeta|^2+\langle A\bar \zeta, \zeta\rangle+\langle \zeta,w\rangle+\langle z,\zeta\rangle} dv(\zeta)=\frac{\pi^n}{\lambda^n}e^{\frac{\langle z, w\rangle}{\lambda}+\frac{\langle A\bar w, w\rangle}{\lambda^2}}.$$
\end{lemma}
\begin{proof}
Since $\operatorname{Re}\lambda>\|A\|$, the integral converges absolutely.  Assume
$$A=(a_{jk})_{1\leq j,k\leq n}.$$
Define
$$\partial_A=\sum_{j,k=1}^na_{jk}\frac{\partial^2}{\partial z_j\partial z_k}.$$
Then we have
\begin{equation}\label{eq:partiaA}
(\partial_A e^{\langle z,\zeta\rangle})(z,\zeta)=\left(\sum_{j,k=1}^{n}a_{jk}\bar{\zeta}_j\bar{\zeta}_k\right)e^{\langle z,\zeta\rangle}=\langle A\bar \zeta, \zeta\rangle e^{\langle z,\zeta\rangle}.
\end{equation}
This implies
$$e^{\langle A\bar \zeta, \zeta\rangle+\langle z,\zeta\rangle}=\sum_{j=0}^{\infty}\frac{\langle A\bar \zeta, \zeta\rangle^j e^{\langle z,\zeta\rangle}}{j!}=\sum_{j=0}^{\infty}\frac{\partial_A^j e^{\langle z,\zeta\rangle}}{j!}.$$
Consequently,
\begin{align}
\int_{\C^n}e^{-\lambda|\zeta|^2+\langle A\bar \zeta, \zeta\rangle+\langle \zeta,w\rangle+\langle z,\zeta\rangle} dv(\zeta)
&=\int_{\C^n}\sum_{j=0}^{\infty}\frac{1}{j!}\partial_A^je^{-\lambda|\zeta|^2+\langle \zeta,w\rangle+\langle z,\zeta\rangle} dv(\zeta)\nonumber\\
&=\sum_{j=0}^{\infty}\frac{1}{j!}\int_{\C^n}\partial_A^je^{-\lambda|\zeta|^2+\langle \zeta,w\rangle+\langle z,\zeta\rangle} dv(\zeta),\label{eq:serise-integral}
\end{align}
where the interchange of integral sign and summation can be verified by the following inequality (using \eqref{eq:partiaA}):
\begin{align*}
\int_{\C^n}\sum_{j=0}^{\infty}\frac{1}{j!}\left|\partial_A^je^{-\lambda|\zeta|^2+\langle \zeta,w\rangle+\langle z,\zeta\rangle}\right| dv(\zeta)
&=\int_{\C^n}\sum_{j=0}^{\infty}\frac{1}{j!}\left|e^{-\lambda|\zeta|^2+\langle \zeta,w\rangle}\partial_A^je^{\langle z,\zeta\rangle}\right| dv(\zeta)\\
&=\int_{\C^n}\sum_{j=0}^{\infty}\frac{1}{j!}\left|\langle A\bar \zeta, \zeta\rangle^je^{-\lambda|\zeta|^2+\langle \zeta,w\rangle+\langle z,\zeta\rangle}\right| dv(\zeta)\\
&=\int_{\C^n}e^{|\langle A\bar \zeta, \zeta\rangle|}\left|e^{-\lambda|\zeta|^2+\langle \zeta,w\rangle+\langle z,\zeta\rangle}\right| dv(\zeta)\\
&\leq \int_{\C^n}e^{-(\operatorname{Re}\,\lambda-\|A\|)\|\zeta\|^2+(|z|+|w|)|\zeta|}dv(\zeta)\\
&<\infty.
\end{align*}
By Lebesgue's dominated convergence theorem, we have
\begin{equation}\label{eq:changeDI}
\int_{\C^n}\partial_A^je^{-\lambda|\zeta|^2+\langle \zeta,w\rangle+\langle z,\zeta\rangle} dv(\zeta)=\partial_A^j\int_{\C^n}e^{-\lambda|\zeta|^2+\langle \zeta,w\rangle+\langle z,\zeta\rangle} dv(\zeta).
\end{equation}
By the property of the reproducing kernel, we have
\begin{equation}\label{eq:RK-property}
\int_{\C^n}e^{-\lambda|\zeta|^2+\langle\zeta,w\rangle+\langle z,\zeta\rangle}\,dv(\zeta)
 =\frac{\pi^n}{\lambda^n}e^{\frac{\langle z,w\rangle}{\lambda}}.
 \end{equation}
It follows from \eqref{eq:partiaA}, \eqref{eq:serise-integral}, \eqref{eq:changeDI} and \eqref{eq:RK-property} that
\begin{align*}
\int_{\C^n}e^{-\lambda|\zeta|^2+\langle A\bar \zeta, \zeta\rangle+\langle \zeta,w\rangle+\langle z,\zeta\rangle} &dv(\zeta)=\sum_{j=0}^{\infty}\frac{1}{j!}\partial_A^j\int_{\C^n}e^{-\lambda|\zeta|^2+\langle \zeta,w\rangle+\langle z,\zeta\rangle} dv(\zeta)\\
&=\frac{\pi^n}{\lambda^n}\sum_{j=0}^{\infty}\frac{1}{j!}\partial_A^je^{\frac{\langle z,w\rangle}{\lambda}}=\frac{\pi^n}{\lambda^n}\sum_{j=0}^{\infty}\frac{1}{j!}\Big(\frac{\langle A\bar w,\,w\rangle}{\lambda^2}\Big)^je^{\frac{\langle z,w\rangle}{\lambda}}\\
&=\frac{\pi^n}{\lambda^n}\exp\left(\frac{\langle z, w\rangle}{\lambda}+\frac{\langle A\bar w, w\rangle}{\lambda^2}\right).
\end{align*}
We complete the proof of the lemma.
\end{proof}

We now are ready to prove Theorem \ref{thm:CHS}.

\begin{proof}[Proof of Theorem \ref{thm:CHS}]

``(1)$\Rightarrow$(2)": If $T_g$ is bounded on $F^2(\C^n)$, then we have
$$\sup_{w\in\C^n}\|T_gk_w\|\leq \|T_g\|.$$

``(2)$\Rightarrow$(1)": Assume that $C:=\sup_{w\in\C^n}\|T_gk_w\|<\infty$. We first give a formula for $T_gk_w$. By definition of $T_g$ and Lemma \ref{lem-integral}, for any $w\in \C^n$ we have
\begin{align}
T_gk_w(z)
&=\int_{\C^n}g(\zeta)k_w(\zeta)e^{\langle z,\zeta\rangle}d\lambda(\zeta)\nonumber\\
&=\frac{e^{-\frac{|w|^2}{2}}}{\pi^n}\int_{\C^n}e^{\lambda|\zeta|^2+\langle A\bar \zeta, \zeta\rangle+\langle \zeta,c\rangle-\langle d,\zeta\rangle}e^{\langle \zeta,w\rangle}e^{\langle z,\zeta\rangle}e^{-|\zeta|^2}dv(\zeta)\nonumber\\
&=\frac{e^{-\frac{|w|^2}{2}}}{\pi^n}\int_{\C^n}e^{-(1-\lambda)|\zeta|^2+\langle A\bar \zeta, \zeta\rangle+\langle \zeta,w+c\rangle+\langle z-d,\zeta\rangle}dv(\zeta)\nonumber\\
&=\frac{e^{-\frac{|w|^2}{2}}}{(1-\lambda)^n}e^{\big\langle z-d,\frac{w+c}{1-\overline{\lambda}}\big\rangle+\big\langle A\overline{(\frac{w+c}{1-\overline{\lambda}})},\frac{w+c}{1-\overline{\lambda}}\big\rangle}\nonumber\\
&=\frac{1}{(1-\lambda)^n}e^{-\frac{|w|^2}{2}-\langle d,\frac{w+c}{1-\overline{\lambda}}\rangle+\big\langle A\overline{(\frac{w+c}{1-\overline{\lambda}})},\frac{w+c}{1-\overline{\lambda}}\big\rangle}e^{\langle z,\frac{w+c}{1-\overline{\lambda}}\rangle}\nonumber\\
&=\frac{1}{(1-\lambda)^n}e^{-\frac{|w|^2}{2}-\langle d,\frac{w+c}{1-\overline{\lambda}}\rangle+\big\langle A\overline{(\frac{w+c}{1-\overline{\lambda}})},\frac{w+c}{1-\overline{\lambda}}\big\rangle+\frac{1}{2}|\frac{w+c}{1-\overline{\lambda}}|^2}e^{\langle z,\frac{w+c}{1-\overline{\lambda}}\rangle-\frac{1}{2}|\frac{w+c}{1-\overline{\lambda}}|^2}.\label{eq:Tgkw-formula}
\end{align}
Define
\begin{equation}\label{eq:function-a-dfnt}
F(w)=\frac{1}{(1-\lambda)^n}e^{-\frac{|w|^2}{2}-\langle d,\frac{w+c}{1-\overline{\lambda}}\rangle+\big\langle A\overline{(\frac{w+c}{1-\overline{\lambda}})},\frac{w+c}{1-\overline{\lambda}}\big\rangle+\frac{1}{2}|\frac{w+c}{1-\overline{\lambda}}|^2},\quad w\in\C^n.
\end{equation}
Then by \eqref{eq:Tgkw-formula} we have
\begin{equation}\label{eq:Tg-kz-equation}
T_gk_w=F(w)k_{\frac{w+c}{1-\overline{\lambda}}}.
\end{equation}
Combining this with \eqref{eq:g1-formula} gives
\begin{equation}\label{eq:Tg-kz-norm}
|F(w)|=|F(w)|\big\|k_{\frac{w+c}{1-\overline{\lambda}}}\big\|=\|T_gk_w\|,\quad \forall w\in\C^n
\end{equation}
and
\begin{align*}
|\widetilde{g}^{[1]}(z,w)|
&=|\langle T_gk_w,\,T_gk_z\rangle|=|F(w)||F(z)||\langle k_{\frac{w+c}{1-\overline{\lambda}}},\,k_{\frac{z+c}{1-\overline{\lambda}}}\rangle|\\
&=\|T_gk_w\|\|T_gk_z\|e^{-\frac{\big|\frac{w+c}{1-\overline{\lambda}}-\frac{z+c}{1-\overline{\lambda}}\big|^2}{2}}\\
&\leq C^2e^{-\frac{1}{2|1-\lambda|^2}|z-w|^2}.
\end{align*}
It follows from Corollary \ref{cor:gm-exponential-decay} that $T_g$ is bounded on $F^2(\C^n)$ with
$$\|T_g\|\leq 2^{\frac{n}{2}}C|1-\lambda|^n.$$

``(2)$\Leftrightarrow$(3)": We will show
\begin{equation}\label{eq:h-heat-tran-infty}
\|\mathcal H_{\frac{1}{2}}g\|_{\infty}=\frac{2^n|1-\lambda|^n}{|2-\lambda|^n}\sup_{w\in\C^n}\|T_gk_w\|.
\end{equation}
This implies the equivalence between (2) and (3).

By Lemma \ref{lem-integral}, for any $z\in\C^n$ we have
\begin{align}
&\quad \mathcal H_{\frac{1}{2}}g(z)\nonumber\\
&=\frac{2^n}{\pi^n} \int_{\mathbb{C}^n} g(\zeta)e^{-2|z-\zeta|^{2}} dv(\zeta)\nonumber\\
&=\frac{2^n}{\pi^n} \int_{\mathbb{C}^n} e^{\lambda|\zeta|^2+\langle A\bar \zeta, \zeta\rangle+\langle \zeta,c\rangle-\langle d,\zeta\rangle} \mathrm{e}^{-2|z|^2+2\langle z,\zeta\rangle+2\langle \zeta,z\rangle-2|\zeta|^{2}} dv(\zeta)\nonumber\\
&=\frac{2^ne^{-2|z|^2}}{\pi^n} \int_{\mathbb{C}^n} e^{-(2-\lambda)|\zeta|^2+\langle A\bar \zeta, \zeta\rangle+\langle \zeta,2z+c\rangle+\langle 2z- d,\zeta\rangle}dv(\zeta)\nonumber\\
&=\frac{2^n}{(2-\lambda)^n}e^{-2|z|^2+\big\langle 2z-d,\frac{2z+c}{2-\overline{\lambda}}\big\rangle+\big\langle A\overline{\big(\frac{2z+c}{2-\overline{\lambda}}\big)},\frac{2z+c}{2-\overline{\lambda}}\big\rangle}\nonumber\\
&=\frac{2^n}{(2-\lambda)^n}e^{-2|z|^2-\big\langle d,\frac{2z+c}{2-\overline{\lambda}}\big\rangle+\big\langle A\overline{\big(\frac{2z+c}{2-\overline{\lambda}}\big)},\frac{2z+c}{2-\overline{\lambda}}\big\rangle}e^{\big\langle 2z,\frac{2z+c}{2-\overline{\lambda}}\big\rangle}\nonumber\\
&=\frac{2^n}{(2-\lambda)^n}e^{-2|z|^2-\big\langle d,\frac{2z+c}{2-\overline{\lambda}}\big\rangle+\big\langle A\overline{\big(\frac{2z+c}{2-\overline{\lambda}}\big)},\frac{2z+c}{2-\overline{\lambda}}\big\rangle+\frac{1}{2}\big|\frac{2z+c}{2-\overline{\lambda}}\big|^2}e^{\big\langle 2z,\frac{2z+c}{2-\overline{\lambda}}\big\rangle-\frac{1}{2}\big|\frac{2z+c}{2-\overline{\lambda}}\big|^2}.\label{eq:g-heat-tran}
\end{align}
By comparing \eqref{eq:g-heat-tran} and \eqref{eq:Tgkw-formula}, it is easy to find that $\mathcal H_{\frac{1}{2}}g(z)$ is related to $T_gk_w$. Indeed, we define an affine map $\phi$ on $\C^n$ by
\begin{equation}\label{eq:phi-dfnt}
\phi(z)=\frac{2(1-\overline{\lambda})z-c}{2-\overline{\lambda}},\quad z\in \C^n.
\end{equation}
Then we have
\begin{equation}\label{eq:phi-realtion}
\frac{\phi(z)+c}{1-\overline{\lambda}}=\frac{2z+c}{2-\overline{\lambda}},
\end{equation}
and we derive from  \eqref{eq:g-heat-tran} and \eqref{eq:Tgkw-formula} that
\begin{align}
&\mathcal H_{\frac{1}{2}}g(z)\nonumber\\
&=\frac{2^n}{(2-\lambda)^n}e^{-2|z|^2-\big\langle d,\frac{\phi(z)+c}{1-\overline{\lambda}}\big\rangle+\big\langle A\overline{\big(\frac{\phi(z)+c}{1-\overline{\lambda}}\big)},\frac{\phi(z)+c}{1-\overline{\lambda}}\big\rangle+\frac{1}{2}\big|\frac{\phi(z)+c}{1-\overline{\lambda}}\big|^2}e^{\big\langle 2z,\frac{\phi(z)+c}{1-\overline{\lambda}}\big\rangle-\frac{1}{2}\big|\frac{\phi(z)+c}{1-\overline{\lambda}}\big|^2}\nonumber\\
&=\frac{2^n(1-\lambda)^n}{(2-\lambda)^n}e^{\frac{|\phi(z)|^2}{2}}e^{-2|z|^2}T_gk_{\phi(z)}(2z).\label{eq:hg-heat}
\end{align}
On the other hand, by \eqref{eq:Tg-kz-equation} and \eqref{eq:Tg-kz-norm} we have
\begin{align}
e^{-2|z|^2}|T_gk_{\phi(z)}(2z)|
&=|F(\phi(z))|\big|k_{\frac{\phi(z)+c}{1-\overline{\lambda}}}(2z)\big|e^{-2|z|^2}\nonumber\\
&=\|T_gk_{\phi(z)}\|\big|\big\langle k_{\frac{\phi(z)+c}{1-\overline{\lambda}}}, k_{2z}\big\rangle\big|\nonumber\\
&=\|T_gk_{\phi(z)}\|e^{-\frac{\big|\frac{\phi(z)+c}{1-\overline{\lambda}}-2z\big|^2}{2}}\nonumber\\
&=\|T_gk_{\phi(z)}\|e^{-\frac{|\phi(z)|^2}{2}},\label{eq:Tgkphi}
\end{align}
where the last equality follows from \eqref{eq:phi-dfnt} and \eqref{eq:phi-realtion}:
$$\frac{\phi(z)+c}{1-\overline{\lambda}}-2z=\frac{2z+c}{2-\overline{\lambda}}-2z=-\frac{2(1-\overline{\lambda})z-c}{2-\overline{\lambda}}=-\phi(z).$$
Taking absolute values on both sides of \eqref{eq:hg-heat} and then substituting \eqref{eq:Tgkphi} into the resulting identity gives
$$|\mathcal H_{\frac{1}{2}}g(z)|=\frac{2^n|1-\lambda|^n}{|2-\lambda|^n}\|T_gk_{\phi(z)}\|.$$
Since $\phi$ is a bijection on $\C^n$, this implies \eqref{eq:h-heat-tran-infty}. We complete the proof.
\end{proof}

We next apply Theorem \ref{thm:bddness} to show that the Berger-Coburn conjecture holds for Toeplitz operators whose symbols depend only on the real part of the variable. This result was previously obtained in \cite{JT} using the Bargmann transform.

For this class of symbols, the higher order two-variable Berezin transforms can be computed explicitly; see Proposition \ref{prop:HBerezin-g-real-part}.

\begin{theorem}\label{thm:real-part}
Let $g$ be a measurable function on $\C^n$ satisfying
\eqref{eq:g-admissibility}, and suppose that $g(z)=g({\rm Re}\,z)$. Then $T_g$ is bounded on $F^2(\C^n)$ if and only if $\mathcal H_{\frac{1}{2}}g\in L^{\infty}(\C^n,dv)$. In this case, we have
$$\|T_g\|= \|\mathcal H_{\frac{1}{2}}g\|_{\infty}.$$
\end{theorem}
\begin{proof}
Since $g(z)=g(\operatorname{Re}z)$, we have $\mathcal H_{\frac{1}{2}}g(z)=\mathcal H_{\frac{1}{2}}g(\operatorname{Re}z)$. Thus we also regard $\mathcal H_{\frac{1}{2}}g$ as a function on $\R^n$.

Assume $\mathcal H_{\frac{1}{2}}g\in L^{\infty}(\C^n,dv)$. From \eqref{eq:psi-z-k-z}, Proposition \ref{prop:HBerezin-g-real-part} and the Cauchy-Schwarz inequality, we derive that, for $m\geq 1$,
\begin{align*}
|\widetilde{g}^{[m]}(z,w)|
&=\left|\int_{\R^n}|\mathcal H_{\frac{1}{2}}g(u)|^{2^m}\psi_w(u)\overline{\psi_z(u)}du\right|\\
&\leq\int_{\R^n}|\mathcal H_{\frac{1}{2}}g(u)|^{2^m}|\psi_w(u)||\psi_z(u)|du\\
&\leq \|\mathcal H_{\frac{1}{2}}g\|^{2^m}_{\infty}\left(\int_{\R^n}|\psi_w(u)|^2du\right)^{1/2}\left(\int_{\R^n}|\psi_z(u)|^2du\right)^{1/2}\\
&=\|\mathcal H_{\frac{1}{2}}g\|^{2^m}_{\infty},
\end{align*}
where $\psi_z$ and $\psi_w$ are defined by \eqref{eq:psi-z-dfn}. This implies
$$\sup_{m\geq 1}\Big(\sup_{z\in \C^n}\big|\widetilde{g}^{[m]}(z,z)\big|\Big)^{\frac{1}{2^m}}\leq \|\mathcal H_{\frac{1}{2}}g\|_{\infty}.$$
It follows from Theorem \ref{thm:bddness} and Theorem \ref{Reproducing-Property} that $T_g$ is bounded on $F^2(\C^n)$ with
$$\|T_g\|\leq \|\mathcal H_{\frac{1}{2}}g\|_{\infty}.$$

On the other hand, we assume that $T_g$ is bounded. By Theorem \ref{thm:bddness}, we have
\begin{equation}\label{eq:limit-equation}
\lim_{m\to\infty}\Big(\sup_{z\in \C^n}\big|\widetilde{g}^{[m]}(z,z)\big|\Big)^{\frac{1}{2^m}}=\|T_g\|.
\end{equation}
For any $r>0$, let
$$E_r=\{u\in \R^n:|\mathcal H_{\frac{1}{2}}g(u)|>r\}.$$
If $E_r$ has positive Lebesgue measure, then for any $x\in\R^n$ we have
$$\int_{E_r}e^{-2|x-u|^2}du>0.$$
As a result, by Proposition \ref{prop:HBerezin-g-real-part} and the formula of $\psi_z$ (see \eqref{eq:psi-z-formula}) for $m\geq 1$ and any $z\in\C^n$ we have
\begin{align}
(\widetilde{g}^{[m]}(z,z))^{\frac{1}{2^m}}
&=\left(\int_{\R^n}|\mathcal H_{\frac{1}{2}}g(u)|^{2^m}|\psi_z(u)|^2du\right)^{\frac{1}{2^m}}\nonumber\\
&=\left(\left(\frac{2}{\pi}\right)^{\frac{n}{2}}\int_{\R^n}|\mathcal H_{\frac{1}{2}}g(u)|^{2^m}e^{-2|\operatorname{Re}z-u|^2}du\right)^{\frac{1}{2^m}}\nonumber\\
&\geq r\left(\left(\frac{2}{\pi}\right)^{\frac{n}{2}}\int_{E_r}e^{-2|\operatorname{Re}z-u|^2}du\right)^{\frac{1}{2^m}}.\label{eq:gm-geq-Er}
\end{align}
By \eqref{eq:limit-equation}, taking the limit superior on both sides of \eqref{eq:gm-geq-Er} shows that, if $E_r$ has positive Lebesgue measure, then
$$r\leq \limsup_{m\to\infty}(\widetilde{g}^{[m]}(z,z))^{\frac{1}{2^m}}\leq \|T_g\|.$$
Thus, $\mathcal H_{\frac{1}{2}}g\in L^{\infty}(\C^n,dv)$ and
$$\|\mathcal H_{\frac{1}{2}}g\|_{\infty}\leq \|T_g\|.$$
We complete the proof.
\end{proof}

\vspace{.3cm}


\end{document}